\documentclass[final,3p,times]{elsarticle}
\usepackage{graphicx}
\usepackage[latin1]{inputenc}
\usepackage[svgnames]{xcolor}
\usepackage[french,english]{babel}
\usepackage{amsmath,amssymb,amsthm,epsfig,graphics,float,subfigure}
\usepackage{thmtools}
\usepackage{subfigure,color,colortbl}
\usepackage{natbib}
\usepackage[
  bookmarks,
  linkcolor= blue,
  citecolor= blue,
  filecolor= blue,
  urlcolor=  blue,
  colorlinks=true,
  hyperindex=true,
  pdftitle={Flocculation model},
  pdfauthor={S. Nouaoura, R. Fekih-Salem}
]{hyperref}
\usepackage{etoolbox}
\addto\captionsfrench{}
\input rotate.tex

\AfterEndEnvironment{theorem}{\noindent\ignorespaces}
\newtheorem{Lemma}{Lemma}
\newtheorem{Proposition}{Proposition}

\theoremstyle{remark}
\newtheorem{remark}{Remark}
\newcommand{{\sSN}}{\ensuremath{ {\mbox{\tiny{SN}}} }}

\def\sc{\scriptsize}
\def\sl{\small}

\graphicspath{{Images/}}

\usepackage[mathlines]{lineno}
\usepackage{lineno}
\biboptions{numbers,sort&compress}
\journal{Nonlinear Analysis: Real World Applications}
\makeatletter
\let\ps@pprintTitle\ps@empty
\makeatother
\usepackage{lineno}

\begin{document}
\begin{frontmatter}
\title{Bifurcations and oscillatory coexistence in flocculating chemostat models with distinct attachment and removal rates and yield coefficients}
\author[univ-skikda]{Sarra NOUAOURA} 
\ead{s.nouaoura@univ-skikda.dz}
\author[enit]{Radhouane FEKIH-SALEM\corref{cor1}}
\ead{radhouane.fekih-salem@enit.utm.tn}
\cortext[cor1]{Corresponding author}
\address[univ-skikda]{20 August 1955 University of Skikda, LAMAHIS Laboratory, Skikda 21000, Algeria}
\address[enit]{University of Tunis El Manar,\! National Engineering School of Tunis, \!{\sc LAMSIN, \!1002}, \!Tunis, \!Tunisia}
\begin{abstract}
Flocculation can promote microbial coexistence in a chemostat by allowing one species to occur in isolated and aggregated forms. We study one- and two-species models competing for a single limiting resource, accounting for distinct removal rates, mortality, yield coefficients, and attachment rates. For the one-species model, we derive necessary and sufficient conditions for the existence and local stability of all steady states for general increasing growth functions. We show that flocculation and mortality can lead to bistability; numerical bifurcation diagrams also reveal saddle-node and transcritical bifurcations, together with stable periodic orbits associated with supercritical Hopf and homoclinic bifurcations. For the two-species model, we establish existence and local stability conditions for steady states. Our analysis first treats general growth functions, including a non--monotone response for the isolated bacteria, and then specializes to increasing growth functions. For increasing Monod growth functions, numerical simulations identify two Hopf bifurcations and confirm a stable periodic orbit over an intermediate range of operating conditions, demonstrating oscillatory coexistence without growth inhibition. For a Haldane-type response, we identify the biologically admissible coexistence branch and two supercritical Hopf bifurcations; numerical bifurcation diagrams and simulations indicate a stable periodic-orbit branch between them.
\end{abstract}
\end{frontmatter}

\section{Introduction}                             \label{sec_introdc}
The chemostat is an important experimental device for studying the growth and interactions of micro--organisms in continuously supplied ecosystems \cite{HH05,Monod1949,WHBBCCGMRSAL16}. It has also provided a fundamental framework for the development of mathematical models in bioengineering and population dynamics. In particular, chemostat models have been widely used to describe microbial competition for a single limiting resource; see, for instance, the monographs \cite{SmithBook1995,HarmandBook2017} and the references therein.

The mathematical analysis of classical chemostat models involving two or more species competing for a single limiting resource shows that the species with the lowest break--even concentration is the only one that persists \cite{Hsu77}. This result, known as the Competitive Exclusion Principle (CEP), is a fundamental property of classical chemostat models; see \cite{SZ01,RapVer19,Hardin} and the references therein. However, the coexistence of several microbial populations is frequently observed in natural and engineered microbial ecosystems. This apparent discrepancy has motivated the extension of classical chemostat models by incorporating additional biological mechanisms that can promote coexistence. Several such mechanisms have been investigated in the literature, including flocculation or wall attachment \cite{FekihJMAA2013,FekihAMM2016,FekihSIADS2019,FekihArima2020,HR08,FekihJBS2025,PilyuginSIAP1999,SARISIADS2026}, intra- and interspecific interference \cite{AbdellatifMBE2016,DeLeenheerJMAA2006}, density-dependent interactions \cite{FekihJMAA2025,FekihMB2017,MtarIJB2021,MtarDcdsB2022}, mutualism and cross-feeding \cite{CheribetMMAS2023,ElhajjiJBD2009,VetPLoS12018,VetSR2020}, simple and complex food webs \cite{Wolk89food,Hsu09,NouaouraSiap2021,NouaouraDcDsB2021,NouaouraJMB2022}, and internal or external inhibition \cite{Bar20,DellalDCDSB2021,DellalDCDSB2022,Hsu2000,HsuWaltman92}.
In a chemostat model with lateral gene transfer and distinct removal rates, coexistence occurs at a positive equilibrium above a critical input concentration. If all yields are equal and all removal rates equal the dilution rate, the conservation principle reduces the model to $n$ dimensions; for $n=3$, Hopf bifurcations and limit cycles may occur, whereas they do not for $n=2$ \cite{SariQTDS2026}.

Among these mechanisms, attachment and detachment processes are particularly relevant to microbial growth in a chemostat. Such processes may lead either to biofilm formation on a support or to the formation of suspended microbial aggregates, commonly referred to as flocs \cite{IWA2006,Thomas1999}. Flocculation therefore introduces an additional structure into the microbial population, since bacteria may occur either in a planktonic form or within aggregates. This additional structure can modify the competitive interactions between microbial populations and can lead to dynamical behaviors that are not observed in the classical chemostat model.

Several mathematical models have been proposed to investigate the role of attachment and flocculation in microbial coexistence \cite{Jones2003,PilyuginSIAP1999,HR08,FekihArima2020,FekihSIADS2019,FekihAMM2016}. Haegeman and Rapaport \cite{HR08} considered a competition model involving two bacterial species in which the most competitive species undergoes flocculation. They showed that flocculation can allow the coexistence of the two microbial species. Under the assumptions of equal attachment rates and identical dilution rates and yield coefficients, namely $a_u=a_v$, $D_i=D$ and $y_i=1$, coexistence occurs at an equilibrium rather than along a limit cycle.

An extension of this model was investigated in \cite{FekihAMM2016} by considering non--monotonic growth rates, with inhibition in the growth rate of the isolated bacteria of the most competitive species.
Rapaport \cite{RapaportEJAM2018} formulated a general chemostat framework with explicit planktonic and aggregated compartments. He derived sufficient conditions for coexistence between these forms, studied the fast-attachment--detachment limit, and discussed multispecific flocs and distinct removal rates.
Fekih-Salem and Sari \cite{FekihSIADS2019} considered a flocculation model with mortality, equal attachment rates and unit yield coefficients. For monotonic growth rates, their analysis revealed the possibility of multiple positive steady states and a supercritical Hopf bifurcation leading to a stable limit cycle. This periodic orbit may subsequently disappear through a homoclinic bifurcation under the combined effects of flocculation and mortality. The same model was further investigated in \cite{FekihArima2020} by allowing distinct dilution rates. The resulting operating diagram revealed regions of bistability and coexistence associated with saddle--node and transcritical bifurcations. However, the possible destabilization of a positive steady state and emergence of a stable limit cycle through a Hopf bifurcation at very small dilution rates were not captured in that operating diagram.

More recently, the flocculation model with distinct removal rates and yield coefficients was investigated theoretically in \cite{FekihJBS2025}. The corresponding operating diagram and bifurcation analysis revealed a richer dynamical behavior involving Hopf and homoclinic bifurcations. Numerical investigations also detected stable and unstable limit cycles arising through supercritical and subcritical Hopf bifurcations, respectively. These results show that allowing distinct removal rates and yield coefficients can substantially enrich the dynamics of flocculation models. However, as in the preceding studies, the attachment coefficients were still assumed to be identical, that is, $a_u=a_v=a$.

An important modeling issue therefore concerns the attachment law. Planktonic bacteria may attach either to other planktonic cells or to existing flocs, and these two mechanisms are naturally represented by the general attachment function $A(u,v)=a_u u+a_v v$, so that the transfer from the planktonic to the aggregated compartment occurs at rate $(a_u u+a_v v)u$. This general form was introduced in \cite{FekihJMAA2013}. Nevertheless, the analytical studies developed in \cite{FekihAMM2016,FekihSIADS2019,FekihArima2020,FekihJBS2025,HarmandBook2017} all focus on the particular case $a_u=a_v=a$, which reduces the attachment term to $a(u+v)u$. This assumption assigns the same attachment efficiency to planktonic--planktonic and planktonic--floc encounters, although these interactions may differ because of the size, structure, and settling properties of the aggregates. The present work removes this restriction and allows $a_u$ and $a_v$ to be distinct. Compared with \cite{FekihAMM2016,FekihSIADS2019,FekihArima2020,FekihJBS2025}, we combine unequal attachment efficiencies with distinct removal rates and yields, derive existence and local-stability conditions for steady states in one- and two-species models, and investigate the resulting bifurcations. Relative to Rapaport \cite{RapaportEJAM2018}, we focus on a specific competition model in which only one species flocculates. Thus, we do not claim coexistence or Hopf and homoclinic dynamics themselves as new; our contribution is to assess how unequal attachment efficiencies affect these phenomena.

We first analyze the one--species model for general increasing growth functions, thereby isolating the effects of flocculation, mortality, and operating conditions without substrate inhibition. For the two--species model, we establish steady-state existence and local-stability results under general growth hypotheses, including a non--monotone response for the isolated bacteria, and then specialize to increasing growth functions. Numerical examples with Monod and Haldane responses illustrate the resulting oscillatory dynamics and coexistence branches.

We consider a flocculation model involving two microbial populations competing for a single nutrient $S$. The most competitive species, denoted by $x_1$, is represented in two forms: isolated (or planktonic) bacteria, denoted by $u$, and attached (or aggregate) bacteria, denoted by $v$. The second microbial species is denoted by $x_2$. Flocs can break up and release planktonic bacteria at rate $bv$.

The resulting four--dimensional system of ordinary differential equations is
\begin{equation}                                \label{ModFlocGen2Esp}
\left\{
\begin{array}{lll}
\dot{S}  &=& D(S_{in}-S)-\frac{1}{y_u}f_u(S)u-\frac{1}{y_v}f_v(S)v-\frac{1}{y_2}f_2(S)x_2 \\[1mm]
\dot{u}  &=& [f_u(S)-D_u]u-(a_u u + a_v v)u+b v   \\[1mm]
\dot{v}  &=& [f_v(S)-D_v]v+(a_u u + a_v v)u-b v   \\[1mm]
\dot{x}_2  &=& [f_2(S)-D_2]x_2,
\end{array}
\right.
\end{equation}
where $S(t)$ denotes the substrate concentration at time $t$, while $f_u(S)$, $f_v(S)$ and $f_2(S)$ denote, respectively, the growth rates of the planktonic bacteria, the attached bacteria and the second microbial species. The parameters $D$ and $S_{in}$ denote, respectively, the dilution rate and the substrate concentration in the feed.
The yield coefficients are assumed to satisfy $0<y_u,y_v,y_2\leqslant1$.
Following \cite{FekihSIADS2019,FekihJBS2025}, the effective removal rates are written as
$$
D_u=\alpha D+\eta_u,\qquad
D_v=\beta D+\eta_v,\qquad
D_2=\gamma D+\eta_2,
$$

where $\eta_u$, $\eta_v$ and $\eta_2$ are non--negative mortality (or maintenance) rates. The coefficients $\alpha$, $\beta$ and $\gamma$, denoted generically by $\alpha_i\in(0,1]$ for $i\in\{u,v,2\}$, decouple the hydraulic retention time $\mathrm{HRT}=1/D$ from the solid retention time $\mathrm{SRT}=1/(\alpha_i D)$ \cite{SARISIADS2026,SariProcesses2022}. The parameters $m_u$, $m_v$ and $m_2$ set the growth-rate scales; for Monod growth functions, they are the maximum specific growth rates.
Throughout the paper, we assume that $D,a_u,a_v,b>0$ and that $S_{in}\geqslant0$.


The paper is organized as follows. Section \ref{sec:studySSone_ESP} presents the one--species analysis and its numerical bifurcation scenarios. Section \ref{sec:studySStwo_ESP} develops the general steady-state theory for the two--species model and presents the Monod and Haldane numerical examples. Section \ref{Sec_Conc} summarizes the main findings. Proofs and simulation parameter values are provided in \hyperref[Sec-AppedixA]{\ref*{Sec-AppedixA}} and \hyperref[Sec-AppedixB]{\ref*{Sec-AppedixB}}, respectively.
\section{Study of the one-species model}    \label{sec:studySSone_ESP}
To distinguish the effects of flocculation and mortality from those of interspecific competition, we first consider the subsystem obtained in the absence of the second microbial species. This subsystem describes a single population, occurring in planktonic and aggregated forms, competing for one limiting nutrient. Its dynamics are governed by the following three--dimensional system:
\begin{equation}                                 \label{ModFloconeEsp}
\left\{
\begin{array}{lll}
\dot{S}  &=& D(S_{in}-S)-\frac{1}{y_u}f_u(S)u-\frac{1}{y_v}f_v(S)v \\[1mm]
\dot{u}  &=& [f_u(S)-D_u]u-(a_u u + a_v v)u+b v                    \\[1mm]
\dot{v}  &=& [f_v(S)-D_v]v+(a_u u + a_v v)u-b v.   
\end{array}
\right.
\end{equation}
We begin the analysis of model (\ref{ModFloconeEsp}) by imposing the following assumption on the growth functions $f_u$ and $f_v$ of the planktonic and aggregated bacteria, respectively.

\medskip
\noindent\textbf{(H1)} The functions $f_u,f_v\in\mathcal{C}^1(\mathbb{R}_+,\mathbb{R}_+)$ satisfy
$$
f_u(0)=f_v(0)=0, \qquad f'_u(S)>0, \quad f'_v(S)>0 \quad \text{for all } S>0.
$$

Assumption \textbf{(H1)} states that neither bacterial form can grow in the absence of substrate and that both growth rates are increasing functions of the substrate concentration. The following proposition establishes the well-posedness and biological consistency of model (\ref{ModFloconeEsp}).
The proof of this proposition is given in \hyperref[Sec-AppedixA]{\ref*{Sec-AppedixA}}.
\begin{Proposition}                               \label{PropDefModel_1esp}
Under Assumption \textbf{(H1)}, for every initial condition in $\mathbb{R}_+^3$, system (\ref{ModFloconeEsp}) admits a unique solution defined for all $t\geqslant0$. This solution remains nonnegative and bounded. Moreover, the set
$$
\Omega=\left\{(S,u,v)\in\mathbb{R}_+^3:S+u+v\leqslant\frac{D S_{in}}{D_{\min}}\right\},
$$
where $D_{\min}=\min\{D,D_u,D_v\}$, is positively invariant and globally attracting for system (\ref{ModFloconeEsp}).
\end{Proposition}		

To characterize the steady states of model (\ref{ModFloconeEsp}), we introduce the break-even substrate concentrations, intervals, and auxiliary functions listed in Table \ref{TabFunct}.
\begin{table}[H]
\caption{Notations and auxiliary functions.} \label{TabFunct}
\vspace{-0.3cm}
\begin{center}
\begin{tabular}{ @{\hspace{-1mm}}l@{\hspace{-0mm}} @{\hspace{-0mm}}l@{\hspace{-3mm}} }		
& \qquad \qquad\qquad\qquad Definition
\\ \hline
\begin{tabular}{l}
\sl $\lambda_i=f_i^{-1}(D_i)$
\end{tabular}         &
\begin{tabular}{l}
$\lambda_i$ is the unique solution of $f_i(S)=D_i$, $i=u,v$, provided that $D_i<f_i(+\infty)$.
\end{tabular}
\\ \hline
\begin{tabular}{l}
\sl $\lambda_b=f_v^{-1}(D_v+b)$
\end{tabular}         &
\begin{tabular}{l}
$\lambda_b$ is the unique solution of $f_v(S)=D_v+b$ if $D_v+b<f_v(+\infty)$; otherwise, we set $\lambda_b=+\infty$.
\end{tabular}
\\ \hline
\begin{tabular}{l}
$I$
\end{tabular}         &
\begin{tabular}{l}
$I= \left\{
\begin{array}{ll}	
I_u=]\lambda_u,\lambda_v[, &\mbox{if } ~~ \lambda_u<\lambda_v, \\[1mm]
I_v=]\lambda_v,\min\{\lambda_u,\lambda_b\}[,     &\mbox{if } ~~ \lambda_u>\lambda_v
\end{array}
\right.$				
\end{tabular}
\\ \hline
\begin{tabular}{l}
$\varphi_i(S)$ 
\end{tabular}      &
\begin{tabular}{l}
$\varphi_i(S)=f_i(S)-D_i$, with $\varphi_i(\lambda_i)=0$ for $i=u,v$ and $\varphi_v(\lambda_b)=b$ when $\lambda_b<+\infty$.
\end{tabular}
\end{tabular}
\end{center}
\vspace{-0.1cm}				
\end{table}
The equality case $\lambda_u=\lambda_v$ is excluded from the interval-based characterization below: at this degeneracy, the formulas for $U$ and $V$ need not parametrize all positive equilibria. We restrict attention to the two nondegenerate orderings $\lambda_u<\lambda_v$ and $\lambda_v<\lambda_u$.
\begin{figure}[!ht]
\setlength{\unitlength}{1.0cm}
\begin{center}	
\begin{picture}(5.5,5.3)(0.325,0)
\put(-4.2,0){\includegraphics[width=7cm,height=6cm]{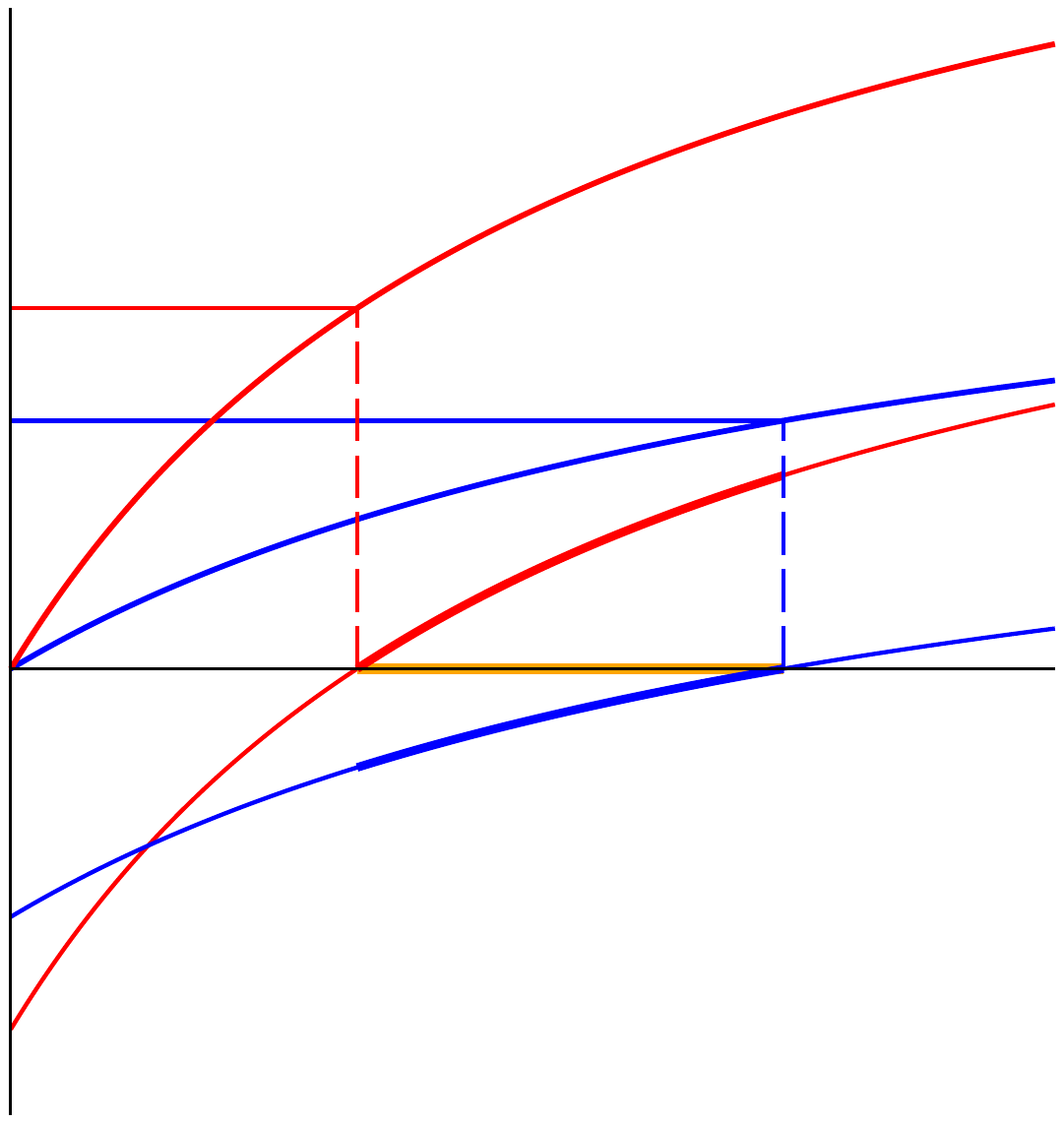}}
\put(3.35,0){{\includegraphics[width=7cm,height=6cm]{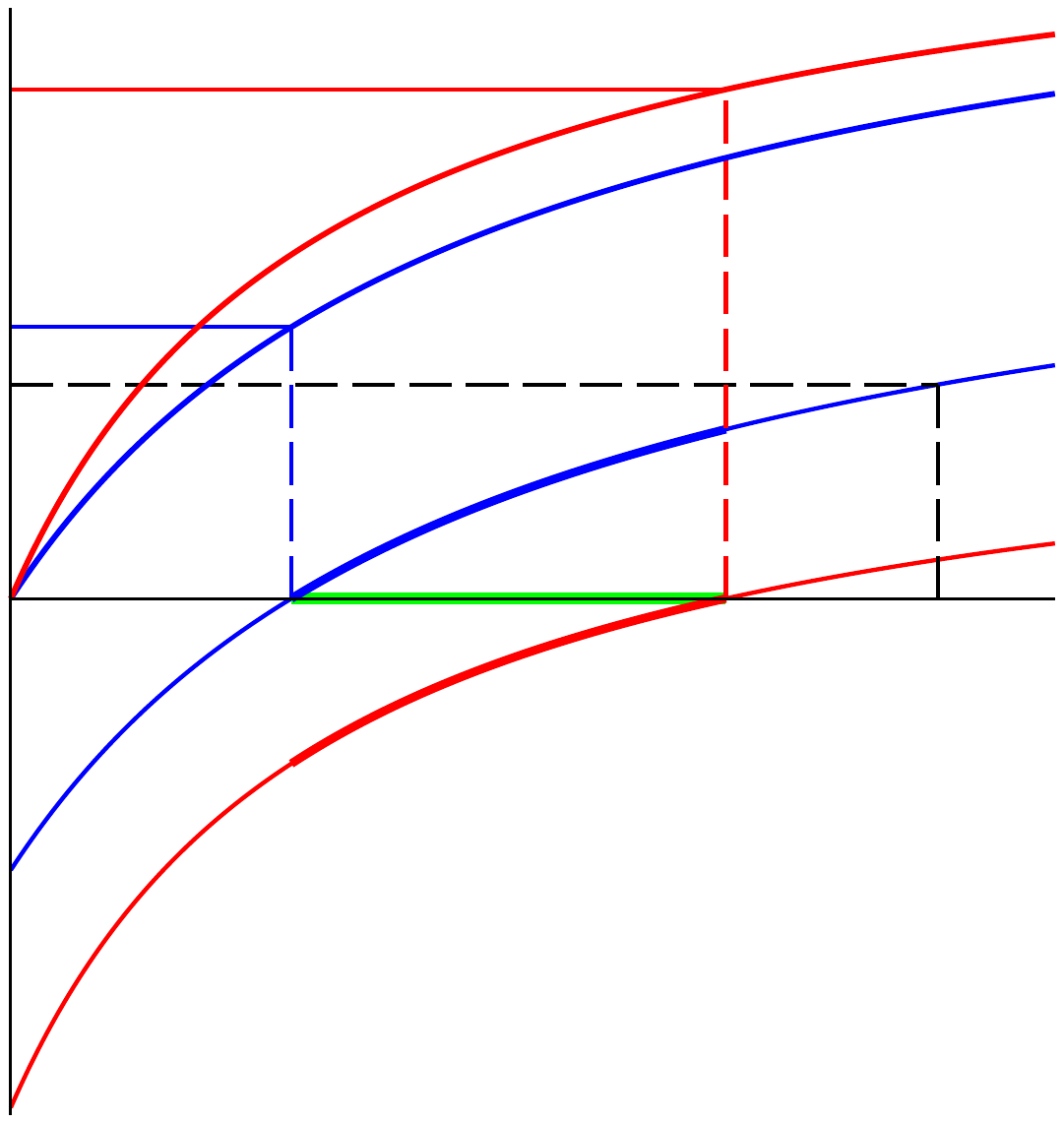}}}
\put(-0.5,5){\sc (a)}

\put(-3.88,3.23){\sc ${\color{blue}D_v}$}
\put(-3.88,3.65){\sc ${\color{red}D_u}$}
\put(1.9,4.68){\sc ${\color{red}f_u}$}
\put(1.9,3.54){\sc ${\color{blue}f_v}$}
\put(1.9,3.1){\sc ${\color{red}\varphi_u}$}
\put(1.9,2.67){\sc ${\color{blue}\varphi_v}$}
\put(-1.67,2.2){\sc ${\color{red}\lambda_u}$}
\put(0.77,2.2){\sc ${\color{blue}\lambda_v}$}
\put(-0.3,2.54){\sc ${\color{orange}I_u}$}
\put(2.5,2.37){\sc $S$}	
\put(6.7,5){\sc (b)}

\put(3.67,3.6){\sc ${\color{blue}D_v}$}
\put(3.8,3.32){\sc ${\color{black}b}$}
\put(3.67,4.43){\sc ${\color{red}D_u}$}
\put(9.4,4.72){\sc ${\color{red}f_u}$}
\put(9.4,4.16){\sc ${\color{blue}f_v}$}
\put(9.4,2.95){\sc ${\color{red}\varphi_u}$}
\put(9.4,3.55){\sc ${\color{blue}\varphi_v}$}
\put(8,2.42){\sc ${\color{red}\lambda_u}$}
\put(5.51,2.42){\sc ${\color{blue}\lambda_v}$}
\put(9.22,2.42){\sc $\lambda_b$}
\put(6.8,2.78){\sc ${\color{green}I_v}$}
\put(10.05,2.63){\sc $S$}	
\end{picture}
\end{center}
\vspace{-1.4cm}
\caption{Graphical representation of the interval $I$: (a) $I=I_u$ when $\lambda_u<\lambda_v$; (b) $I=I_v$ when $\lambda_v<\min\{\lambda_u,\lambda_b\}$.} \label{Fig_IntrvlI}		
\end{figure}

For $S\in I$, we define the biomass functions
\begin{equation}                                          \label{eqUV}
U(S):=\frac{\varphi_u(S)\left(\varphi_v(S)-b\right)}{a_u\varphi_v(S)-a_v\varphi_u(S)}  \quad \mbox{and} \quad
V(S):=-\frac{\varphi_u^2(S)\left(\varphi_v(S)-b\right)}{\varphi_v(S)\left[a_u\varphi_v(S)-a_v\varphi_u(S)\right]}.
\end{equation}
Finally, we introduce the total substrate uptake function
\begin{equation}                                           \label{eqH}
H(S):=\frac{1}{y_u}f_u(S)U(S)+\frac{1}{y_v}f_v(S)V(S).	
\end{equation}
The functions $U$ and $V$ express the candidate equilibrium biomasses in terms of the substrate concentration, whereas $H$ gives the corresponding total substrate uptake. Consequently, the determination of positive steady states reduces to a scalar substrate-balance equation. This reduction provides the basis for the analysis in the following subsection.

\subsection{Existence of steady states}          \label{ExistSSone_ESP}
A steady state is biologically meaningful if all its components are nonnegative. Following an approach related to the concept of the {\em steady-state characteristic} introduced by Lobry et al. \cite{LobryMR2005,LobryRM2006}, we characterize the steady states of model (\ref{ModFloconeEsp}) by setting its right-hand side equal to zero:
\begin{equation}                                    \label{IsoFloconeSP}
\left\{
\begin{array}{lll}
0  &=& D(S_{in}-S)-\frac{1}{y_u}f_u(S)u-\frac{1}{y_v}f_v(S)v \\[1mm]
0  &=& [f_u(S)-D_u]u-(a_u u + a_v v)u+b v   \\[1mm]
0  &=& [f_v(S)-D_v]v+(a_u u + a_v v)u-b v . 
\end{array}
\right.
\end{equation}
The second equation of (\ref{IsoFloconeSP}) shows that $u=0$ implies $v=0$. Conversely, the third equation shows that $v=0$ implies $u=0$. Hence, no boundary steady state can contain only one of the two bacterial forms.

When $u=v=0$, the first equation of (\ref{IsoFloconeSP}) gives $S=S_{in}$. Therefore, the washout equilibrium $\mathcal{E}_0=(S_{in},0,0)$ always exists.

To determine a positive steady state, we regard $\bar{S}$ as a parameter and solve the last two equations of (\ref{IsoFloconeSP}) for $\bar{u}$ and $\bar{v}$. This yields
$$
\bar{u}=U(\bar{S}),\qquad \bar{v}=V(\bar{S}).
$$
Substitution of these expressions into the first equation of (\ref{IsoFloconeSP}) reduces the steady-state problem to the scalar equation
\begin{equation}                                  \label{eqHsolsetoil}
D(S_{in}-\bar{S})=H(\bar{S}).
\end{equation}
Here, $H$ is defined by (\ref{eqH}). Any solution $\bar{S}\in I$ of (\ref{eqHsolsetoil}) therefore determines a positive steady state with $\bar{u}=U(\bar{S})$ and $\bar{v}=V(\bar{S})$.


The preceding reduction yields a complete characterization of the steady states of (\ref{ModFloconeEsp}) in the nondegenerate case $\lambda_u\neq\lambda_v$.
\begin{Proposition}                                \label{Prop-ExisSS}
Assume that Hypothesis (H1) holds. Then all biologically meaningful steady states of (\ref{ModFloconeEsp}) are those listed in Table \ref{TabSSi}. In particular, the washout equilibrium $\mathcal{E}_0$ always exists, and each solution $\bar{S}\in I$ of (\ref{eqHsolsetoil}) determines a positive steady state $\mathcal{E}_1=(\bar{S},U(\bar{S}),V(\bar{S}))$.
\end{Proposition}
\begin{table}[H]
\caption{Steady states of (\ref{ModFloconeEsp}) and their necessary and sufficient existence conditions. The interval $I$ is defined in Table \ref{TabFunct}. The functions $U$ and $V$ are defined in (\ref{eqUV}), and $H$ is defined in (\ref{eqH}).}
\label{TabSSi}
\centering
\renewcommand{\arraystretch}{1.3}
\begin{tabular}{@{}p{0.14\textwidth}@{\hspace{4pt}}p{0.30\textwidth}@{\hspace{4pt}}p{0.47\textwidth}@{}}
\hline
Steady state & Components & Existence condition \\
\hline
$\mathcal{E}_0$ & $(S_{in},0,0)$ & Always exists. \\
\hline
$\mathcal{E}_1$ & $\bigl(\bar{S},U(\bar{S}),V(\bar{S})\bigr)$ & There exists $\bar{S}\in I$ satisfying $D(S_{in}-\bar{S})=H(\bar{S})$. \\
\hline
\end{tabular}
\end{table}

\begin{proof}
The existence of the washout equilibrium $\mathcal{E}_0$ was established above. It remains to characterize the positive steady states.

Let $\mathcal{E}_1=(\bar{S},\bar{u},\bar{v})$ be a positive steady state. Adding the second and third equations of (\ref{IsoFloconeSP}) gives
\begin{equation}                                      \label{eqPhiPsi}
\varphi_u(\bar{S})\bar{u} + \varphi_v(\bar{S})\bar{v}=0,
\end{equation}
where $\varphi_u$ and $\varphi_v$ are defined in Table \ref{TabFunct}.
Because $\bar{u},\bar{v}>0$, the quantities $\varphi_u(\bar{S})$ and $\varphi_v(\bar{S})$ must have opposite signs. In particular, $\varphi_v(\bar{S})\neq0$, and (\ref{eqPhiPsi}) can be written as
\begin{equation}                                         \label{eqV-U}
\bar{v}=-\frac{\varphi_u(\bar{S})}{\varphi_v( \bar{S})}\bar{u}.
\end{equation}
Substituting (\ref{eqV-U}) into the second equation of (\ref{IsoFloconeSP}) yields
\begin{equation}                                           \label{equ}
\bar{u}=U(\bar{S}),
\end{equation}
where $U$ is defined by (\ref{eqUV}). The condition $U(\bar{S})>0$, together with the opposite signs of $\varphi_u(\bar{S})$ and $\varphi_v(\bar{S})$, is equivalent to
$$
\lambda_u<\bar{S}<\lambda_v
\quad\text{or}\quad
\lambda_v<\bar{S}<\min\{\lambda_u,\lambda_b\},
$$
that is, $\bar{S}\in I$; see Figure \ref{Fig_IntrvlI}. Substitution of (\ref{equ}) into (\ref{eqV-U}) then gives
\begin{equation}                                           \label{eqv}
\bar{v}=V(\bar{S}),
\end{equation}
where $V$ is given by (\ref{eqUV}).
Finally, substituting (\ref{equ}) and (\ref{eqv}) into the first equation of (\ref{IsoFloconeSP}) gives (\ref{eqHsolsetoil}). Conversely, every solution $\bar{S}\in I$ of (\ref{eqHsolsetoil}) yields $U(\bar{S})>0$ and $V(\bar{S})>0$, and the point $\bigl(\bar{S},U(\bar{S}),V(\bar{S})\bigr)$ satisfies all three equations in (\ref{IsoFloconeSP}). This proves the stated equivalence.
\end{proof}

Model (\ref{ModFloconeEsp}) may admit several positive steady states of type $\mathcal{E}_1$. Their number is equal to the number of solutions in $I$ of the equation $D(S_{in}-S)=H(S)$. To investigate this multiplicity, we examine the derivative of $H$. A direct calculation gives
\begin{equation}                                         \label{Hprim}
H'(S)=\frac{f_u'(\varphi_v-b)\varphi_v F_u + f_v'\varphi_u F_v}{(a_u\varphi_v-a_v\varphi_u)^2 \varphi_v^2},
\end{equation}
where
\begin{equation}                                       \label{FoncF-G}
\begin{aligned}
F_u(S)={}&\frac{D_u}{y_u}a_u\varphi_v^2
+\varphi_u(a_v\varphi_u-2a_u\varphi_v)
\left(\frac{f_v}{y_v}-\frac{\varphi_v}{y_u}\right),\\[1mm]
F_v(S)={}&\frac{D_v}{y_v}\varphi_u
\left[a_u\varphi_v(\varphi_v-2b)+a_vb\varphi_u\right]
+\varphi_v^2(a_v\varphi_u-a_ub)
\left(\frac{\varphi_u}{y_v}-\frac{f_u}{y_u}\right).
\end{aligned}
\end{equation}
These factored expressions include the contributions arising from the distinct yield coefficients. In the particular case $a_u=a_v=a$ and $y_u=y_v=1$ considered in \cite{FekihSIADS2019}, identifying $f=f_u$, $g=f_v$, $\varphi=\varphi_u$, and $\psi=\varphi_v$, one obtains
$$
F_u=aF_0,
\qquad
F_v=aG_0,
$$
where
$$
F_0=D_u\psi^2+D_v\varphi(\varphi-2\psi),\qquad G_0=\psi^2[bD_u+(D_v-D_u)\varphi]+bD_v\varphi(\varphi-2\psi).
$$
Since $(a_u\varphi_v-a_v\varphi_u)^2=a^2(\psi-\varphi)^2$, substitution into (\ref{Hprim}) recovers exactly the expression obtained in \cite{FekihSIADS2019}.

We can now state the following lemma.
\begin{Lemma}                                      \label{Lemma-Hprim}
Assume that Hypothesis \textbf{(H1)} holds.
\begin{enumerate}
\item If $\lambda_u<\lambda_v$, then $F_u(S)>0$ for all $S\in I=I_u$. Moreover, $H'(S)>0$ at every point $S\in I$ such that $F_v(S)\geqslant0$. Consequently, $H$ is increasing on $I$ whenever $F_v(S)\geqslant0$ for all $S\in I$.
\item If $\lambda_v<\lambda_u$, then $F_v(S)>0$ for all $S\in I=I_v$. Moreover, $H'(S)<0$ at every point $S\in I$ such that $F_u(S)\geqslant0$. In particular, if $y_u\geqslant y_v$, then $F_u(S)>0$ and $H'(S)<0$ for all $S\in I$.
\end{enumerate}		
\end{Lemma}
\begin{proof}
Assume first that $\lambda_u<\lambda_v$. Then, for every $S\in I_u$, one has
$$
\varphi_u>0,\qquad \varphi_v<0.
$$
It follows from (\ref{FoncF-G}) that $F_u>0$, since
$$
a_v\varphi_u-2a_u\varphi_v>0,
\qquad
\frac{f_v}{y_v}-\frac{\varphi_v}{y_u}>0.
$$
Furthermore, $(\varphi_v-b)\varphi_v>0$. Hence, the first term in the numerator of (\ref{Hprim}) is positive. The second term is nonnegative whenever $F_v\geqslant0$, because $f_v'>0$ and $\varphi_u>0$. Therefore, $H'(S)>0$ at every point at which $F_v(S)\geqslant0$.

Assume now that $\lambda_v<\lambda_u$. For every $S\in I_v$, one has
$$
\varphi_u<0,\qquad 0<\varphi_v<b.
$$
The two terms defining $F_v$ in (\ref{FoncF-G}) are positive. Indeed,
$$
a_u\varphi_v(\varphi_v-2b)+a_vb\varphi_u<0,
$$
and both factors $a_v\varphi_u-a_ub$ and $\varphi_u/y_v-f_u/y_u$ are negative. Thus, $F_v>0$. Since $\varphi_u<0$, the second term in the numerator of (\ref{Hprim}) is strictly negative. Moreover, $(\varphi_v-b)\varphi_v<0$, so the first term is nonpositive whenever $F_u\geqslant0$. Consequently, $H'(S)<0$ at every point at which $F_u(S)\geqslant0$.

Finally, if $y_u\geqslant y_v$, then
$$
\frac{f_v}{y_v}-\frac{\varphi_v}{y_u}
=\frac{D_v}{y_v}+\varphi_v\left(\frac{1}{y_v}-\frac{1}{y_u}\right)>0.
$$
Because $\varphi_u<0$ and $a_v\varphi_u-2a_u\varphi_v<0$ on $I_v$, expression (\ref{FoncF-G}) gives $F_u>0$. Hence, $H'(S)<0$ throughout $I_v$.
\end{proof}

The endpoint behavior of $H$ provides general existence and multiplicity results that do not require an explicit sign condition on $H'$.
\begin{Proposition}                                 \label{propExisE1}
Assume that Hypothesis \textbf{(H1)} holds.
\begin{enumerate}
\item Suppose that $\lambda_u<\lambda_v$, so that $I=I_u$. A positive steady state exists if and only if $S_{in}>\lambda_u$. When all the solutions of (\ref{eqHsolsetoil}) in $I_u$ are simple, their number is odd. If, in addition, $H$ is increasing on $I_u$, then the positive steady state is unique.
\item Suppose that $\lambda_v<\lambda_u$. Set $L=\min\{\lambda_u,\lambda_b\}$, so that $I=I_v$. If $S_{in}\leqslant\lambda_v$, no positive steady state exists. If $S_{in}>L$, at least one positive steady state exists and, when all the solutions are simple, their number is odd. If $\lambda_v<S_{in}<L$, then generically the system has either no positive steady state or an even number of positive steady states. At $S_{in}=L$, the formal solution $S=L$ lies outside $I_v$, so the existence of positive steady states depends on interior intersections and is not determined by Hypothesis \textbf{(H1)} alone.
\end{enumerate}
\end{Proposition}
\begin{proof}
Define
$$
G(S):=D(S_{in}-S)-H(S), \qquad S\in I.
$$
By Proposition \ref{Prop-ExisSS}, the positive steady states are in one-to-one correspondence with the zeros of $G$ in $I$.

Assume first that $\lambda_u<\lambda_v$. Since $U(\lambda_u)=V(\lambda_u)=0$, we have $H(\lambda_u)=0$. On the other hand, as $S\to\lambda_v^-$, one has $\varphi_v(S)\to0^-$ and $V(S)\to+\infty$, so that $H(S)\to+\infty$. Therefore,
$$
G(\lambda_u)=D(S_{in}-\lambda_u),
\qquad
\lim_{S\to\lambda_v^-}G(S)=-\infty.
$$
If $S_{in}>\lambda_u$, these endpoint values have opposite signs, so the intermediate value theorem guarantees at least one zero of $G$ in $I_u$. Moreover, if all zeros of $G$ in $I_u$ are simple, then $G$ changes sign at each zero; because $G(\lambda_u)>0$ and $G(S)\to-\infty$ as $S\to\lambda_v^-$, the number of zeros is odd. If $S_{in}\leqslant\lambda_u$, then $S_{in}-S<0$ for every $S\in I_u$, while $H(S)>0$; hence, $G(S)<0$ throughout $I_u$ and no positive steady state exists. Finally, if $H$ is increasing, then $G$ is strictly decreasing, and its zero is unique.

Assume now that $\lambda_v<L$. As $S\to\lambda_v^+$, one has $\varphi_v(S)\to0^+$ and $V(S)\to+\infty$, hence $H(S)\to+\infty$. At $S=L$, either $\varphi_u(L)=0$ when $L=\lambda_u$, or $\varphi_v(L)=b$ when $L=\lambda_b$. In either case, the formulas give $U(L)=V(L)=H(L)=0$.
$$
\lim_{S\to\lambda_v^+}G(S)=-\infty,
\qquad
G(L)=D(S_{in}-L).
$$
Finally, if $\lambda_v<S_{in}<L$, both the limit of $G$ at $\lambda_v^+$ and its value $G(L)$ are negative.
For parameter values at which all zeros of $G$ are simple, the graph of $H$ and the line $D(S_{in}-S)$ intersect transversely at each zero.
Since $G$ is negative at both endpoints and changes sign at each simple zero, the number of zeros is even. Hence, generically, the system has either no positive steady state or an even number of positive steady states; as parameters vary, these intersections can only be created or destroyed in pairs.
When $S_{in}=L$, $G(L)=0$ but $L\notin I_v$; thus, this boundary zero is inadmissible, and Hypothesis \textbf{(H1)} alone does not determine whether interior zeros exist.
\end{proof}
\begin{figure}[!ht]
\setlength{\unitlength}{1.0cm}
\begin{center}
\begin{picture}(5.5,4.8)(0.3,0)
\put(-3.25,0){\includegraphics[width=6cm,height=6cm]{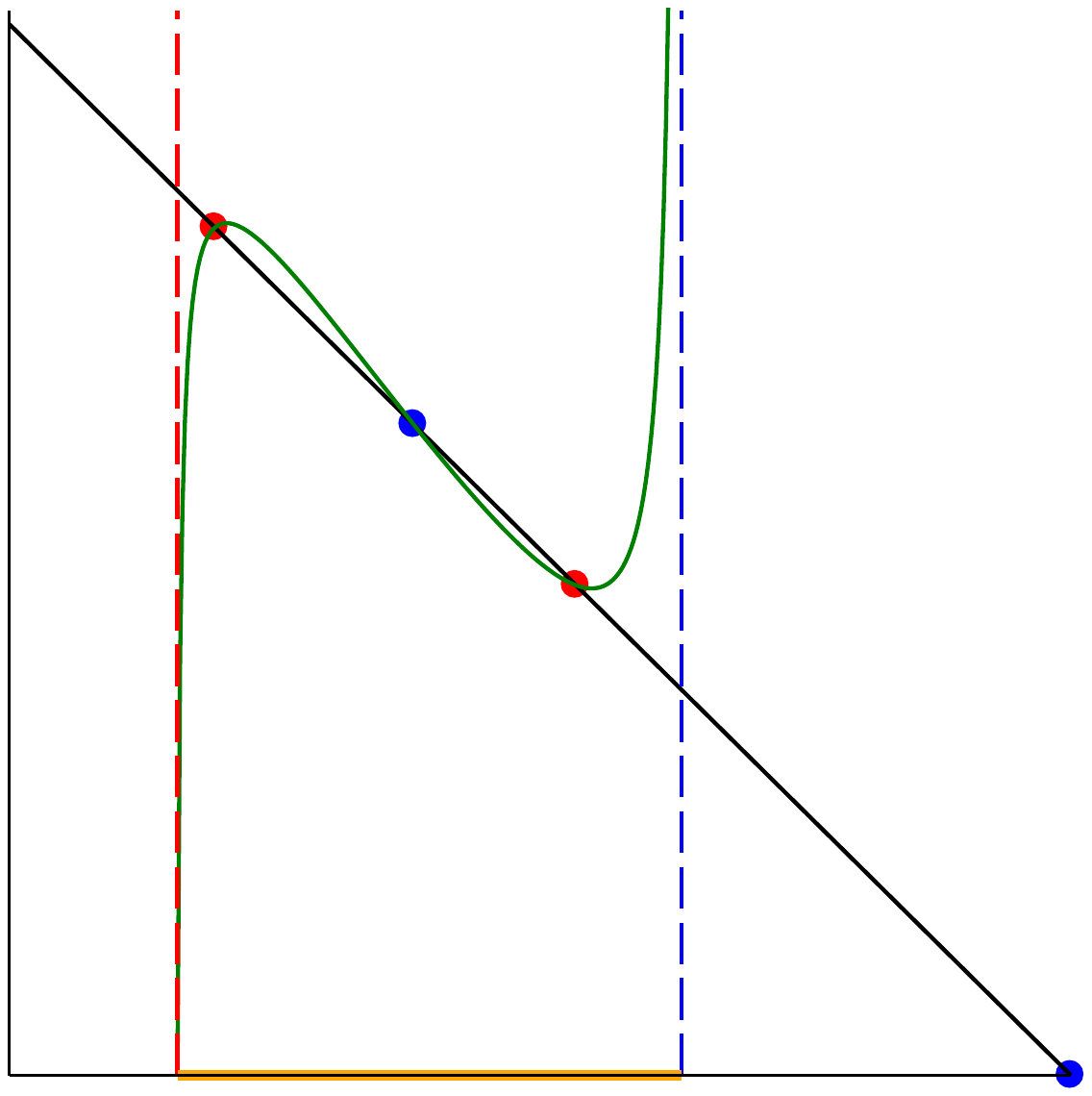}}
\put(3.35,0){{\includegraphics[width=6cm,height=6cm]{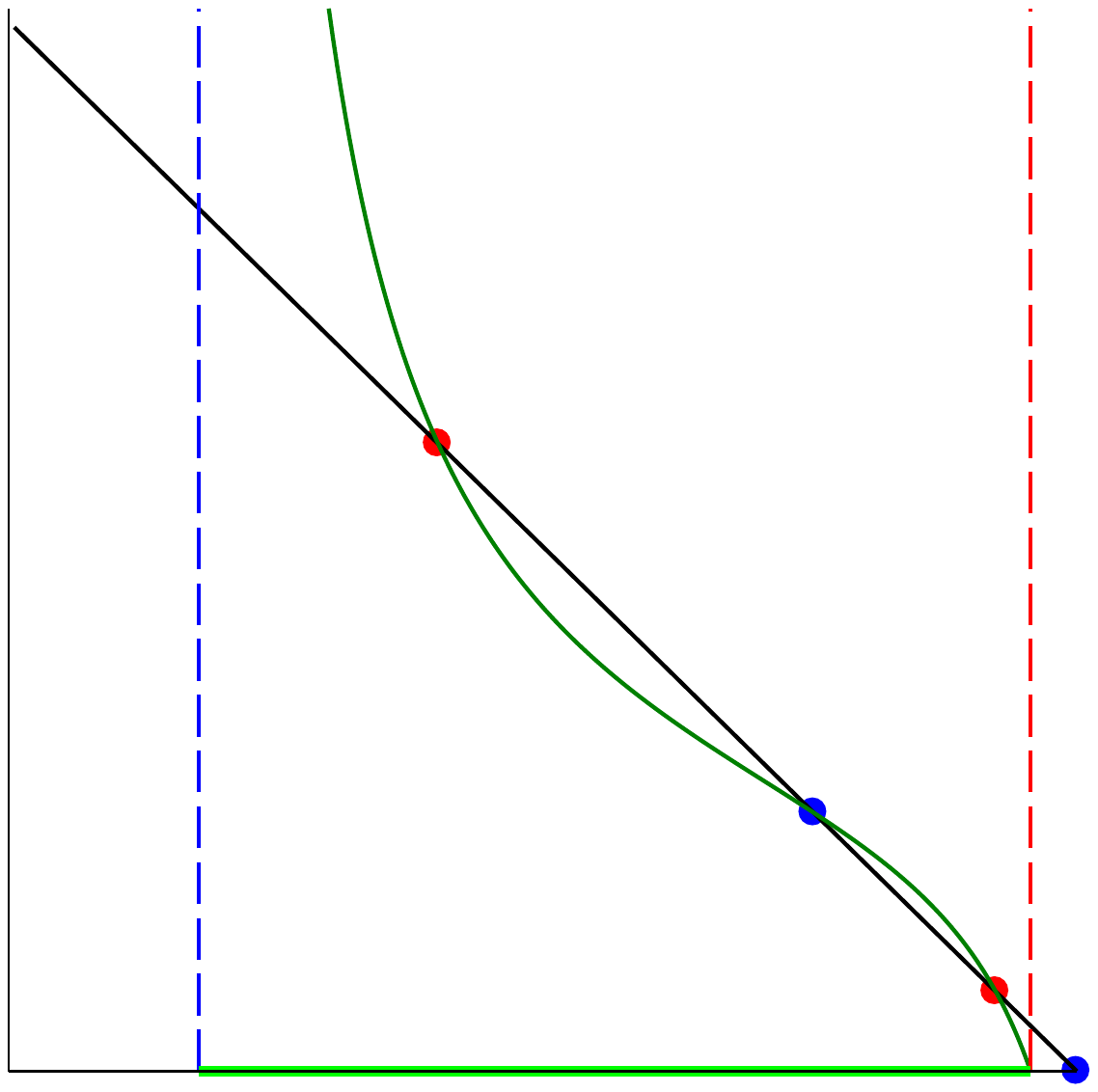}}}
\put(-0.7,4.7){\sc (a)}

\put(2.3,1.1){\sc ${\color{blue}\mathcal{E}_0}$}
\put(-1.94,4.07){\sc ${\color{red}\mathcal{E}_1^1}$}
\put(-0.94,3.38){\sc ${\color{blue}\mathcal{E}_1^2}$}
\put(-0.15,2.83){\sc ${\color{red}\mathcal{E}_1^3}$}
\put(-2.47,4.4){\sc ${\color{black}\delta}$}
\put(0.1,4.25){\sc ${\color{green!40!black}H}$}
\put(-2.19,0.7){\sc ${\color{red}\lambda_u}$}
\put(0.3,0.7){\sc ${\color{blue}\lambda_v}$}
\put(-0.84,1.05){\sc ${\color{orange}I_u}$}
\put(2.51,0.85){\sc $S$}
\put(2.3,0.68){\sc $S_{in}$}	
\put(6.3,4.7){\sc (b)}

\put(8.9,1.1){\sc ${\color{blue}\mathcal{E}_0}$}
\put(5.82,3.3){\sc ${\color{red}\mathcal{E}_1^1}$}
\put(7.65,2.){\sc ${\color{blue}\mathcal{E}_1^2}$}
\put(8.48,1.4){\sc ${\color{red}\mathcal{E}_1^3}$}
\put(4.15,4.4){\sc ${\color{black}\delta}$}
\put(5.45,4.25){\sc ${\color{green!40!black}H}$}
\put(4.55,0.7){\sc ${\color{blue}\lambda_v}$}
\put(8.62,0.7){\sc ${\color{red}\lambda_u}$}
\put(6.65,1.05){\sc ${\color{green}I_v}$}
\put(9.1,0.85){\sc $S$}
\put(8.9,0.68){\sc $S_{in}$}
\end{picture}
\end{center}
\vspace{-1.3cm}
\caption{Schematic intersections of the line $\delta(S)=D(S_{in}-S)$ with the graph of $H$: (a) $I=I_u$ when $\lambda_u<\lambda_v$; (b) $I=I_v$ when $\lambda_v<\min\{\lambda_u,\lambda_b\}$. The stability classification indicated by the colors is discussed in the following subsection.} \label{Fig_Exststbl}				
\end{figure}
Figure \ref{Fig_Exststbl} illustrates how positive steady states arise as intersections of the line $\delta(S)=D(S_{in}-S)$ with the graph of $H$. In particular, three positive steady states may occur both when $I=I_u$ and when $I=I_v$.
\subsection{Stability of steady states}       \label{Subsec_stbloneesp}
We now investigate the local stability of the steady states of model (\ref{ModFloconeEsp}). Throughout the paper, LES denotes local exponential stability.
The Jacobian matrix of (\ref{ModFloconeEsp}) at $(S,u,v)$ is
\begin{equation}                                  \label{MatxJ_oneesp}
\mathcal{J}=\left[
\begin{array}{ccc}
-D-\frac{1}{y_u}f'_u(S)u-\frac{1}{y_v}f'_v(S)v & -\frac{1}{y_u}f_u(S) & -\frac{1}{y_v}f_v(S) \\
f'_u(S)u  &\varphi_u(S)-2a_uu-a_vv & -a_vu+b                       \\
f'_v(S)v  & 2a_uu+a_vv             &\varphi_v(S)+a_vu-b
\end{array}
\right].
\end{equation}
We first characterize the stability of the washout equilibrium.
\begin{Proposition}                                \label{CondStbl_E0}
The washout equilibrium $\mathcal{E}_0$ is LES if and only if
$$
f_u(S_{in})<D_u
\qquad\text{and}\qquad
f_v(S_{in})<D_v+b.
$$
If $\lambda_u$ is finite (with $\lambda_b$ defined as in Table \ref{TabFunct}), this condition is equivalently written as
$$
S_{in}<\min\{\lambda_u,\lambda_b\}.
$$
\end{Proposition}
\begin{proof}
At $\mathcal{E}_0=(S_{in},0,0)$, the Jacobian matrix (\ref{MatxJ_oneesp}) becomes
$$
\mathcal{J}_0=
\begin{bmatrix}
-D & -\dfrac{f_u(S_{in})}{y_u} & -\dfrac{f_v(S_{in})}{y_v}\\[2mm]
0  & \varphi_u(S_{in})         & b\\
0  & 0                          & \varphi_v(S_{in})-b
\end{bmatrix}.
$$
The matrix $\mathcal{J}_0$ is upper triangular, so its eigenvalues are
$$
-D,\qquad \varphi_u(S_{in})=f_u(S_{in})-D_u, \qquad
\varphi_v(S_{in})-b=f_v(S_{in})-D_v-b.
$$
Because $D>0$, all three eigenvalues have negative real parts if and only if
$$
f_u(S_{in})<D_u
\qquad\text{and}\qquad
f_v(S_{in})<D_v+b.
$$
By strict monotonicity, the first inequality is equivalent to $S_{in}<\lambda_u$ whenever the finite threshold $\lambda_u$ exists; if it does not, then $f_u(S_{in})<D_u$ holds for every finite $S_{in}$. By the convention in Table \ref{TabFunct}, the second inequality is equivalent to $S_{in}<\lambda_b$, including the case $\lambda_b=+\infty$. Thus, when $\lambda_u$ is finite, the two conditions reduce to $S_{in}<\min\{\lambda_u,\lambda_b\}$, as claimed.
\end{proof}
We next consider a positive steady state $\mathcal{E}_1=(\bar{S},\bar{u},\bar{v})$. At this equilibrium, write the Jacobian matrix as
\begin{equation}                                 \label{jacb_matrx_E1} 
\mathcal{J}_1=\left[
\begin{array}{ccc}
-m_{11} & -m_{12} & -m_{13}       \\
m_{21}  & -m_{22} &  a_{23}       \\
m_{31}  &  m_{32} & -m_{33}    
\end{array}
\right].
\end{equation}
where the entries are given as follows:
\begin{equation*}
\begin{aligned}
m_{11}&=D+\frac{f'_u(\bar{S})\bar{u}}{y_u}
          +\frac{f'_v(\bar{S})\bar{v}}{y_v},
&m_{12}&=\frac{f_u(\bar{S})}{y_u},
&m_{13}&=\frac{f_v(\bar{S})}{y_v},\\
m_{21}&=f'_u(\bar{S})\bar{u},
&m_{31}&=f'_v(\bar{S})\bar{v},
&m_{32}&=2a_u\bar{u}+a_v\bar{v},\\
m_{22}&=-\varphi_u(\bar{S})+2a_u\bar{u}+a_v\bar{v},
&a_{23}&=b-a_v\bar{u},
&m_{33}&=b-a_v\bar{u}-\varphi_v(\bar{S}).
\end{aligned}
\end{equation*}
The characteristic polynomial of $\mathcal{J}_1$ is
$$
P_1(\lambda)=\lambda^3+c_1\lambda^2+c_2\lambda+c_3,
$$
where
\begin{align*}
c_1={}&m_{11}+m_{22}+m_{33},\\
c_2={}&m_{11}(m_{22}+m_{33})+m_{12}m_{21}+m_{13}m_{31}
       +m_{22}m_{33}-a_{23}m_{32},\\
c_3={}&m_{11}(m_{22}m_{33}-a_{23}m_{32})+m_{21}(m_{12}m_{33}+m_{13}m_{32})+m_{31}(m_{12}a_{23}+m_{13}m_{22}).
\end{align*}
The Routh--Hurwitz criterion gives the following necessary and sufficient conditions for $\mathcal{E}_1$ to be LES:
\begin{equation}                                 \label{Cond_Routh_E1}
c_1>0,\qquad c_2>0,\qquad c_3>0,
\qquad c_4:=c_1c_2-c_3>0.
\end{equation}
We first establish that $c_1>0$ and record the signs of the Jacobian entries used in the subsequent analysis.
\begin{Lemma}                               \label{lemma_mijpostv_one}
The quantities $m_{11}$, $m_{12}$, $m_{13}$, $m_{21}$, $m_{22}$, $m_{31}$, $m_{32}$, and $m_{33}$ are positive. The coefficient $a_{23}$ may have either sign. In particular, $c_1>0$.
\end{Lemma}
\begin{proof}
Hypothesis \textbf{(H1)}, positivity of the parameters, and $\bar{S},\bar{u},\bar{v}>0$ imply that $m_{11}$, $m_{12}$, $m_{13}$, $m_{21}$, $m_{31}$, and $m_{32}$ are positive.

At the steady state $\mathcal{E}_1$, the second equation of (\ref{ModFloconeEsp}) gives
$$
0=\varphi_u(\bar{S})\bar{u}
  -(a_u\bar{u}+a_v\bar{v})\bar{u}+b\bar{v}
  =-m_{22}\bar{u}+a_u\bar{u}^2+b\bar{v}.
$$
Dividing by $\bar{u}>0$ gives
$$
m_{22}=a_u\bar{u}+b\frac{\bar{v}}{\bar{u}}>0.
$$
Likewise, the third steady-state equation gives
$$
0=\varphi_v(\bar{S})\bar{v}
  +(a_u\bar{u}+a_v\bar{v})\bar{u}-b\bar{v}
  =-m_{33}\bar{v}+a_u\bar{u}^2,
$$
and hence
$$
m_{33}=a_u\frac{\bar{u}^2}{\bar{v}}>0.
$$
In contrast, $a_{23}=b-a_v\bar{u}$ may have either sign. Finally,
$$
c_1=m_{11}+m_{22}+m_{33}>0,
$$
which completes the proof.
\end{proof}
The next proposition expresses $c_3$ in terms of the slopes of $H$ and the substrate-balance line $\delta(S)=D(S_{in}-S)$. Since $\delta'(S)=-D$, the relevant slope difference is governed by $D+H'(\bar{S})$.
\begin{Proposition}                                    \label{C3_expr}
At every positive steady state $\mathcal{E}_1=(\bar{S},\bar{u},\bar{v})$, one has
$$
\det(\mathcal{J}_1)
=\varphi_u(\bar{S})\bigl(\varphi_v(\bar{S})-b\bigr)
\bigl(D+H'(\bar{S})\bigr),
$$
and consequently
$$
c_3=-\det(\mathcal{J}_1)
=\varphi_u(\bar{S})\bigl(b-\varphi_v(\bar{S})\bigr)
\bigl(D+H'(\bar{S})\bigr).
$$
\end{Proposition}
\begin{proof}
Let $F_1,F_2,F_3$ denote the three components of the vector field in (\ref{ModFloconeEsp}), and introduce the lower-right block of $\mathcal{J}_1$,
$$
B:=\left.\frac{\partial(F_2,F_3)}{\partial(u,v)}\right|_{\mathcal{E}_1}
=\begin{bmatrix}
-m_{22} & a_{23}\\
m_{32}  & -m_{33}
\end{bmatrix}.
$$
Set $A=a_u\bar{u}+a_v\bar{v}$. The last two steady-state equations give
$$
\varphi_u(\bar{S})=A-b\frac{\bar{v}}{\bar{u}},
\qquad
\varphi_v(\bar{S})-b=-A\frac{\bar{u}}{\bar{v}}.
$$
Using the expressions for $m_{22}$ and $m_{33}$ obtained in Lemma \ref{lemma_mijpostv_one}, we find
\begin{align*}
\det B
&=m_{22}m_{33}-a_{23}m_{32}\\
&=\left(a_u\bar{u}+b\frac{\bar{v}}{\bar{u}}\right)
  a_u\frac{\bar{u}^2}{\bar{v}}
  -(b-a_v\bar{u})(2a_u\bar{u}+a_v\bar{v})\\
&=A^2\frac{\bar{u}}{\bar{v}}-Ab\\
&=-\varphi_u(\bar{S})\bigl(\varphi_v(\bar{S})-b\bigr).
\end{align*}
In particular, $B$ is nonsingular because $\bar{S}\in I$ implies $\varphi_u(\bar{S})\neq0$ and $\varphi_v(\bar{S})\neq b$.

For each $S\in I$, the equilibrium biomass functions $U$ and $V$ satisfy
$$
F_2(S,U(S),V(S))=F_3(S,U(S),V(S))=0.
$$
Differentiating these identities at $S=\bar{S}$ yields
$$
B
\begin{bmatrix}U'(\bar{S})\\ V'(\bar{S})\end{bmatrix}
+
\begin{bmatrix}
f'_u(\bar{S})\bar{u}\\
f'_v(\bar{S})\bar{v}
\end{bmatrix}=0.
$$
Writing the Jacobian in block form as
$$
\mathcal{J}_1=
\begin{bmatrix}
\partial_SF_1 & \partial_{(u,v)}F_1\\
\partial_S(F_2,F_3) & B
\end{bmatrix}_{\mathcal{E}_1},
$$
set
$$
p=\partial_SF_1,\qquad
r=\partial_{(u,v)}F_1,
\qquad q=\partial_S(F_2,F_3),
$$
where $r$ is a row vector and $q$ is a column vector. Since $B$ is
invertible, premultiplication by the block matrix
$$
\mathcal{L}=\begin{bmatrix}
1&-rB^{-1}\\
0&I_2
\end{bmatrix},
\qquad \det \mathcal{L}=1,
$$
does not change the determinant. Moreover,
$$
\mathcal{L}\mathcal{J}_1=
\begin{bmatrix}
p-rB^{-1}q&0\\
q&B
\end{bmatrix}_{\mathcal{E}_1}.
$$
The matrix on the right is block lower triangular. Therefore, its
determinant is the product of the determinants of its diagonal blocks,
and hence
$$
\det(\mathcal{J}_1)
=\det B\left[\partial_SF_1
-\partial_{(u,v)}F_1\,B^{-1}\partial_S(F_2,F_3)\right]_{\mathcal{E}_1}.
$$
The scalar factor in brackets is the derivative of
$$
F_1(S,U(S),V(S))=D(S_{in}-S)-H(S)
$$
at $S=\bar{S}$. Hence,
$$
\det(\mathcal{J}_1)
=\det B\bigl(-D-H'(\bar{S})\bigr)
=\varphi_u(\bar{S})\bigl(\varphi_v(\bar{S})-b\bigr)
 \bigl(D+H'(\bar{S})\bigr).
$$
Finally, because $c_3$ is the constant term of
$P_1(\lambda)=\det(\lambda I-\mathcal{J}_1)$ in dimension three,
$c_3=-\det(\mathcal{J}_1)$. This proves the result.
\end{proof}
Unlike $c_3$, the sign of $c_4$ is not determined by the slope of $H$ alone. It depends on the full Jacobian, including the equilibrium biomasses and the derivatives of the growth functions. We therefore give an explicit expression for $c_4$.
\begin{Proposition}                                 \label{pro_case12}
At every positive steady state, the Routh--Hurwitz quantity $c_4=c_1c_2-c_3$ is given by
\begin{align*}
c_4={}&(m_{11}+m_{22})
\left[(m_{22}+m_{33})(m_{11}+m_{33})+m_{12}m_{21}\right]\\
&+m_{13}\left[m_{31}(m_{11}+m_{33})-m_{21}m_{32}\right]
-a_{23}\left[m_{12}m_{31}+m_{32}(m_{22}+m_{33})\right].
\end{align*}
This expression contains positive terms as well as terms whose signs are not fixed by Hypothesis \textbf{(H1)} and Lemma \ref{lemma_mijpostv_one}; thus, those sign conditions alone do not determine the sign of $c_4$.
\end{Proposition}
\begin{proof}
Substituting the expressions for $c_1$, $c_2$, and $c_3$ derived above, we obtain
$$
c_1c_2=(m_{11}+m_{22}+m_{33})\bigl[(m_{11}+m_{22})(m_{11}+m_{33})+m_{12}m_{21}+m_{13}m_{31}-a_{23}m_{32}\bigr].
$$
Subtracting
$$
c_3=m_{11}(m_{22}m_{33}-a_{23}m_{32})
+m_{21}(m_{12}m_{33}+m_{13}m_{32})
+m_{31}(m_{12}a_{23}+m_{13}m_{22})
$$
and collecting like terms gives
\begin{align*}
c_4={}&(m_{11}+m_{22})\left[(m_{22}+m_{33})(m_{11}+m_{33})+m_{12}m_{21}\right]\\
&+m_{13}\left[m_{31}(m_{11}+m_{33})-m_{21}m_{32}\right]
-a_{23}\left[m_{12}m_{31}+m_{32}(m_{22}+m_{33})\right],
\end{align*}
which agrees with the factorized expression in the proposition. Although the entries listed in Lemma \ref{lemma_mijpostv_one} are positive, the term $-m_{13}m_{21}m_{32}$ is negative, and the term multiplied by $a_{23}$ has no fixed sign. The sign of $c_4$ must therefore be assessed using the full expression, with the model parameters and equilibrium specified.
\end{proof}
\begin{Proposition}                                  \label{pro_case1}
Let $\mathcal{E}_1=(\bar{S},\bar{u},\bar{v})$ be a positive steady state.
\begin{enumerate}
\item If $\bar{S}\in I_u$ and $H'(\bar{S})<-D$, then $\mathcal{E}_1$ is unstable.
\item If $\bar{S}\in I_v$ and $H'(\bar{S})>-D$, then $\mathcal{E}_1$ is unstable.
\item If $H'(\bar{S})=-D$, then $c_3=0$ and $\mathcal{E}_1$ is nonhyperbolic.
\end{enumerate}
\end{Proposition}
\begin{proof}
If $\bar{S}\in I_u$, then $\varphi_u(\bar{S})>0$ and $b-\varphi_v(\bar{S})>0$. Proposition \ref{C3_expr} therefore shows that $c_3$ has the same sign as $D+H'(\bar{S})$. When $H'(\bar{S})<-D$, we have $c_3<0$. Since $P_1(0)=c_3<0$ and $P_1(\lambda)\to+\infty$ as $\lambda\to+\infty$, $P_1$ has a positive real root, so $\mathcal{E}_1$ is unstable.

If $\bar{S}\in I_v$, then $\varphi_u(\bar{S})<0$ and $b-\varphi_v(\bar{S})>0$, so $c_3$ has the opposite sign to $D+H'(\bar{S})$. Thus, $H'(\bar{S})>-D$ again implies $c_3<0$ and hence a positive real eigenvalue. If $H'(\bar{S})=-D$, then $c_3=0$ by Proposition \ref{C3_expr}; zero is an eigenvalue and $\mathcal{E}_1$ is nonhyperbolic.
\end{proof}
\begin{Proposition}                                  \label{pro_case2}
Let $\mathcal{E}_1=(\bar{S},\bar{u},\bar{v})$ be a positive steady state.
\begin{enumerate}
\item If $\bar{S}\in I_u$, then $\mathcal{E}_1$ is LES if and only if
$$
H'(\bar{S})>-D
\qquad\text{and}\qquad
c_4>0.
$$
\item If $\bar{S}\in I_v$, then $\mathcal{E}_1$ is LES if and only if
$$
H'(\bar{S})<-D
\qquad\text{and}\qquad
c_4>0.
$$
\end{enumerate}
\end{Proposition}
\begin{proof}
By Lemma \ref{lemma_mijpostv_one}, $c_1>0$. For $\bar{S}\in I_u$, Proposition \ref{C3_expr} shows that $c_3>0$ if and only if $H'(\bar{S})>-D$. For $\bar{S}\in I_v$, the factor $\varphi_u(\bar{S})[b-\varphi_v(\bar{S})]$ is negative, so $c_3>0$ if and only if $H'(\bar{S})<-D$.

Once $c_1>0$, $c_3>0$, and $c_4=c_1c_2-c_3>0$, one automatically has
$$
c_2>\frac{c_3}{c_1}>0.
$$
Thus, in either interval, the stated slope condition and $c_4>0$ imply all the Routh--Hurwitz conditions in (\ref{Cond_Routh_E1}), and are also necessary for them.
\end{proof}
The slope condition on $H$ determines the sign of $c_3$. By contrast, a change in the sign of $c_4$ can cause stability to be lost or regained without a collision of equilibria. We illustrate this mechanism numerically in the next subsection.
\subsection{Numerical simulations}        \label{subsec:NumSim_onespc}
This subsection illustrates how the asymptotic dynamics of model (\ref{ModFloconeEsp}) change as the operating parameter $S_{in}$ varies, with all other parameters held fixed. We take the growth functions $f_u$ and $f_v$ to be of Monod form:
\begin{equation}                                       \label{eqfu_fv}
f_u(S)=\frac{m_uS}{k_u+S}\quad\mbox{and} \quad f_v(S)=\frac{m_vS}{k_v+S},
\end{equation}
Here, for $i\in\{u,v\}$, $m_i$ and $k_i$ denote the maximum specific growth rate and the half-saturation constant, respectively. The parameter values used in the simulations are listed in Table \ref{Tab-Allpar}.


\begin{figure}[!ht]
\setlength{\unitlength}{1.0cm}
\begin{center}
\begin{picture}(5.5,5)(0.3,0)
\put(-3.25,0){\includegraphics[width=6cm,height=6cm]{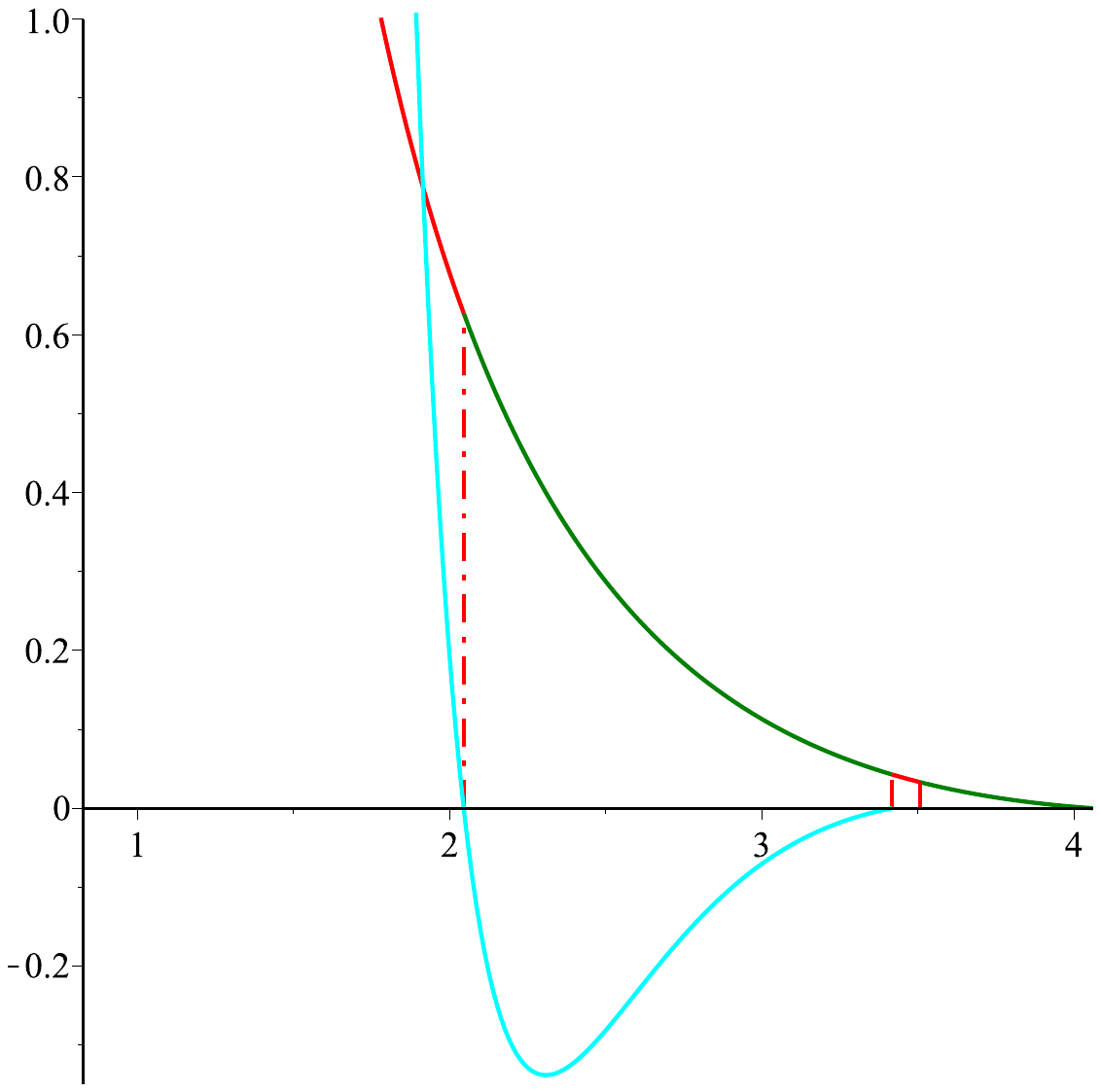}}
\put(3.35,0){{\includegraphics[width=6cm,height=6cm]{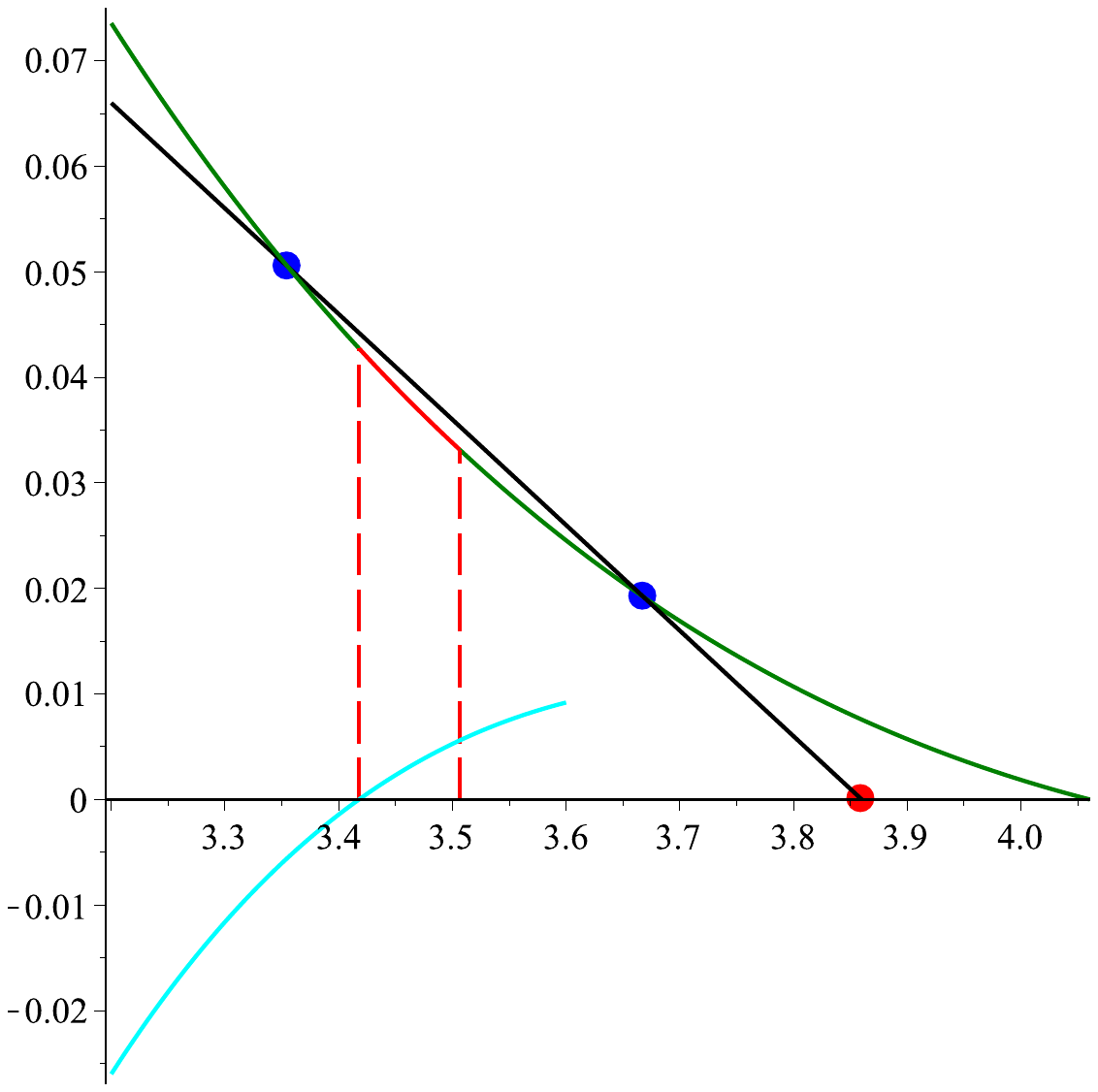}}}
\put(-0.5,4.8){\sc (a)}

\put(-0.81,4.4){\sc ${\color{cyan}c_4}$}
\put(-0.03,2.83){\sc ${\color{green!40!black}H}$}
\put(2.52,1.88){\sc $S$}
\put(1.57,1.62){\sc $S^1$}
\put(1.27,1.62){\sc $S^2$}
\put(-0.6,1.62){\sc $S^3$}	
\put(6.1,4.8){\sc (b)}

\put(5.84,3.33){\sc $\delta$}
\put(7.77,1.64){\sc ${\color{red}\mathcal{E}_0}$}
\put(5,3.9){\sc ${\color{blue}\mathcal{E}_1^1}$}
\put(6.8,2.72){\sc ${\color{blue}\mathcal{E}_1^2}$}
\put(4.81,1.4){\sc ${\color{cyan}c_4}$}
\put(4.55,4.35){\sc ${\color{green!40!black}H}$}
\put(5.82,1.57){\sc $S^1$}
\put(5.35,1.57){\sc $S^2$}
\put(9.12,1.88){\sc $S$}
\end{picture}
\end{center}
\vspace{-1.4cm}
\caption{(a) The graphs of $H(S)$ and $c_4(S)$ and the corresponding positive-equilibrium branches; (b) a magnified view for $3.2<S<\lambda_u$ at $S_{in}=3.86$.} \label{Fig_Cond_C4}
\end{figure}

To illustrate Proposition \ref{pro_case2}, we evaluate $c_4$ along the positive-equilibrium branches, parameterized by the substrate concentration $S$. Figure \ref{Fig_Cond_C4} shows two zeros, denoted by $S^2$ and $S^3$, with $S^3<S^2$. In particular,
$c_4(S)>0$ on $\left(\lambda_v,S^3\right)\cup\left(S^2,\lambda_u\right)$ and $c_4(S)<0$ on $\left(S^3,S^2\right)$.
The value $S^1$, defined by $H'(S^1)=-D$, is a fold of the positive-equilibrium curve, since
$$
\frac{dS_{in}}{dS}=1+\frac{H'(S)}{D}.
$$
For $i=1,2,3$, the corresponding critical feed concentrations are obtained from the steady-state relation $H(S)=D(S_{in}-S)$ and are given by:
\begin{equation*}
S^i_{in}=\frac{1}{D}H\left(S^i\right) +S^i.
\end{equation*}
\begin{figure}[!ht]
\setlength{\unitlength}{1.0cm}
\begin{center}
\begin{picture}(5.5,5)(0.3,0)
\put(-3.25,0){\includegraphics[width=6cm,height=6cm]{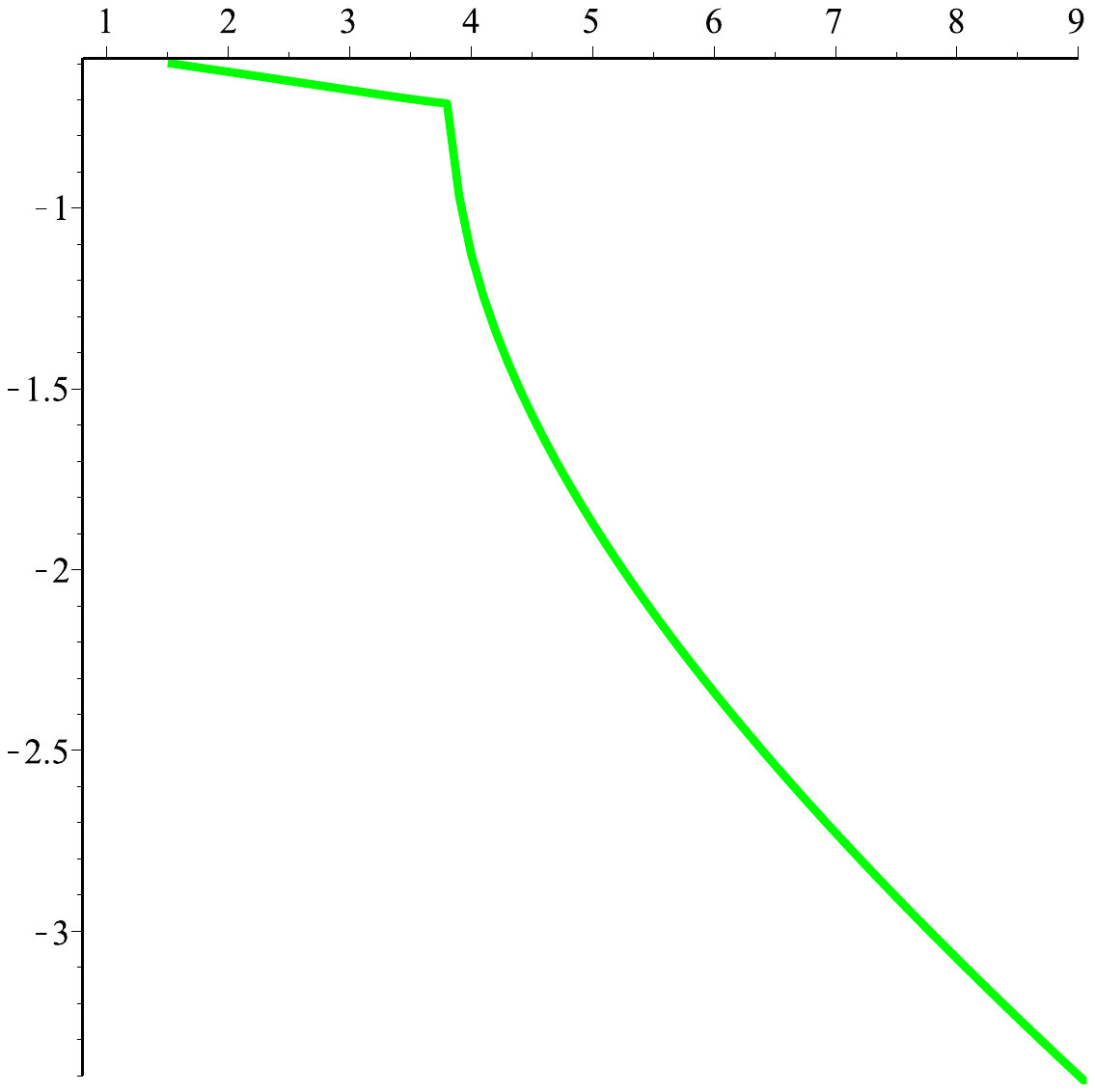}}
\put(3.35,0){{\includegraphics[width=6cm,height=6cm]{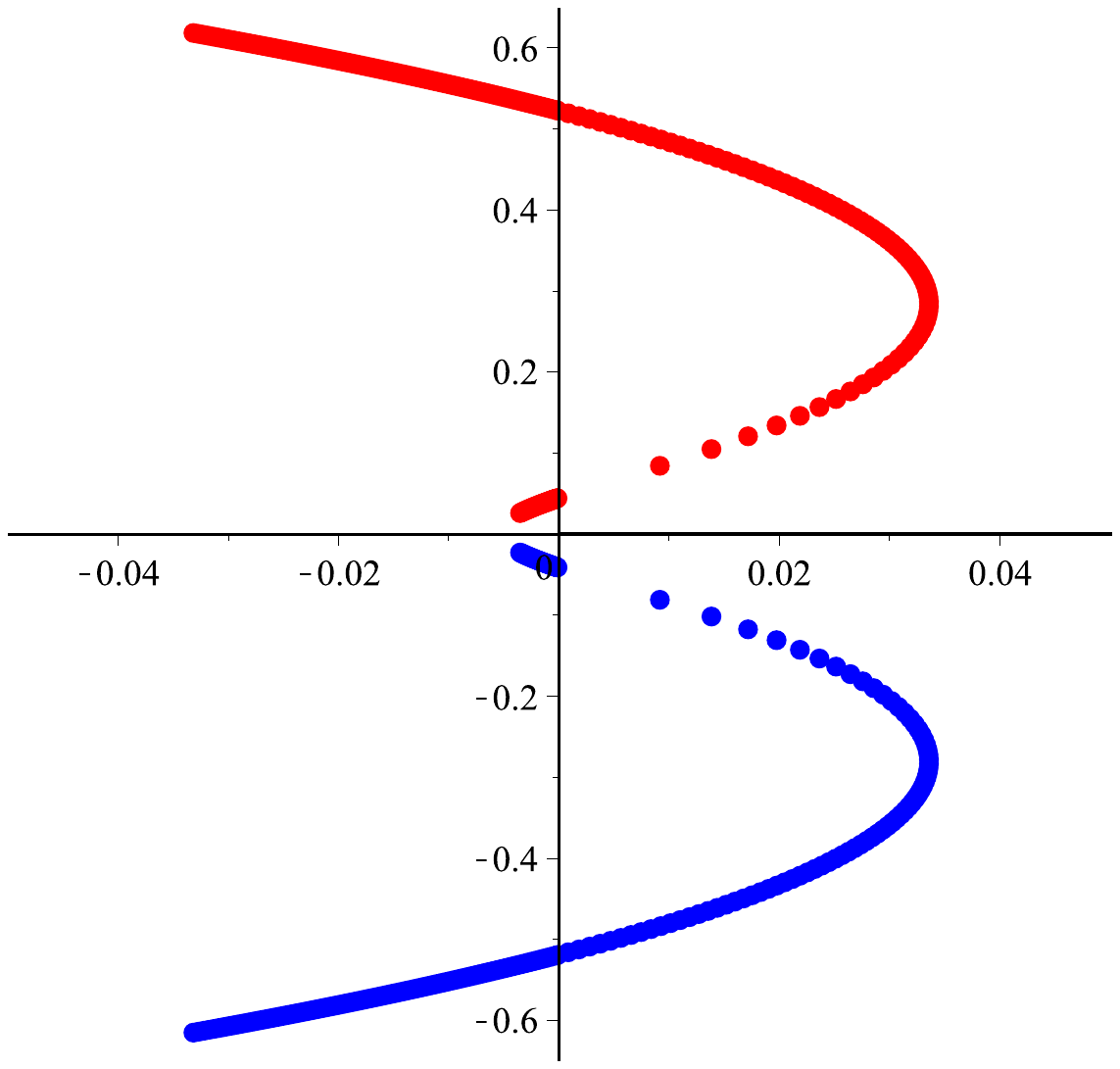}}}
\put(-0.5,5){\sc (a)}

\put(0.17,2.83){\sc ${\color{green}\mu_1}$}
\put(2.51,4.5){\sc $S_{in}$}
\put(6.1,5){\sc (b)}

\put(4.8,4.55){\sc ${\color{red}\mu_2}$}
\put(6.5,3){\sc {\color{red}\vector(2,1){0.4}}}
\put(4.8,1.17){\sc ${\color{blue}\mu_3}$}
\put(6.5,2.42){\sc {\color{blue}\vector(2,-1){0.4}}}

\put(9.15,2.7){\sc $\alpha(S_{in})$}
\put(6.45,4.5){\sc $\beta(S_{in})$}
\end{picture}
\end{center}
\vspace{-1.4cm}
\caption{Eigenvalues of $\mathcal{J}_1$ at $\mathcal{E}_1$ as functions of $S_{in}$: (a) the real eigenvalue; (b) the real and imaginary parts of the complex-conjugate pair.} \label{Fig_VPsE1}
\end{figure}

\begin{figure}[!ht]
\setlength{\unitlength}{1.0cm}
\begin{center}
\begin{picture}(5.5,5)(0.8,0)
\put(-4.25,0){\includegraphics[width=8cm,height=10cm]{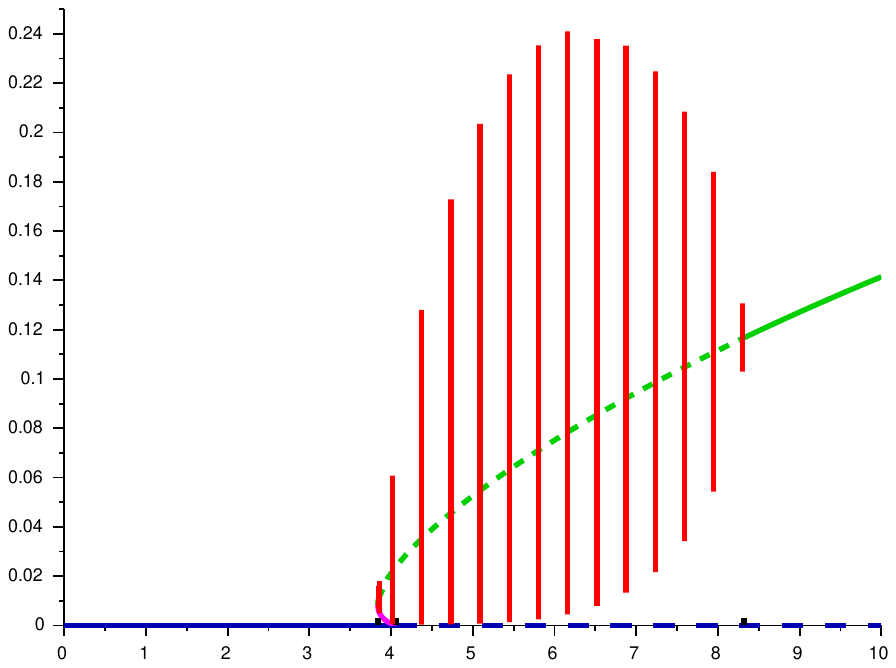}}
\put(3.35,0){{\includegraphics[width=8cm,height=10cm]{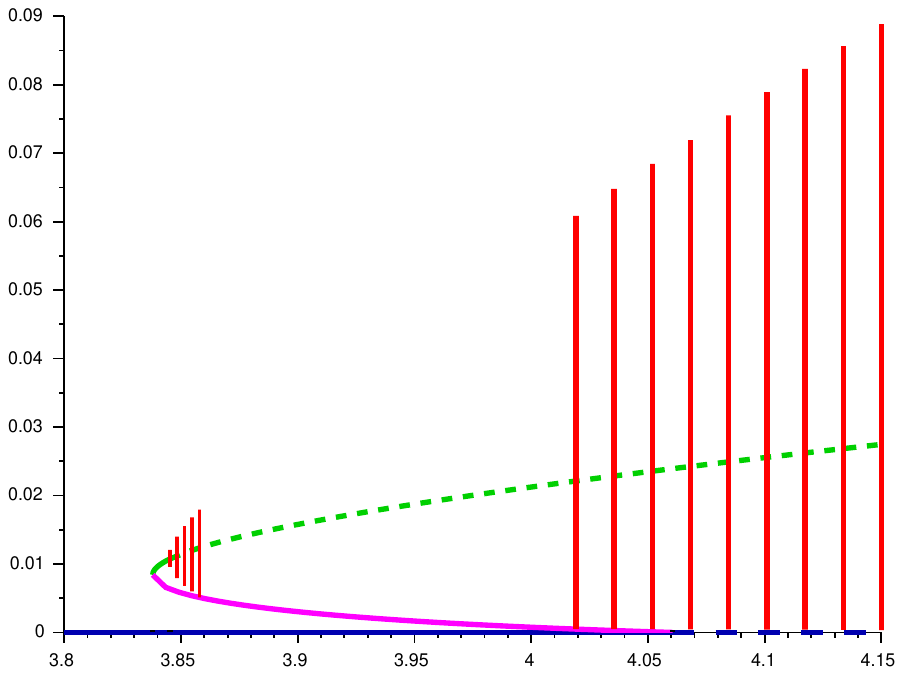}}}
\put(-0.5,4.85){\sc (a)}

\put(-3,4.59){\sc $U$}
\put(2,3.1){\sc ${\color{green}\mathcal{E}_1^1}$}
\put(-1.2,1.13){\sc ${\color{magenta}\mathcal{E}_1^2}$}
\put(1.5,1.13){\sc ${\color{blue}\mathcal{E}_0}$}
\put(-2,1.13){\sc ${\color{blue}\mathcal{E}_0}$}

\put(2.51,0.96){\sc $S_{in}$}

\put(7.1,4.85){\sc (b)}

\put(4.6,4.59){\sc $U$}
\put(4.9,1.13){\sc ${\color{blue}\mathcal{E}_0}$}
\put(7,1.95){\sc ${\color{green}\mathcal{E}_1^1}$}
\put(7,1.25){\sc ${\color{magenta}\mathcal{E}_1^2}$}

\put(10.1,0.96){\sc $S_{in}$}
\end{picture}
\end{center}
\vspace{-1.3cm}
\caption{Projection onto the $U$-component of the one-parameter bifurcation diagram for $S_{in}\in[0,10]$. Panel (a) shows the two Hopf points; panel (b) magnifies $S_{in}\in[3.8,4.15]$, including the first Hopf point and both homoclinic bifurcations. Solid and dashed curves represent locally exponentially stable and unstable steady states, respectively.} \label{Fig_DB_U}
\end{figure}

We now examine the stability changes at $S^2_{in}$ and $S^3_{in}$ by computing the eigenvalues of $\mathcal{J}_1$ in (\ref{jacb_matrx_E1}) along the positive-equilibrium branch. Over the range shown in Figure \ref{Fig_VPsE1}, one eigenvalue, denoted by $\mu_1(S_{in})$, is real and negative, while the other two form a complex-conjugate pair,
\begin{equation*}
\mu_{2,3}(S_{in})=\alpha(S_{in})\pm i\beta(S_{in}).
\end{equation*}
At $S_{in}=S^2_{in}$, $\alpha(S^2_{in})=0$ and $\beta(S^2_{in})\neq0$. The crossing is transversal, with
\begin{equation*}
\frac{d\alpha}{dS_{in}}\left(S^2_{in}\right)>0.
\end{equation*}
Consequently, $\mathcal{E}_1^1$ is LES for $S_{in}\in(S^1_{in},S^2_{in})$ and is a saddle-focus for $S_{in}\in(S^2_{in},S^3_{in})$. Numerical continuation identifies a supercritical Hopf bifurcation at $S^2_{in}$ and detects the stable periodic orbit shown in Figure \ref{Fig_DB_U}. As $S_{in}$ increases, the complex-conjugate pair crosses the imaginary axis again at $S^3_{in}$, now from the right half-plane to the left. The crossing is transversal, with
$$
\frac{d\alpha}{dS_{in}}\left(S^3_{in}\right)<0.
$$
Thus, the equilibrium is again LES for $S_{in}>S^3_{in}$. Numerical continuation also identifies this second bifurcation as supercritical, with the stable periodic orbit terminating at $\mathcal{E}_1^1$ at the Hopf point.

For the parameter values in Table \ref{Tab-Allpar}, the existence and local stability of the steady states are summarized in Table \ref{TableExiStabBD}, and the bifurcations detected numerically are listed in Table \ref{TableNaturBif}.
\begin{table}[H]
\caption{Existence and local stability of the steady states as $S_{in}$ varies. The entries S and U denote locally exponentially stable and unstable equilibria, respectively; a blank entry indicates that the equilibrium does not exist.}\label{TableExiStabBD}
\vspace{-0.3cm}
\begin{center}
\begin{tabular}{l|lll}		
Interval of $S_{in}$  & $\mathcal{E}_0$ & $\mathcal{E}_1^1$ & $\mathcal{E}_1^2$ \\[1mm] \hline
$\left(0,S^1_{in}\right)$        &        S        &                 &                 \\[1mm]
$\left(S^1_{in},S^2_{in}\right) $ &        S        &       S         &        U        \\[1mm]
$\left(S^2_{in},\lambda_u\right)$&        S        &       U         &        U        \\[1mm]
$\left(\lambda_u,S^3_{in}\right)$&        U        &       U         &         \\[1mm]
$\left(S^3_{in},+\infty\right) $ &        U        &       S         &                 
\end{tabular}
\end{center}
\vspace{-0.4cm}			
\end{table}
\begin{table}[H]
\caption{Bifurcations detected numerically and their critical values of $S_{in}$.}\label{TableNaturBif}

\vspace{-0.3cm}
\begin{center}
\begin{tabular}{lll}		
& Type of the bifurcation  & Value                                \\ \hline
$S^1_{in}$   & Saddle--node bifurcation of $\mathcal{E}_1^1$ and $\mathcal{E}_1^2$ & 3.8379
\\[1.2mm]
$S^2_{in}$   & Supercritical Hopf bifurcation          & 3.8453                  
\\[1.2mm]
$\lambda_u$  & Transcritical bifurcation of $\mathcal{E}_0$ and $\mathcal{E}_1^2$& 4.0606
\\[1.2mm]
$S^3_{in}$   & Supercritical Hopf bifurcation          & 8.3198
\\[1.2mm]
$S^{*}_{in}$ & Homoclinic bifurcation involving $\mathcal{E}_1^2$ & 3.8579
\\[1.2mm]
$S^{**}_{in}$& Homoclinic bifurcation involving $\mathcal{E}_1^2$ & 4.0192
\end{tabular}
\end{center}
\vspace{-0.4cm}			
\end{table}

Figure \ref{Fig_DB_U} shows the one-parameter bifurcation diagram of the $U$-component of system (\ref{ModFloconeEsp}) as $S_{in}$ varies. At $S_{in}=S^2_{in}$, a stable periodic orbit emerges from $\mathcal{E}_1^1$ through a supercritical Hopf bifurcation. It terminates at $S_{in}=S^*_{in}$ in a homoclinic bifurcation involving the saddle $\mathcal{E}_1^2$. A second stable periodic branch emerges from a homoclinic bifurcation at $S_{in}=S^{**}_{in}$ and terminates at $\mathcal{E}_1^1$ through the supercritical Hopf bifurcation at $S_{in}=S^3_{in}$.
\begin{figure}[!ht]
\setlength{\unitlength}{1.0cm}
\begin{center}
\begin{picture}(5.5,5.5)(-0.2,0)
\put(-6.25,0){\includegraphics[width=9cm,height=11cm]{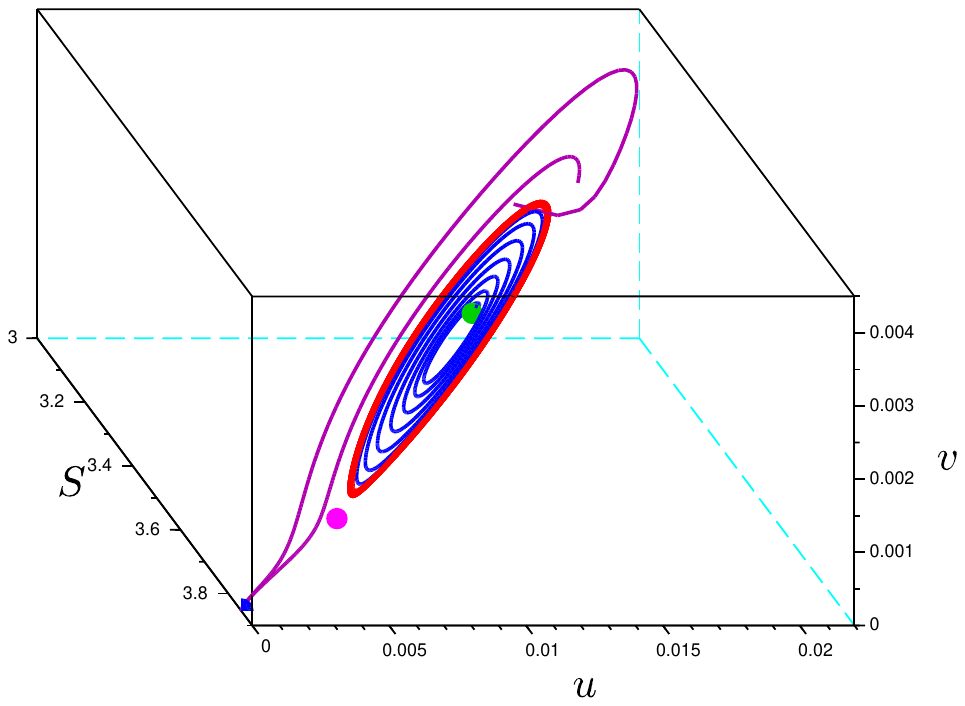}}
\put(2.35,0){{\includegraphics[width=9cm,height=11cm]{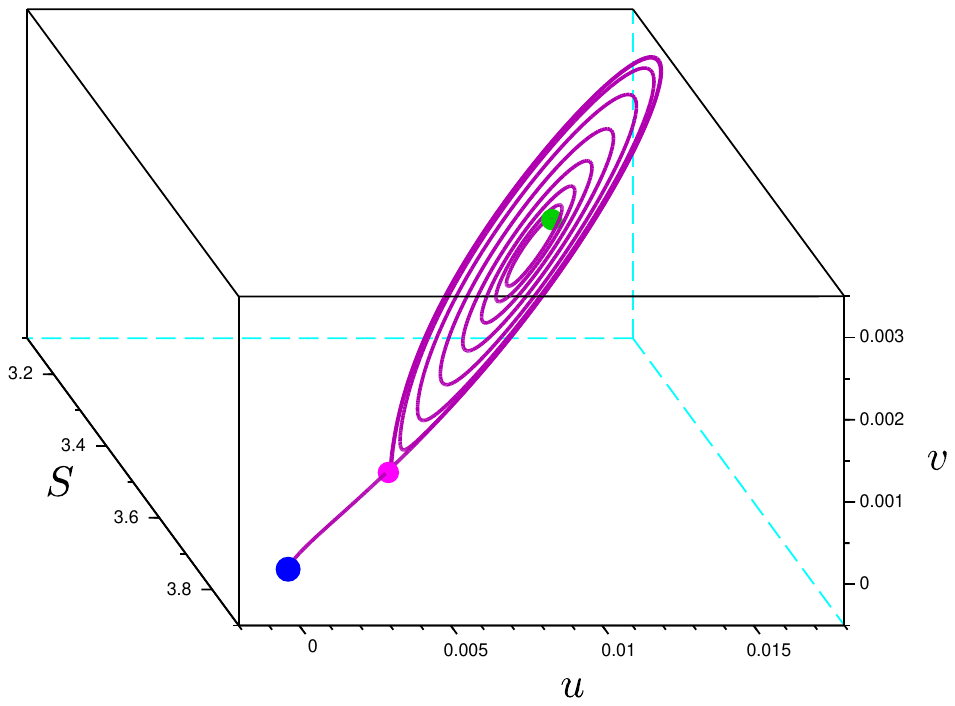}}}
\put(-2,5.3){\sc (a)}

\put(-3.48,1){\sc ${\color{blue}\mathcal{E}_0}$}
\put(-1.35,2.8){\sc ${\color{green}\mathcal{E}_1^1}$}
\put(-2.4,1.65){\sc ${\color{magenta}\mathcal{E}_1^2}$}
\put(6.5,5.3){\sc (b)}

\put(6,1.4){\sc ${\color{blue}\mathcal{E}_0}$}
\put(8,3.4){\sc ${\color{green}\mathcal{E}_1^1}$}
\put(6.62,1.9){\sc ${\color{magenta}\mathcal{E}_1^2}$}
\end{picture}
\end{center}
\vspace{-1.3cm}
\caption{Three-dimensional phase portraits. (a) At $S_{in}=3.854$, where $S^2_{in}<3.854<S^*_{in}$, trajectories from different initial conditions converge to either the stable periodic orbit or $\mathcal{E}_0$. (b) At $S_{in}=3.858$, where $S^*_{in}<3.858<S^{**}_{in}$, all displayed trajectories converge to $\mathcal{E}_0$.} \label{Fig_3D_1_Cv_E0_Cycl}
\end{figure}

\begin{figure}[!ht]
\setlength{\unitlength}{1.0cm}
\begin{center}
\begin{picture}(5.5,5.5)(-0.2,0)
\put(-6.25,0){\includegraphics[width=9cm,height=11cm]{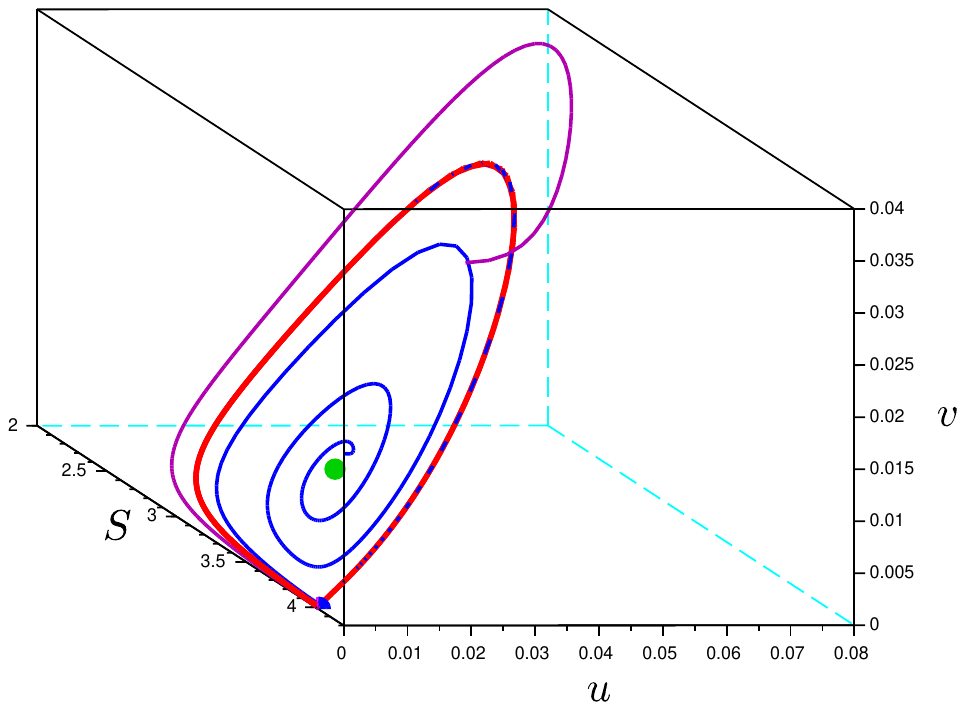}}
\put(2.35,0){{\includegraphics[width=9cm,height=11cm]{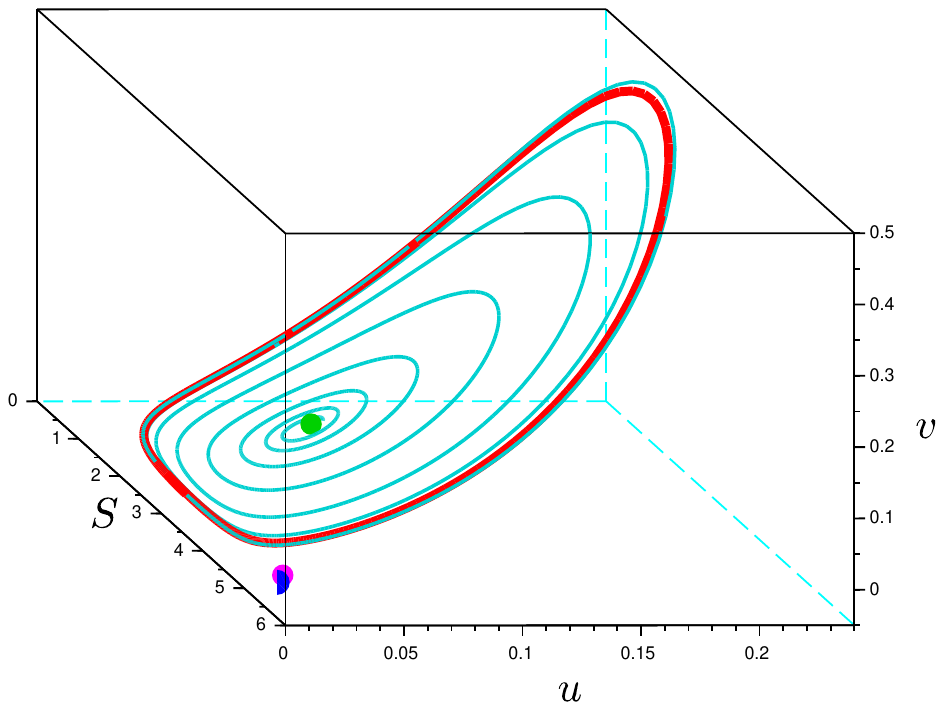}}}
\put(-2,5.3){\sc (a)}

\put(-2.9,0.97){\sc ${\color{blue}\mathcal{E}_0}$}
\put(-2.5,2.3){\sc ${\color{green}\mathcal{E}_1^1}$}
\put(6.5,5.3){\sc (b)}

\put(5.33,1.3){\sc ${\color{blue}\mathcal{E}_0}$}
\put(6.02,2.35){\sc ${\color{green}\mathcal{E}_1^1}$}
\put(5.78,1.34){\sc ${\color{magenta}\mathcal{E}_1^2}$}
\end{picture}
\end{center}
\vspace{-1.3cm}
\caption{Three-dimensional phase portraits. (a) At $S_{in}=4.02$, where $S^{**}_{in}<4.02<\lambda_u$, trajectories from different initial conditions converge to either the stable periodic orbit or $\mathcal{E}_0$. (b) At $S_{in}=5.8$, where $\lambda_u<5.8<S^3_{in}$, all computed trajectories from the tested positive initial conditions converge to the stable periodic orbit.} \label{Fig_3D_2_Cv_E0_Cycl}
\end{figure}

The phase portraits in Figures \ref{Fig_3D_1_Cv_E0_Cycl} and \ref{Fig_3D_2_Cv_E0_Cycl} illustrate four dynamical regimes:
\begin{itemize}
\item For $S_{in}\in(S^2_{in},S^*_{in})$, the simulations exhibit bistability: depending on the initial condition, a trajectory converges either to $\mathcal{E}_0$ or to the stable periodic orbit; see Figure \ref{Fig_3D_1_Cv_E0_Cycl}(a).
\item For $S_{in}\in(S^*_{in},S^{**}_{in})$, simulations from the tested positive initial conditions suggest convergence to the washout equilibrium $\mathcal{E}_0$; see Figure \ref{Fig_3D_1_Cv_E0_Cycl}(b).
\item For $S_{in}\in(S^{**}_{in},\lambda_u)$, the phase portrait in Figure \ref{Fig_3D_2_Cv_E0_Cycl}(a) again exhibits bistability between $\mathcal{E}_0$ and the stable periodic orbit.
\item For $S_{in}\in(\lambda_u,S^3_{in})$, all computed trajectories from the tested positive initial conditions converge to the stable periodic orbit; see Figure \ref{Fig_3D_2_Cv_E0_Cycl}(b).
\end{itemize}

These simulations illustrate that the one-species flocculation model (\ref{ModFloconeEsp}), with mortality and increasing growth functions, can exhibit multiple positive steady states, bistability, and stable periodic orbits arising through Hopf bifurcations and terminating in homoclinic bifurcations. Such dynamics are absent from the corresponding classical one-species chemostat model without flocculation.
In the next section, we investigate how these dynamics are modified by competition with a second, nonflocculating species and by growth inhibition of the isolated bacteria.
\section{Study of the two--species model}    \label{sec:studySStwo_ESP}
We first establish global existence and characterize the steady states under hypotheses (H2)--(H3), which allow a non--monotone growth rate for the isolated bacteria while the other two growth rates are increasing. We then specialize to the case in which all growth functions are increasing and derive corresponding existence and local stability conditions. The numerical examples then consider the all--Monod case, which shows that inhibition is not necessary for oscillatory coexistence, followed by the Haldane-type case, for which we determine the admissible coexistence branch and local Hopf bifurcations.

For the non--monotonic case, we assume that the growth functions $f_u,f_v,f_2\in\mathcal{C}^1(\mathbb{R}_+,\mathbb{R}_+)$ satisfy the following hypotheses:
\begin{enumerate}
\item [(H2)] $f_u(0)=0$, $\lim_{S\to+\infty}f_u(S)=0$, and there exists $S^m>0$ such that $f_u'(S)>0$ for $0<S<S^m$ and $f_u'(S)<0$ for $S>S^m$.
\item [(H3)] $f_v(0)=f_2(0)=0$, and $f_v'(S)>0$ and $f_2'(S)>0$ for all $S>0$.
\end{enumerate}
Thus, all three growth functions vanish in the absence of substrate. The growth rate of the isolated bacteria increases at low substrate concentrations and decreases at high concentrations, whereas the growth rates of the attached bacteria and the second species increase with substrate concentration.
We assume that $0<D_u<f_u(S^m)$, $D_v<f_v(+\infty)$, and $D_2<f_2(+\infty)$, so that the break--even concentrations introduced below are well defined. We allow $D_v+b\geqslant f_v(+\infty)$ and set $\lambda_b=+\infty$ in this case. We exclude the degenerate cases $\lambda_v=\lambda_u$ and $\lambda_v=\mu_u$, in which the growth balances for the two flocculating forms vanish simultaneously.

The analysis of the general model (\ref{ModFlocGen2Esp}) uses the notation and auxiliary functions listed in Table \ref{TabFunct2esp}.
\begin{table}[H]
\caption{Notations and auxiliary functions.} \label{TabFunct2esp}
\vspace{-0.3cm}
\begin{center}
\begin{tabular}{ @{\hspace{-1mm}}l@{\hspace{-0mm}} @{\hspace{-0mm}}l@{\hspace{-3mm}} }		
& \qquad \qquad Definition
\\ \hline
\begin{tabular}{l}
\sl $\lambda_u$ and $\mu_u$
\end{tabular}         &
\begin{tabular}{l}
$\lambda_u$ and $\mu_u$ are the two solutions of $f_u(S)=D_u$, with $\lambda_u<\mu_u$; they exist when $0<D_u<f_u(S^m)$.
\end{tabular}
\\ \hline
\begin{tabular}{l}
\sl $\lambda_v$ and $\lambda_2$
\end{tabular}         &
\begin{tabular}{l}
$\lambda_v$ and $\lambda_2$ are the unique solutions of $f_v(S)=D_v$ and $f_2(S)=D_2$, respectively.
\end{tabular}
\\ \hline
\begin{tabular}{l}
\sl $\lambda_b$
\end{tabular}         &
\begin{tabular}{l}
$\lambda_b$ is the solution of $f_v(S)=D_v+b$ if $D_v+b<f_v(+\infty)$; otherwise, $\lambda_b=+\infty$.
\end{tabular}
\\ \hline
\begin{tabular}{l}
\sl $\varphi_u,\varphi_v,\varphi_2$
\end{tabular}      &
\begin{tabular}{l}
$\varphi_i(S)=f_i(S)-D_i$ for $i=u,v,2$; in particular, $\varphi_i(\lambda_i)=0$ for $i=v,2$.
\end{tabular}
\\ \hline
\begin{tabular}{l}
$I$
\end{tabular}         &
\begin{tabular}{l}
$I=\{S>0:\varphi_u(S)>0,\ \varphi_v(S)<0\}$.
\end{tabular}
\\ \hline
\begin{tabular}{l}
$J$
\end{tabular}         &
\begin{tabular}{l}
$J=\{S>0:\varphi_u(S)<0,\ \varphi_v(S)>0\}$.
\end{tabular}
\\ \hline
\begin{tabular}{l}
$J_b$
\end{tabular}         &
\begin{tabular}{l}
$J_b=\{S\in J:\varphi_v(S)<b\}=J\cap(0,\lambda_b)$, with $(0,+\infty)$ understood when $\lambda_b=+\infty$.
\end{tabular}
\\ \hline
\end{tabular}
\end{center}
\vspace{-0.1cm}								
\end{table}
We first establish global existence, nonnegativity, and boundedness for solutions of model (\ref{ModFlocGen2Esp}) under either the non--monotone hypotheses (H2)--(H3) or the increasing-growth hypotheses (H1) and (H3).
The proof is provided in \ref{Sec-AppedixA}.
\begin{Proposition}                               \label{PropDefModel}
Under either the hypotheses (H2)--(H3) or the hypotheses (H1) and (H3), every solution of (\ref{ModFlocGen2Esp}) with a nonnegative initial condition exists for all $t\geqslant0$ and remains nonnegative and bounded. Moreover, the set
$$
\Omega=\left\{(S,u,v,x_2)\in\mathbb{R}_+^4:S+u+v+x_2\leqslant\frac{D S_{in}}{D_{\min}}\right\},
\qquad D_{\min}=\min\{D,D_u,D_v,D_2\},
$$
is positively invariant and globally attracting.
\end{Proposition}		



\begin{figure}[!ht]
\setlength{\unitlength}{1.0cm}
\begin{center}
\begin{picture}(5.5,5.5)(0.175,0)
\put(-4.5,0){\includegraphics[width=7cm,height=7cm]{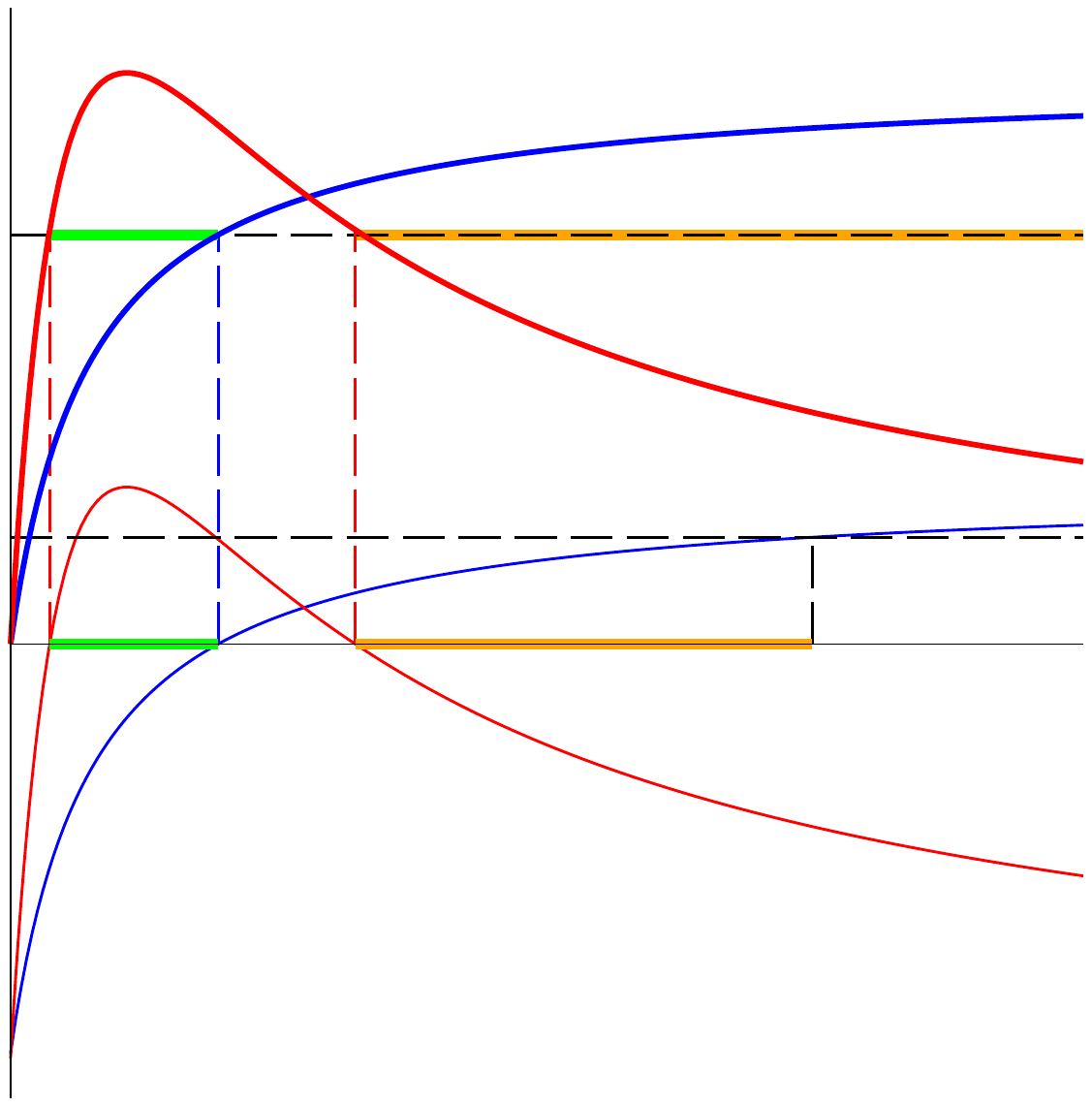}}
\put(3.35,0){{\includegraphics[width=7cm,height=7cm]{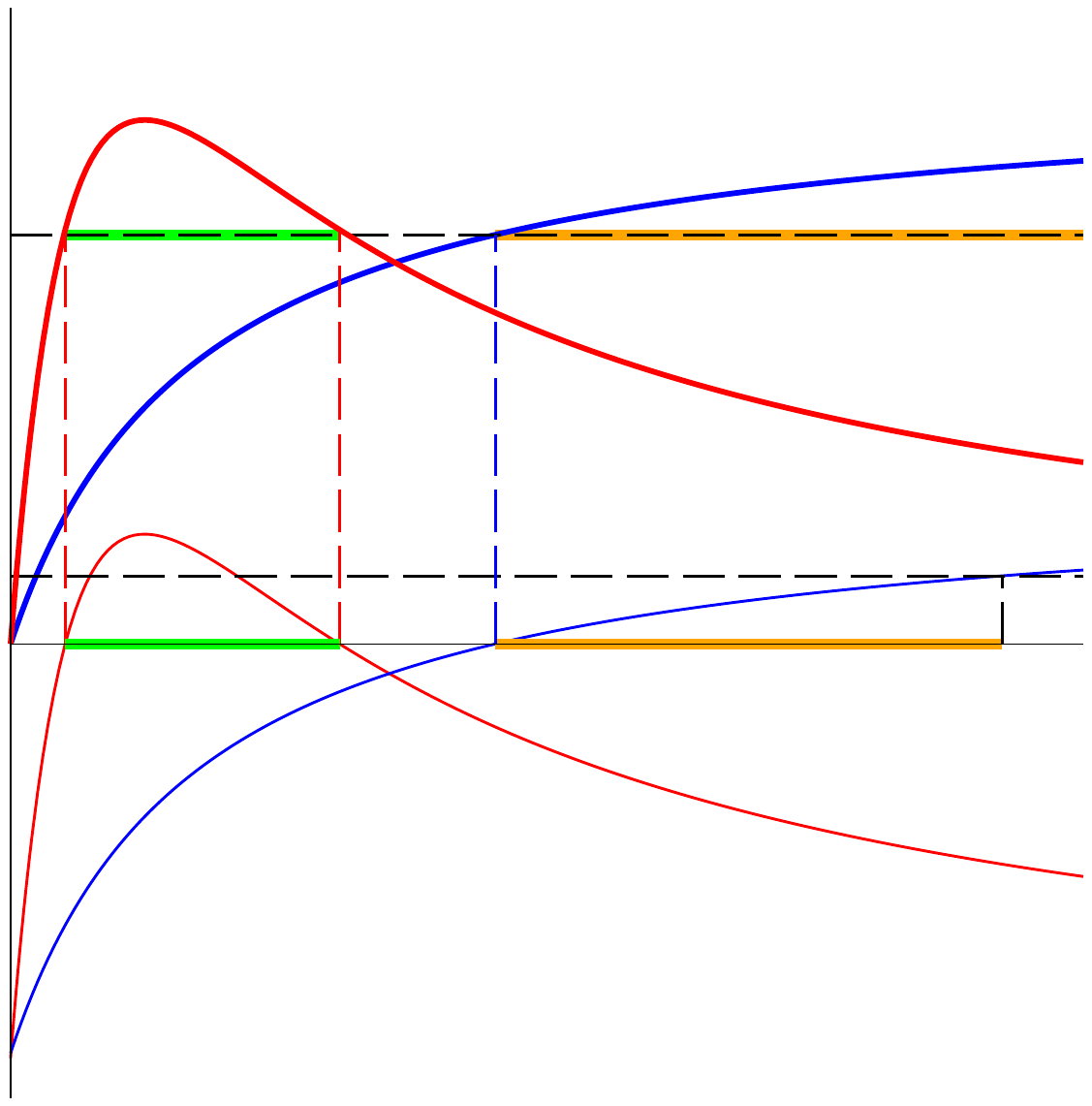}}}
\put(-0.5,5.8){\sc (a)}

\put(-4.35,3.28){\sc ${\color{black}b}$}
\put(-5.1,4.55){\sc ${\color{red}D_u=D_v}$}
\put(2.2,3.68){\sc ${\color{red}f_u}$}
\put(2.2,5.07){\sc ${\color{blue}f_v}$}
\put(2.2,1.9){\sc ${\color{red}\varphi_u}$}
\put(2.2,3.3){\sc ${\color{blue}\varphi_v}$}
\put(-3.9,2.64){\sc ${\color{red}\lambda_u}$}
\put(-3,2.65){\sc ${\color{blue}\lambda_v}$}
\put(-2.2,2.65){\sc ${\color{red}\mu_u}$}
\put(0.35,2.65){\sc ${\color{black}\lambda_b}$}
\put(-3.5,3){\sc ${\color{green}I}$}
\put(-0.8,3){\sc ${\color{orange}J_b}$}
\put(-3.5,4.7){\sc ${\color{green}I}$}
\put(0,4.7){\sc ${\color{orange}J}$}

\put(2.18,2.85){\sc $S$}	
\put(6.7,5.8){\sc (b)}

\put(3.5,3.15){\sc ${\color{black}b}$}
\put(2.8,4.55){\sc ${\color{red}D_u=D_v}$}
\put(10.05,3.68){\sc ${\color{red}f_u}$}
\put(10.05,4.9){\sc ${\color{blue}f_v}$}
\put(10.05,1.9){\sc ${\color{red}\varphi_u}$}
\put(10.05,3.2){\sc ${\color{blue}\varphi_v}$}
\put(4,2.65){\sc ${\color{red}\lambda_u}$}
\put(6.5,2.65){\sc ${\color{blue}\lambda_v}$}
\put(5.5,2.68){\sc ${\color{red}\mu_u}$}
\put(9.35,2.65){\sc ${\color{black}\lambda_b}$}
\put(4.8,2.98){\sc ${\color{green}I}$}
\put(8,2.65){\sc ${\color{orange}J_b}$}
\put(4.8,4.7){\sc ${\color{green}I}$}
\put(9,4.65){\sc ${\color{orange}J}$}

\put(10.02,2.85){\sc $S$}	
\end{picture}
\end{center}
\vspace{-1.7cm}
\caption{Illustration of the sets $I$ and $J_b$ for representative threshold orderings.} \label{Fig_IntrvlIJ_2esp}
\end{figure}

From (\ref{eqUV}) and $a_u,a_v,b>0$, both biomasses are positive precisely when either $\varphi_u(S)>0$ and $\varphi_v(S)<0$, or $\varphi_u(S)<0$ and $0<\varphi_v(S)<b$. These two cases correspond to $S\in I$ and $S\in J_b$, respectively. We therefore extend the definitions in (\ref{eqUV}) and (\ref{eqH}) from $I$ to $I\cup J_b$. Figure \ref{Fig_IntrvlIJ_2esp} illustrates representative configurations of these sets.
		
The next subsection characterizes the steady states and derives their local stability conditions. The subsequent numerical examples illustrate the dynamics of model (\ref{ModFlocGen2Esp}).
\begin{table}[H]
\caption{Steady states of (\ref{ModFlocGen2Esp}) and their necessary and sufficient existence conditions. The functions $U$, $V$ and $H$ are defined by (\ref{eqUV}) and (\ref{eqH}), and the sets $I$ and $J_b$ are defined in Table \ref{TabFunct2esp}.} \label{TabExisCond_2esp}
\vspace{-0.5cm}
\begin{center}		
\begin{tabular}{@{\hspace{0mm}}l@{\hspace{1mm}}@{\hspace{1mm}}l@{\hspace{0mm}}@{\hspace{0mm}}l@{\hspace{0mm}}}					
& $S$, $u$, $v$ and $x_2$ components& \quad Existence conditions
\\ \hline
$\mathcal{F}_0$ & $(S,u,v,x_2)=(S_{in},0,0,0)$.  & \quad always exists
\\ \hline
$\mathcal{F}_2$ &$S=\lambda_2$, $u=v=0$, $x_2=\frac{y_2D}{D_2}(S_{in}-\lambda_2)$.  & \quad
$S_{in}>\lambda_2$
\\ \hline
$\mathcal{F}_1$ &\hspace{-2mm}\begin{tabular}{l}
$\bar{S}$ solves $D(S_{in}-\bar{S})=H(\bar{S})$,
$\bar{u}=U(\bar{S})$, $\bar{v}=V(\bar{S})$ and $x_2=0$.
\end{tabular}  & \quad
$D(S_{in}-S)=H(S)$ has a solution $\bar{S}\in I\cup J_b$.
\\ \hline
$\mathcal{F}^\ast$ &$S^\ast=\lambda_2$, $u^\ast=U(\lambda_2)$, $v^\ast=V(\lambda_2)$, $x_2^\ast=\dfrac{y_2}{D_2}\bigl[D(S_{in}-\lambda_2)-H(\lambda_2)\bigr]$.  & \quad $\lambda_2\in I\cup J_b$ and $D(S_{in}-\lambda_2)>H(\lambda_2)$
\end{tabular}
\end{center}
\vspace{-0.2cm}									
\end{table}
\subsection{Existence and stability analysis}     \label{Subsec_ExistGenmod}
We characterize all biologically meaningful steady states of model (\ref{ModFlocGen2Esp}) in the following proposition.
\begin{Proposition}                          \label{pro_Exstcond_2esp}
Under hypotheses (H2--H3), Table \ref{TabExisCond_2esp} lists all biologically meaningful steady states of (\ref{ModFlocGen2Esp}) and gives the necessary and sufficient conditions for their existence.
\end{Proposition}

\begin{proof}
At a steady state, all right-hand sides of system (\ref{ModFlocGen2Esp}) vanish, giving
\begin{equation*}
\left\{
\begin{array}{lll}
0  &=&D(S_{in}-S)-\frac{1}{y_u}f_u(S)u-\frac{1}{y_v}f_v(S)v-\frac{1}{y_2}f_2(S) x_2 \\[1mm]
0  &=& [f_u(S)-D_u]u-(a_u u + a_v v)u+b v   \\[1mm]
0  &=& [f_v(S)-D_v]v+(a_u u + a_v v)u-b v   \\[1mm]
0  &=& [f_2(S)-D_2]x_2.
\end{array}
\right.
\end{equation*}

If $u=v=x_2=0$, the first equation yields $S=S_{in}$. Hence, the washout equilibrium $\mathcal{F}_0=(S_{in},0,0,0)$ always exists.

If $x_2=0$ and $u,v>0$, the second and third equations give $u=U(S)$ and $v=V(S)$. These biomasses are positive if and only if $S\in I\cup J_b$. The substrate equation then reduces to $D(S_{in}-S)=H(S)$. Therefore, $\mathcal{F}_1=(\bar{S},U(\bar{S}),V(\bar{S}),0)$ exists precisely when this scalar equation has a solution $\bar{S}\in I\cup J_b$.

If $x_2>0$, the fourth equation implies $S=\lambda_2$. If $u=0$, the second equation and the assumption $b>0$ imply $v=0$. The substrate equation then gives $x_2=\frac{y_2D}{D_2}(S_{in}-\lambda_2)$, which is positive if and only if $S_{in}>\lambda_2$. This gives the equilibrium $\mathcal{F}_2$.

If $x_2>0$ and $u,v>0$, then $S=\lambda_2$, and the equations for the flocculating species give $u=U(\lambda_2)$ and $v=V(\lambda_2)$. These biomasses are positive if and only if $\lambda_2\in I\cup J_b$. The substrate equation gives
$$
x_2^*=\frac{y_2}{D_2}\bigl[D(S_{in}-\lambda_2)-H(\lambda_2)\bigr],
$$
This quantity is positive if and only if $D(S_{in}-\lambda_2)>H(\lambda_2)$. Finally, since $a_u,b>0$, no equilibrium can have exactly one of $u$ and $v$ positive. Thus, the cases above exhaust all biologically meaningful equilibria.
\end{proof}

We determine the local stability of the steady states by evaluating the Jacobian matrix of system (\ref{ModFlocGen2Esp}). At a general state $(S,u,v,x_2)$, it is given by:
\begin{equation*}
\mathcal{I}=\left[
\begin{array}{cccc}
-D-\frac{1}{y_u}f'_u(S)u-\frac{1}{y_v}f'_v(S)v-\frac{1}{y_2}f'_2(S)x_2 & -\frac{1}{y_u}f_u(S) & -\frac{1}{y_v}f_v(S) & -\frac{1}{y_2}f_2(S)    \\
f'_u(S)u   &\varphi_u(S)-2a_uu-a_vv&         -a_vu+b     &   0         \\
f'_v(S)v   &2a_uu+a_vv  &\varphi_v(S)+a_vu-b &   0         \\
f'_2(S)x_2 & 0          &       0       & \varphi_2(S)
\end{array}
\right].
\end{equation*}

The following proposition gives necessary and sufficient conditions for the boundary steady states of system (\ref{ModFlocGen2Esp}) to be locally exponentially stable.
\begin{Proposition}                                \label{Cond_StblF0}
\begin{itemize}
\item $\mathcal{F}_0$ is LES if and only if
$$
S_{in}<\lambda_b,\qquad S_{in}<\lambda_2,
\qquad\text{and}\qquad
\bigl(S_{in}<\lambda_u\ \text{or}\ S_{in}>\mu_u\bigr).
$$
\item $\mathcal{F}_1$ is LES if and only if $\bar{S}<\lambda_2$ and
$$
c_1>0,\qquad c_3>0,\qquad c_1c_2-c_3>0,
$$
where $c_i$, $i=1,2,3$, are the coefficients of the characteristic polynomial of the three-dimensional subsystem evaluated at $\mathcal{E}_1$.
\item $\mathcal{F}_2$ is LES if and only if
$$
\lambda_2<\lambda_b
\qquad\text{and}\qquad
\bigl(\lambda_2<\lambda_u\ \text{or}\ \lambda_2>\mu_u\bigr).
$$
\end{itemize}
\end{Proposition}
\begin{proof}
\begin{itemize}
\item[-] At $\mathcal{F}_0=(S_{in},0,0,0)$, the eigenvalues associated with the flocculating species are $\varphi_u(S_{in})$ and $\varphi_v(S_{in})-b$; the substrate and second-species eigenvalues are $-D$ and $\varphi_2(S_{in})$. By (H2), $\varphi_u(S_{in})<0$ if and only if $S_{in}<\lambda_u$ or $S_{in}>\mu_u$. By the strict monotonicity assumptions in (H3), $\varphi_v(S_{in})-b<0$ if and only if $S_{in}<\lambda_b$, while $\varphi_2(S_{in})<0$ if and only if $S_{in}<\lambda_2$. Since $D>0$, these inequalities yield the stated stability criterion for $\mathcal{F}_0$.
\item[-] The characteristic polynomial of $\mathcal{I}$ at the steady state $\mathcal{F}_1=(\bar{S},\bar{u},\bar{v},0)$ is
$$
A_1(\lambda) =P_1(\lambda)(\lambda-\bar{\lambda}_1), 
$$
where $\bar{\lambda}_1=\varphi_2(\bar{S})$ and $P_1$ is the characteristic polynomial of $\mathcal{J}$ evaluated at $\mathcal{E}_1$:
$$
P_1(\lambda)=\lambda^3+c_1\lambda^2+c_2\lambda+c_3.
$$
Consequently, $\mathcal{F}_1$ is LES if and only if $\bar{S}<\lambda_2$ and the cubic Routh--Hurwitz conditions hold:
\begin{equation*}
c_1>0,\quad c_3>0  \quad\mbox{and}\quad c_4=c_1c_2-c_3>0,
\end{equation*}
where $c_i$, $i=1,2,3$, are defined in (\ref{Cond_Routh_E1}).
\item[-] The steady state $\mathcal{F}_2=(\lambda_2,0,0,x_2)$ exists when $S_{in}>\lambda_2$, where $x_2=\frac{y_2D}{D_2}(S_{in}-\lambda_2)$. Its characteristic polynomial is
\begin{equation*}
A_2(\lambda)=(\lambda-\bar{\lambda}_0)(\lambda-\bar{\lambda}_1)\left|
\begin{array}{cc}
-D-\frac{1}{y_2}f'_2(\lambda_2)x_2-\lambda &-\frac{1}{y_2}f_2(\lambda_2)   \\
f'_2(\lambda_2)x_2                         & -\lambda
\end{array}
\right|,
\end{equation*}
where $\bar{\lambda}_0=\varphi_v(\lambda_2)-b$ and $\bar{\lambda}_1=\varphi_u(\lambda_2)$.
The two remaining eigenvalues are the eigenvalues of the following matrix:
\begin{equation*}
\mathcal{M}=\left[
\begin{array}{cc}
-D-\frac{1}{y_2}f'_2(\lambda_2)x_2 &  -\frac{1}{y_2}f_2(\lambda_2)  \\
f'_2(\lambda_2)x_2                 &  0
\end{array}
\right].
\end{equation*}
The two eigenvalues of $\mathcal{M}$, denoted by $\bar{\lambda}_2$ and $\bar{\lambda}_3$, satisfy
$$
\bar{\lambda}_2\bar{\lambda}_3=\frac{1}{y_2}f'_2(\lambda_2)f_2(\lambda_2)x_2>0  \qquad\mbox{and} \qquad \bar{\lambda}_2+\bar{\lambda}_3=-\left( D+ \frac{1}{y_2}f'_2(\lambda_2)x_2\right)<0.
$$
Hence, both eigenvalues have negative real parts. The other two eigenvalues are $\varphi_v(\lambda_2)-b$ and $\varphi_u(\lambda_2)$. Therefore, $\mathcal{F}_2$ is LES if and only if $\lambda_2<\lambda_b$ and $\varphi_u(\lambda_2)<0$. By (H2), the latter condition is equivalent to $\lambda_2<\lambda_u$ or $\lambda_2>\mu_u$, completing the proof.
\end{itemize}
\end{proof}

We next give a necessary and sufficient condition for the positive steady state $\mathcal{F}^\ast$ to be locally exponentially stable.
\begin{Proposition}                           \label{Stbl_Fpstv_2esps}
The steady state $\mathcal{F}^\ast$ is LES if and only if
\begin{equation}                                   \label{Cond_stbl_E}
c_1>0,\quad c_3>0,\quad c_4>0,\quad r_1>0,
\end{equation}
where
\begin{align}                                              \label{c_i}
&c_1=a_{11}+m_{22}+m_{33},\nonumber  \\
&c_2=a_{11}(m_{22}+m_{33})+m_{12}a_{21}+m_{13}m_{31}+m_{14}m_{41}+m_{22}m_{33}-a_{23}m_{32}, \nonumber\\
&c_3=a_{11}(m_{22}m_{33}-a_{23}m_{32})+a_{21}(m_{12}m_{33}+m_{13}m_{32})+m_{31}(m_{12}a_{23}+m_{13}m_{22})+m_{14}m_{41}(m_{22}+m_{33}),\\
&c_4=m_{14}m_{41}(m_{22}m_{33}-a_{23}m_{32}).\nonumber
\end{align}
Finally, define
\begin{equation}                                           \label{r_1}
r_1=c_1c_2c_3-c_1^2c_4-c_3^2.
\end{equation}
\end{Proposition}
\begin{proof}	
Let $\mathcal{I}^\ast$ be the Jacobian matrix of (\ref{ModFlocGen2Esp}) at the positive steady state $\mathcal{F}^\ast$, given by:
\begin{equation*}
\mathcal{I}^\ast=\left[
\begin{array}{cccc}
-a_{11}& -m_{12}  & -m_{13} & -m_{14}     \\
a_{21} & -m_{22}  & a_{23}  &   0         \\
m_{31} & m_{32}   & -m_{33} &   0         \\
m_{41} &    0     &    0    &   0
\end{array}
\right],
\end{equation*}
where the entries are given as follows:
\begin{align*}
\begin{cases}
&a_{11}=D+\frac{1}{y_u}f'_u(\lambda_2)u^\ast+\frac{1}{y_v}f'_v(\lambda_2)v^\ast+\frac{1}{y_2}f'_2(\lambda_2)x_2^\ast, \quad m_{12}=\frac{1}{y_u}f_u (\lambda_2),\quad m_{13}=\frac{1}{y_v}f_v(\lambda_2),\quad m_{14}=\frac{1} {y_2}f_2(\lambda_2),\\
&a_{21}=f'_u(\lambda_2)u^\ast, \quad m_{22}=-\varphi_u(\lambda_2)+2a_uu^\ast +a_vv^\ast, \quad a_{23}=-a_vu^\ast+b, \quad m_{31}=f'_v(\lambda_2)v^\ast, \\
&m_{32}=2a_uu^\ast+a_vv^\ast, \quad m_{33}=-\varphi_v(\lambda_2)-a_vu^\ast+b, \quad m_{41}=f'_2(\lambda_2)x_2^\ast.   
\end{cases}
\end{align*}
	
Expanding the characteristic determinant of $\mathcal{I}^\ast$ yields
$$
P(\lambda)=\det(\lambda I_4-\mathcal{I}^\ast)
=\lambda^4+c_1\lambda^3+c_2\lambda^2+c_3\lambda+c_4,
$$
where the coefficients $c_i$, $i=1,\ldots,4$, are given in (\ref{c_i}). By the quartic Routh--Hurwitz criterion (see Lemma B.1 in \cite{NouaouraSiap2021}), all roots of $P$ have negative real parts if and only if
\begin{equation*}
c_1>0,\quad c_3>0,\quad c_4>0,\quad r_1>0,
\end{equation*}
Here $r_1$ is defined in (\ref{r_1}). Since $c_1,c_3,c_4>0$, the condition $r_1>0$ implies $c_1c_2-c_3>0$ and hence $c_2>0$. Therefore, the stated inequalities are equivalent to the full Routh--Hurwitz conditions for a monic quartic polynomial. This completes the proof.
\end{proof}
\begin{remark}
The signs of the Routh--Hurwitz quantities in (\ref{Cond_stbl_E}) depend on the model parameters. We first characterize these conditions for increasing growth functions and then illustrate their consequences numerically.
\end{remark}
\subsection{Existence and stability of steady states for increasing growth functions}
We now assume that the growth functions of all microbial populations are increasing. We characterize the existence and local stability of the steady states without imposing a specific functional form.
\begin{Proposition}                     \label{pro_Exst_Stablcond_2esp}
Assume that hypotheses (H1) and (H3) hold. The steady states of (\ref{ModFlocGen2Esp}) and the necessary and sufficient conditions for their existence and LES are summarized in Table \ref{TabExis_stablCond_2esp}.
\end{Proposition}
\begin{table}[H]
\caption{Steady states of (\ref{ModFlocGen2Esp}) and necessary and sufficient conditions for their existence and LES. The sets $I$ and $J_b$ are defined in Table \ref{TabFunct2esp}. For $\mathcal{F}_1$, $c_1,c_2,c_3$ are the coefficients of the cubic characteristic polynomial in (\ref{Cond_Routh_E1}); for $\mathcal{F}^\ast$, $c_1,c_3,c_4$ and $r_1$ are defined in (\ref{c_i}) and (\ref{r_1}).} \label{TabExis_stablCond_2esp}
\vspace{-0.3cm}
\begin{center}
\begin{tabular}{@{\hspace{0mm}}l@{\hspace{1mm}}@{\hspace{1mm}}l@{\hspace{5mm}}@{\hspace{1mm}}l@{\hspace{0mm}}}
& \quad Existence conditions & Stability conditions
\\ \hline
$\mathcal{F}_0$ & \quad always exists & $S_{in}<\min\{\lambda_u,\lambda_b, \lambda_2\}$
\\ \hline
$\mathcal{F}_2$ & \quad
$S_{in}>\lambda_2$ &
 $\lambda_2<\min\{\lambda_u,\lambda_b\}$
\\ \hline
$\mathcal{F}_1$ & \quad
$D(S_{in}-S)=H(S)$ has a solution $\bar{S}\in I\cup J_b$.&
$\bar{S}<\lambda_2$, $c_1>0$, $c_3>0$,
and $c_1c_2-c_3>0$
\\ \hline
$\mathcal{F}^\ast$ & \quad $\lambda_2\in I\cup J_b$ and $D(S_{in}-\lambda_2)>H(\lambda_2)$& $c_i>0; \quad\mbox{for} \quad i = 1,3,4 \quad\mbox{and}\quad r_1>0$.
\end{tabular}
\end{center}
\vspace{-0.2cm}
\end{table}
\begin{proof}
We first establish the existence conditions. If $x_2=0$ and $u=v=0$, the substrate equation gives $S=S_{in}$, so the washout equilibrium $\mathcal{F}_0$ always exists. If $x_2=0$ and $u,v>0$, the bacterial steady-state equations yield $u=U(S)$ and $v=V(S)$. Both biomasses are positive precisely when $S\in I\cup J_b$. At steady state, the substrate equation becomes $D(S_{in}-S)=H(S)$, which gives the stated existence condition for $\mathcal{F}_1$.

Now suppose that $x_2>0$. The steady-state equation for $x_2$ implies $S=\lambda_2$. If $u=0$, the equation for $u$, together with $b>0$, implies $v=0$. The steady-state substrate equation gives $x_2=(S_{in}-\lambda_2)y_2D/D_2$, which is positive precisely when $S_{in}>\lambda_2$. This yields $\mathcal{F}_2$. If instead $u>0$, the equation for $v$ rules out $v=0$. By (\ref{eqUV}), both biomasses are positive precisely when $\lambda_2\in I\cup J_b$. The steady-state substrate equation then gives
$$
x_2=\frac{y_2}{D_2}\bigl[D(S_{in}-\lambda_2)-H(\lambda_2)\bigr].
$$
This biomass is positive precisely when $D(S_{in}-\lambda_2)>H(\lambda_2)$, yielding the existence condition for $\mathcal{F}^\ast$. These cases exhaust the biologically meaningful equilibria: since $a_u,b>0$, no equilibrium can have exactly one of $u$ and $v$ positive.

We next derive the stability conditions. At $\mathcal{F}_0$, the eigenvalues are $-D$, $\varphi_u(S_{in})$, $\varphi_v(S_{in})-b$, and $\varphi_2(S_{in})$. Since the growth functions are increasing, all eigenvalues have negative real parts precisely when $S_{in}<\min\{\lambda_u,\lambda_b,\lambda_2\}$.

At $\mathcal{F}_1$, the eigenvalue associated with invasion by the second species is $\varphi_2(\bar{S})$. It is negative precisely when $\bar{S}<\lambda_2$. The other three eigenvalues are those of the flocculation subsystem at $\mathcal{E}_1$; the cubic Routh--Hurwitz criterion gives the remaining conditions in the table.

At $\mathcal{F}_2$, the eigenvalues governing the growth of small perturbations in the planktonic and attached biomasses are $\varphi_u(\lambda_2)$ and $\varphi_v(\lambda_2)-b$. The substrate--$x_2$ block has negative trace and positive determinant, so its eigenvalues have negative real parts. Monotonicity therefore gives the condition $\lambda_2<\min\{\lambda_u,\lambda_b\}$.

Finally, the quartic Routh--Hurwitz criterion in Proposition \ref{Stbl_Fpstv_2esps} yields the stated stability condition for $\mathcal{F}^\ast$.
\end{proof}
\begin{remark}
At $\mathcal{F}^\ast$, $a_{11}>0$ and the equilibrium relations give $m_{22}=a_u u^\ast+bv^\ast/u^\ast>0$ and $m_{33}=a_u(u^\ast)^2/v^\ast>0$. Thus $c_1=a_{11}+m_{22}+m_{33}>0$ automatically. The example in the following subsection shows that the remaining Routh--Hurwitz conditions need not all hold for increasing growth functions.
\end{remark}
\subsection{Hopf bifurcations and stable limit cycles with increasing Monod growth functions}
\label{subsec:Hopf_increasing}
We now consider the Monod growth functions for all three populations, as follows:
\begin{equation*}
f_u(S)=\frac{m_uS}{k_u+S},  \qquad\qquad f_v(S)=\frac{m_vS}{k_v+S}\qquad\mbox{and} \qquad f_2(S)=\frac{m_2S}{k_2+S}.
\end{equation*}
For $i\in\{u,v,2\}$, $m_i$ and $k_i$ denote the maximum specific growth rate and the half-saturation constant, respectively.
We fix the biological parameters at the values given in Table \ref{Tab_Allpar2espMonod} and use $S_{in}$ as the bifurcation parameter. For this parameter set, the coexistence equilibrium exists precisely for
$$
S_{in}>S_{in}^{\dagger}:=\lambda_2+\frac{H(\lambda_2)}{D}\simeq 5.757.
$$
Table \ref{TableExiStabBD2espMonod} summarizes its local stability along this branch. The two critical values listed below lie in this existence range; at these values, the equilibrium is nonhyperbolic.


\begin{table}[H]
\caption{Existence and local stability of the coexistence equilibrium $\mathcal{F}^*$ as $S_{in}$ varies. Here $S_{in}^{\dagger}\simeq5.757$, and S and U denote stable and unstable, respectively.} \label{TableExiStabBD2espMonod}
\vspace{-0.3cm}
\begin{center}
\begin{tabular}{l|l}
Interval of $S_{in}$               & $\mathcal{F}^*$ \\[1mm] \hline
$\left(S_{in}^{\dagger},S_{in}^1\right)$  & S \\[1mm]
$\left(S_{in}^1,S_{in}^2\right)$& U \\[1mm]
$\left(S_{in}^2,+\infty\right)$      & S
\end{tabular}
\end{center}
\vspace{-0.4cm}
\end{table}

\begin{figure}[!ht]
\setlength{\unitlength}{1.0cm}
\begin{center}
\begin{picture}(5.5,6.3)(-0.4,0)
\put(-4.8,0){{\includegraphics[width=6.5cm,height=7.5cm]{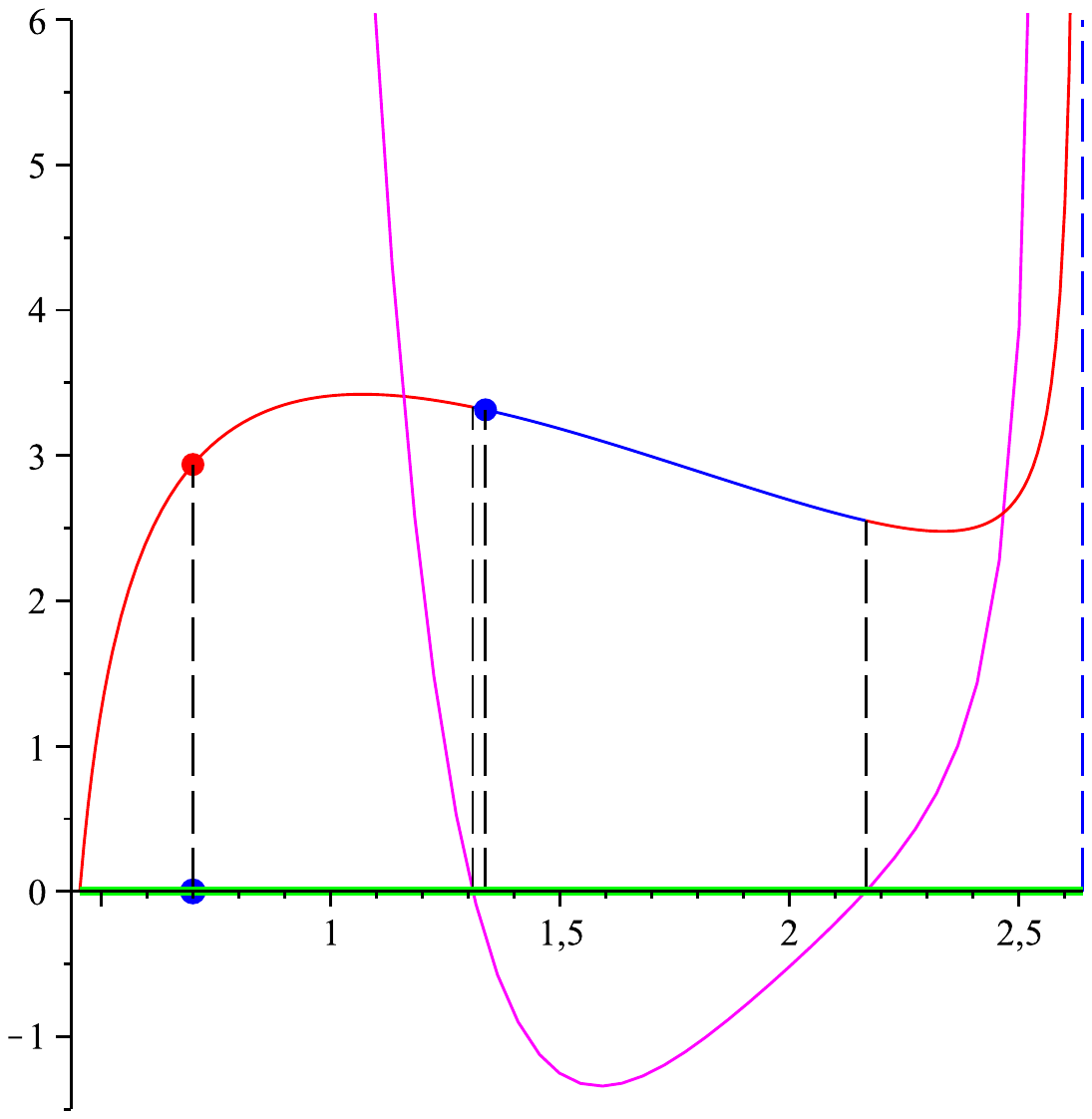}}}
\put(3,0){{\includegraphics[width=6.5cm,height=7.5cm]{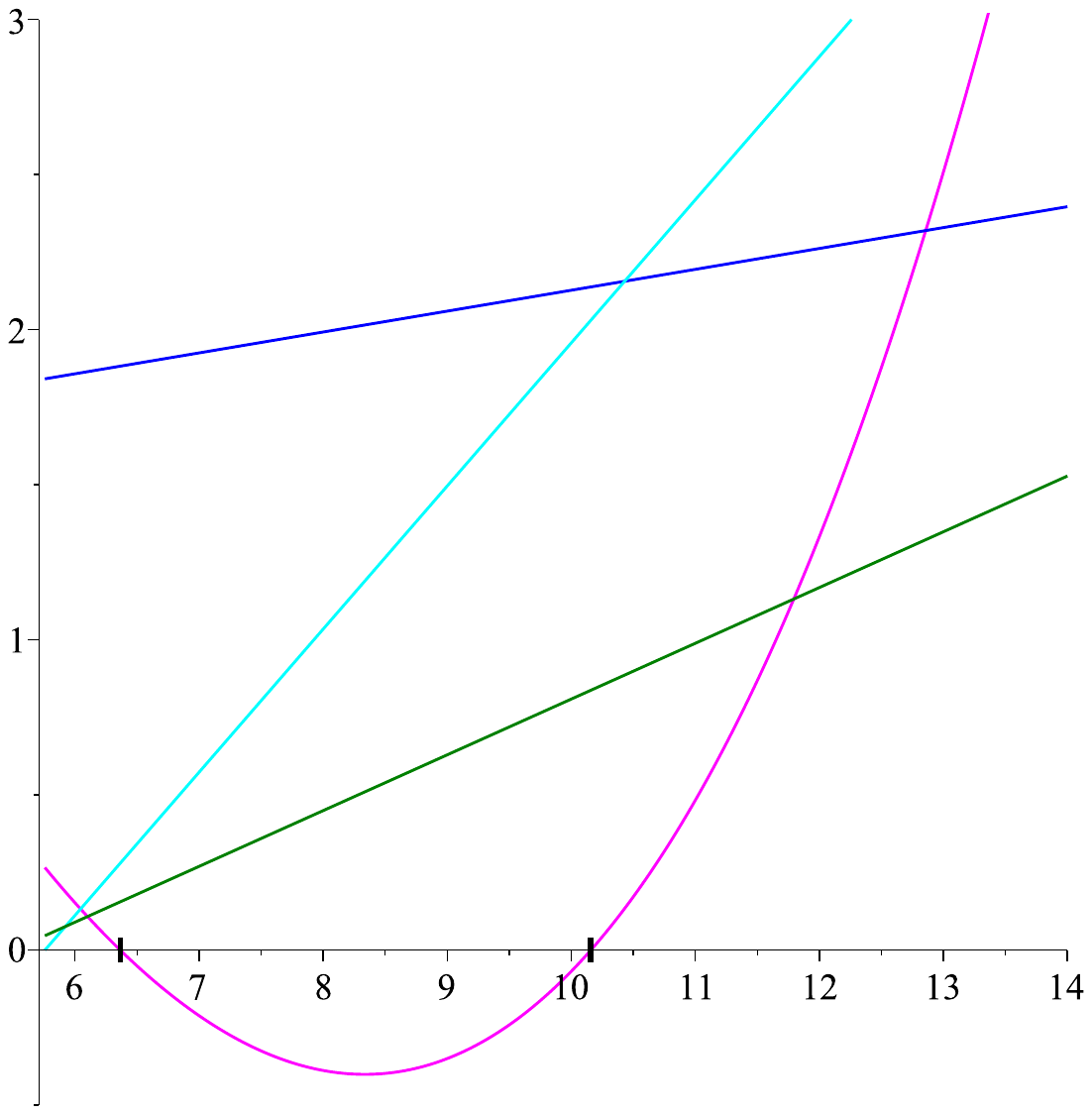}}}
\put(-1.5,6.15){\sc(a)}
\put(1.42,2.05){\sc $S$}
\put(-4,5.93){\sc $x_1$}
\put(-2.28,5.5){\sc ${\color{magenta}r_1}$}
\put(-3.85,3.5){\sc ${\color{red}H}$}
\put(-0.65,2.18){\sc ${\color{green}I}$}
\put(-3.9,1.85){\sc $\lambda_u$}
\put(1.3,1.85){\sc $\lambda_v$}
\put(-2.15,1.8){\sc $S_{in}^1$}
\put(0.1,1.8){\sc $S_{in}^2$}
\put(-1.7,2.22){\sc ${\color{blue}\mathcal{F}_2}$}
\put(-3.25,2.22){\sc ${\color{blue}\mathcal{F}_2}$}
\put(-1.8,4.28){\sc ${\color{blue}\mathcal{F}^*}$}
\put(-3.4,4.1){\sc ${\color{red}\mathcal{F}^*}$}
\put(6,6.15){\sc(b)}
\put(9.18,1.79){\sc $S_{in}$}
\put(8.3,5.5){\sc ${\color{magenta}r_1}$}
\put(8.5,3.8){\sc ${\color{green!60!black}c_3}$}
\put(8.7,5.1){\sc ${\color{blue}c_1}$}
\put(7.25,5.5){\sc ${\color{cyan!70!white}c_4}$}
\put(3.95,1.43){\sc $S_{in}^1$}
\put(6.5,1.4){\sc $S_{in}^2$}
\end{picture}
\end{center}
\vspace{-1.8cm}
\caption{(a) Steady-state diagram for the parameter set in Table \ref{Tab_Allpar2espMonod}. (b) The Routh--Hurwitz quantities $c_1$, $c_3$, $c_4$ and $r_1$ along the coexistence branch.} \label{Figc1c3c4r1StablFetoilMonod}
\end{figure}

To track the stability changes of $\mathcal{F}^*$, we plot the Routh--Hurwitz quantities $c_1$, $c_3$, $c_4$ and $r_1$ as functions of $S_{in}$. Figure \ref{Figc1c3c4r1StablFetoilMonod}(b) shows their signs along the coexistence branch. The two numerically computed zeros of $r_1$ are $S_{in}^1\simeq6.36$ and $S_{in}^2\simeq10.16$.

We also computed the eigenvalues of the Jacobian $\mathcal{I}^*$ along the coexistence branch. Two eigenvalues have negative real parts, while the remaining pair is complex conjugate:
\begin{equation*}                              \label{eqlambda14Monod}
\lambda_{3,4}(S_{in})=\alpha(S_{in})\pm i\beta(S_{in}),
\end{equation*}
At $S_{in}=S_{in}^1$ and $S_{in}=S_{in}^2$, the real part of this pair vanishes and the imaginary parts are approximately $0.288$ and $0.626$, respectively. The numerically estimated crossing speeds are
\begin{equation*}
\left.\frac{d\alpha}{dS_{in}}\right|_{S_{in}=S_{in}^1}\simeq 0.009,
\qquad
\left.\frac{d\alpha}{dS_{in}}\right|_{S_{in}=S_{in}^2}\simeq -0.004.
\end{equation*}
\begin{figure}[!ht]
\setlength{\unitlength}{1.0cm}
\begin{center}
\begin{picture}(5.5,6.2)(-0.4,0)
\put(-4.8,0){{\includegraphics[width=6.5cm,height=7.5cm]{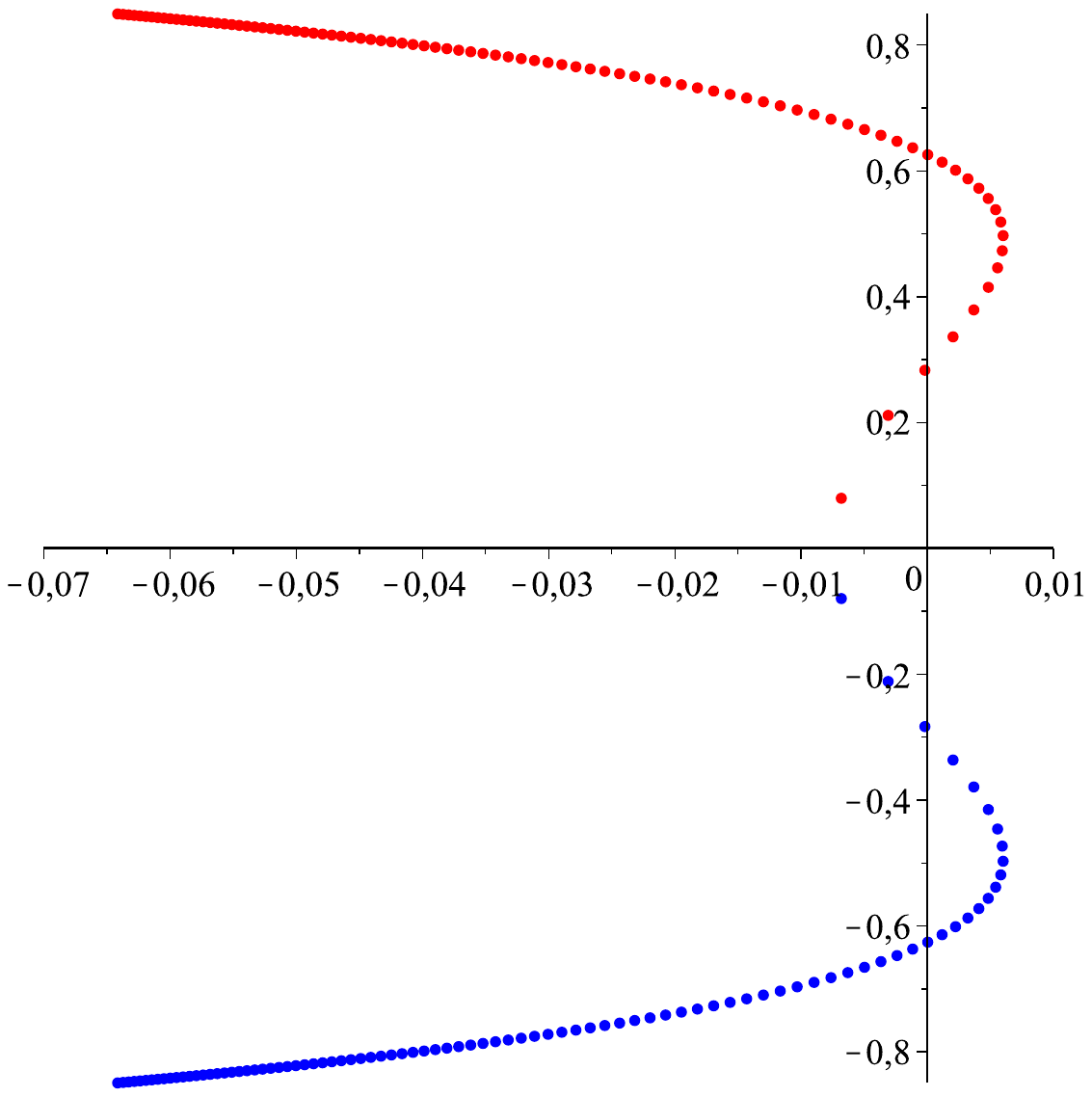}}}
\put(3,0){{\includegraphics[width=6.5cm,height=8cm]{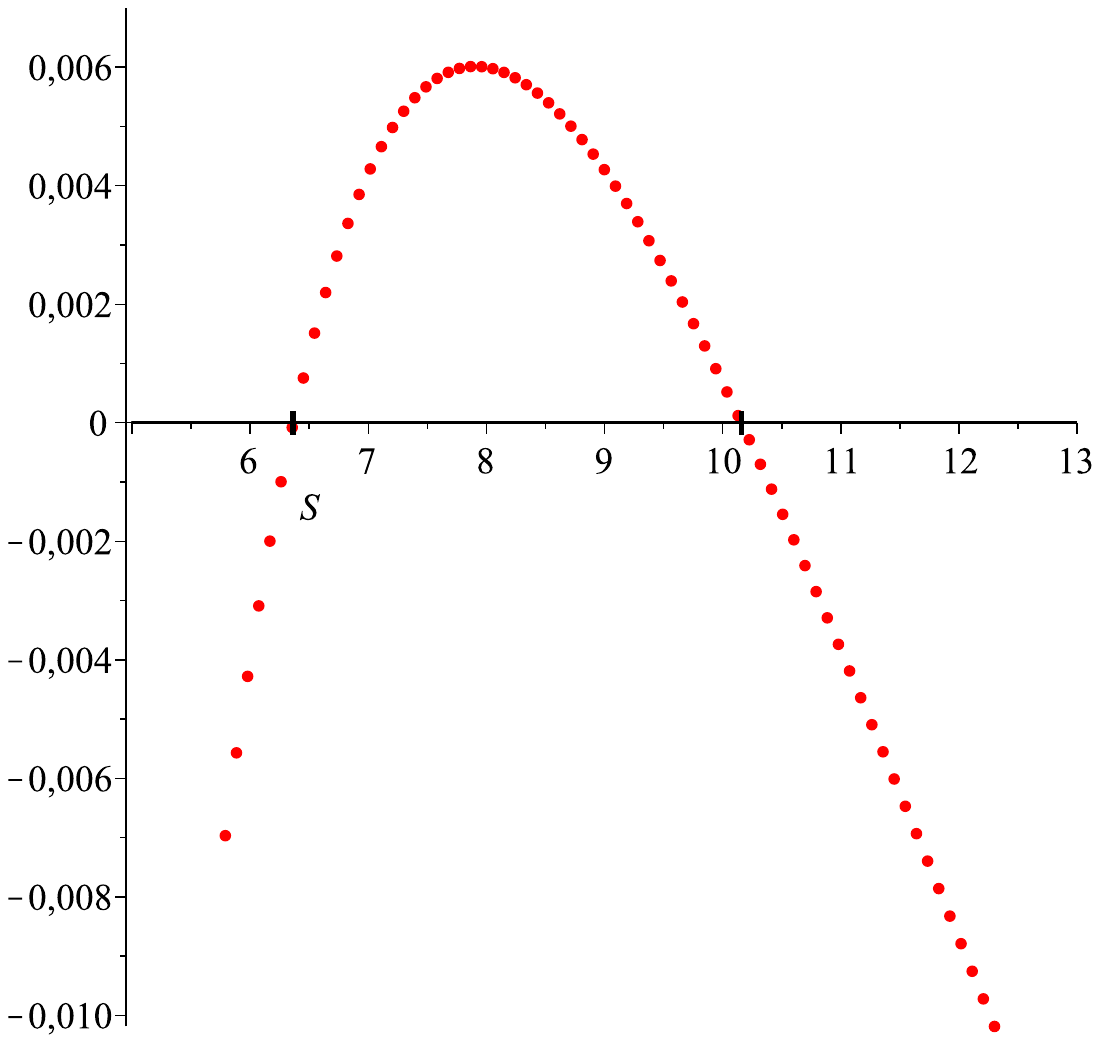}}}
\put(-2.,6.3){\sc (a)}

\put(1.37,3.5){\sc $\alpha(S_{in})$}
\put(0.5,6){\sc $\beta(S_{in})$}
\put(-3.7,5.6){\sc ${\color{red}\lambda_3}$}
\put(-0.1,3.8){\sc {\color{red}\vector(1,2){0.25}}}
\put(-3.7,1.3){\sc ${\color{blue}\lambda_4}$}
\put(-0.1,3.18){\sc {\color{blue}\vector(1,-2){0.25}}}
\put(6.5,6.3){\sc (b)}

\put(9.17,4){\sc $S_{in}$}
\put(3.9,5.98){\sc $ \alpha(S_{in})$}
\put(4.7,4.2){\sc $S_{in}^1$}
\put(7.33,4.18){\sc $S_{in}^2$}
\end{picture}
\end{center}
\vspace{-1.6cm}
\caption{(a) Variation of a pair of complex--conjugate eigenvalues. (b) The corresponding real part as $S_{in}$ increases.} \label{Fig_Eign_Valu_Sin}
\end{figure}

As $S_{in}$ increases, the complex--conjugate eigenvalue pair crosses from the left to the right half-plane at $S_{in}^1$ and returns to the left half-plane at $S_{in}^2$ (Figure \ref{Fig_Eign_Valu_Sin}). At both thresholds, the remaining eigenvalues have negative real parts, and the crossing speeds are nonzero. Thus, the coexistence equilibrium undergoes two Hopf bifurcations. Numerical simulations confirm a stable periodic orbit for intermediate values of $S_{in}$, where the coexistence equilibrium is unstable.
\begin{figure}[!ht]
\setlength{\unitlength}{1.0cm}
\begin{center}
\begin{picture}(5.5,5.8)(0.4,0)
\put(-5.2,0){\includegraphics[width=9cm,height=11.4cm]{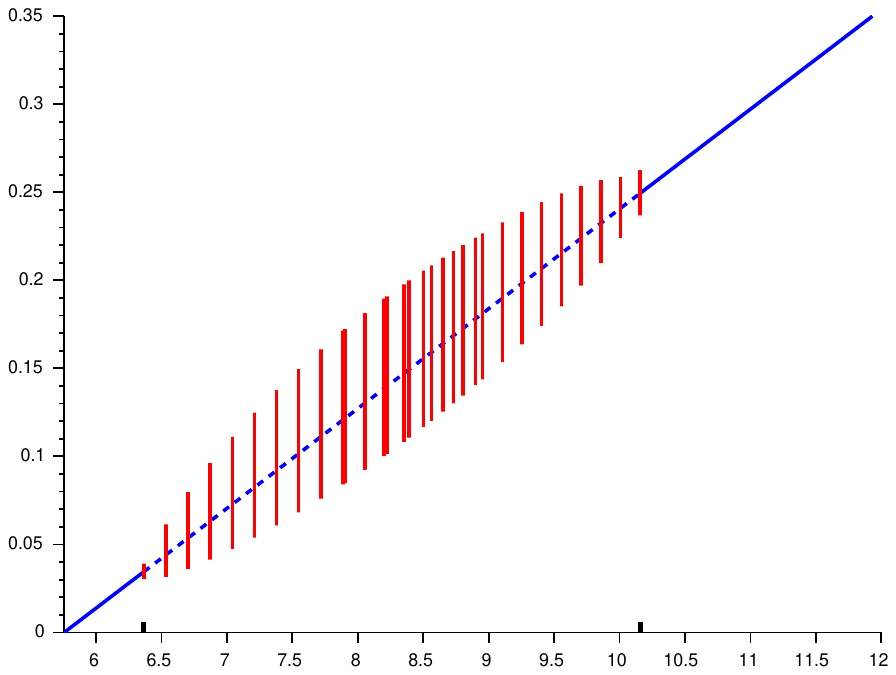}}
\put(2.5,0){{\includegraphics[width=9cm,height=11.4cm]{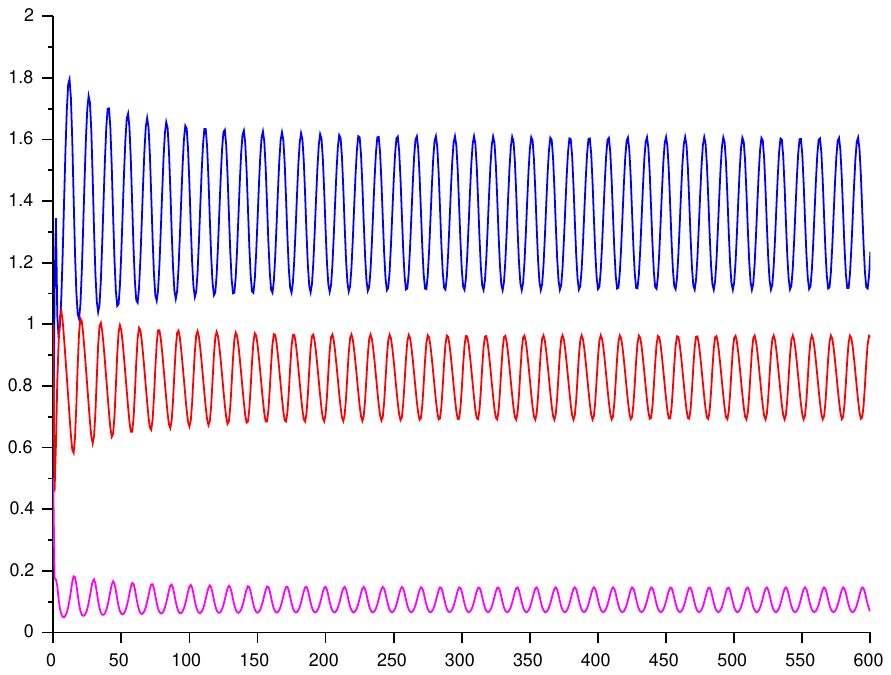}}}
\put(-1,5.5){\sc (a)}

\put(-3.8,5.25){\sc $x_2$}
\put(0.4,0.7){\sc $S_{in}^2$}
\put(-3.3,0.7){\sc $S_{in}^1$}
\put(1.3,4.75){\sc {$\color{blue}\mathcal{F}^*$}}

\put(2.35,1.1){\sc $S_{in}$}
\put(6.5,5.5){\sc (b)}

\put(6.8,0.7){\sc $Time$}
\put(10.03,3.75){\sc ${\color{blue}S}$}
\put(10.03,2.72){\sc ${\color{red}x_1}$}
\put(10.03,1.3){\sc ${\color{magenta}x_2}$}

\end{picture}
\end{center}
\vspace{-1.33cm}
\caption{(a) Numerical bifurcation diagram of $x_2$ as a function of $S_{in}\in[5.75,12]$ for system (\ref{ModFlocGen2Esp}). The diagram shows the coexistence equilibrium and the stable periodic oscillations found between the two Hopf thresholds. (b) Time series illustrating sustained oscillations of the populations, corresponding to oscillatory coexistence, for the initial conditions shown.} \label{Fig_BD_X2_SinMonod}
\end{figure}

Figure \ref{Fig_BD_X2_SinMonod}(a) presents the numerical bifurcation diagram of $x_2$ as $S_{in}$ varies. The stability analysis and simulations yield the following behavior:
\begin{itemize}
\item $S_{in}^{\dagger}<S_{in}<S_{in}^1$: the tested trajectories converge to the stable equilibrium $\mathcal{F}^*$.
\item $S_{in}^1<S_{in}<S_{in}^2$: $\mathcal{F}^*$ is unstable, and trajectories converge to a stable periodic orbit, yielding oscillatory coexistence. This illustrates how flocculation can support the persistence of both species along this stable limit cycle; see Figure \ref{Fig_BD_X2_SinMonod}(b). The cycle amplitude first increases and then decreases as $S_{in}$ varies.
\item $S_{in}>S_{in}^2$: $\mathcal{F}^*$ is stable again, and the tested trajectories converge to this coexistence equilibrium.
\end{itemize}

\subsection{Hopf bifurcations and oscillatory coexistence with a non-monotone Haldane response} \label{subsec:Hopf_Haldane}
For the numerical examples, we use a Haldane growth function for the isolated bacteria and Monod growth functions for the attached bacteria and the second species:
\begin{equation}                                          \label{eqf2}
f_u(S)=\frac{m_uS}{k_u+S+\frac{S^2}{k_i}},\qquad
f_v(S)=\frac{m_vS}{k_v+S},\qquad
f_2(S)=\frac{m_2S}{k_2+S}.
\end{equation}
In the Haldane function, $m_u$ is a growth-rate scale parameter, $k_u$ is the saturation parameter, and $k_i$ is the substrate-inhibition constant; substrate inhibition makes the peak value of $f_u$ lower than $m_u$. In the Monod functions, $m_j$ and $k_j$, for $j\in\{v,2\}$, denote the maximum specific growth rates and half-saturation constants, respectively. In particular, $m_2$ is the maximum specific growth rate of the second species and is used as the bifurcation parameter. Unless otherwise stated, all other parameters are fixed at the values listed in Table \ref{Tab_Allpar2esp}. Since $f_2(\lambda_2)=D_2$, the break--even concentration is
$$
\lambda_2(m_2)=\frac{k_2D_2}{m_2-D_2},\qquad m_2>D_2.
$$



For the parameter set in Table \ref{Tab_Allpar2esp}, the Haldane growth function intersects the removal rate $D_u$ at $\lambda_u\simeq0.238$ and $\mu_u\simeq2.624$, while $\lambda_v\simeq4.199$ and $\lambda_b=+\infty$. With $S_{in}=3.5$, the biologically admissible coexistence branch $\mathcal{F}^*$ is obtained for $\lambda_2\in(\lambda_u,\mu_u)$, or equivalently $1.662<m_2<8.86$; all four equilibrium components are positive on this open interval. We determined this minimum by numerically solving the equilibrium equations as $m_2$ varies and minimizing the resulting $x_2^*(m_2)$ along the admissible coexistence branch; it is approximately $0.009$ at $m_2\simeq2.197$. The numerical zeros of $r_1$ on this branch occur at $m_2^1\simeq1.892$ and $m_2^2\simeq2.184$. At these points, respectively, $\mathcal{F}^*\simeq(1.988,0.723,0.498,0.212)$ and $\mathcal{F}^*\simeq(1.520,0.980,0.896,0.009)$, with components ordered as $(S,u,v,x_2)$. In both cases $c_1,c_3,c_4>0$, the critical eigenvalues are $\pm0.060\,i$ and $\pm0.019\,i$, respectively, and the other two eigenvalues have negative real parts. The crossing speeds are $d\operatorname{Re}(\lambda)/dm_2\simeq0.148$ and $-0.132$. The first Lyapunov coefficients, computed using MATCONT \cite{MATCONT2023}, are approximately $-0.700$ and $-10.667$, respectively. Thus, both points are supercritical Hopf bifurcations, each giving rise locally to a stable periodic orbit on the side where $\mathcal{F}^*$ is unstable. The bifurcation diagram and simulations below indicate that the stable periodic orbits belong to a branch connecting the two Hopf points.

As $m_2$ varies, we track the existence and stability of the steady states of system (\ref{ModFlocGen2Esp}). Table \ref{TableExiStabBD2esp} summarizes the resulting regimes in terms of $\lambda_2$. Here, $S$ and $U$ denote stable and unstable, respectively, and $\lambda_2^i:=\lambda_2(m_2^i)$ for $i=1,2$.
\begin{table}[H]
\caption{Existence and stability of steady states of (\ref{ModFlocGen2Esp}) as a function of $\lambda_2$.} \label{TableExiStabBD2esp}
\vspace{-0.3cm}
\begin{center}
\begin{tabular}{l|lll}			
Interval of $\lambda_2$               & $\mathcal{F}_0$ & $\mathcal{F}_2$ & $\mathcal{F}^*$ \\[1mm] \hline
$\left(\lambda_u,\lambda_2^2\right)$  &        U        &       U         &        S               \\[1mm]
$\left(\lambda_2^2,\lambda_2^1\right)$&        U        &       U         &        U               \\[1mm]
$\left(\lambda_2^1,\mu_u\right)$      &        U        &       U         &         S
\end{tabular}
\end{center}
\vspace{-0.4cm}												
\end{table}

\begin{figure}[!ht]
\setlength{\unitlength}{1.0cm}
\begin{center}
\begin{picture}(4.5,5.2)(-0.05,0)
\put(-5.6,0){\includegraphics[width=5cm,height=5.5cm]{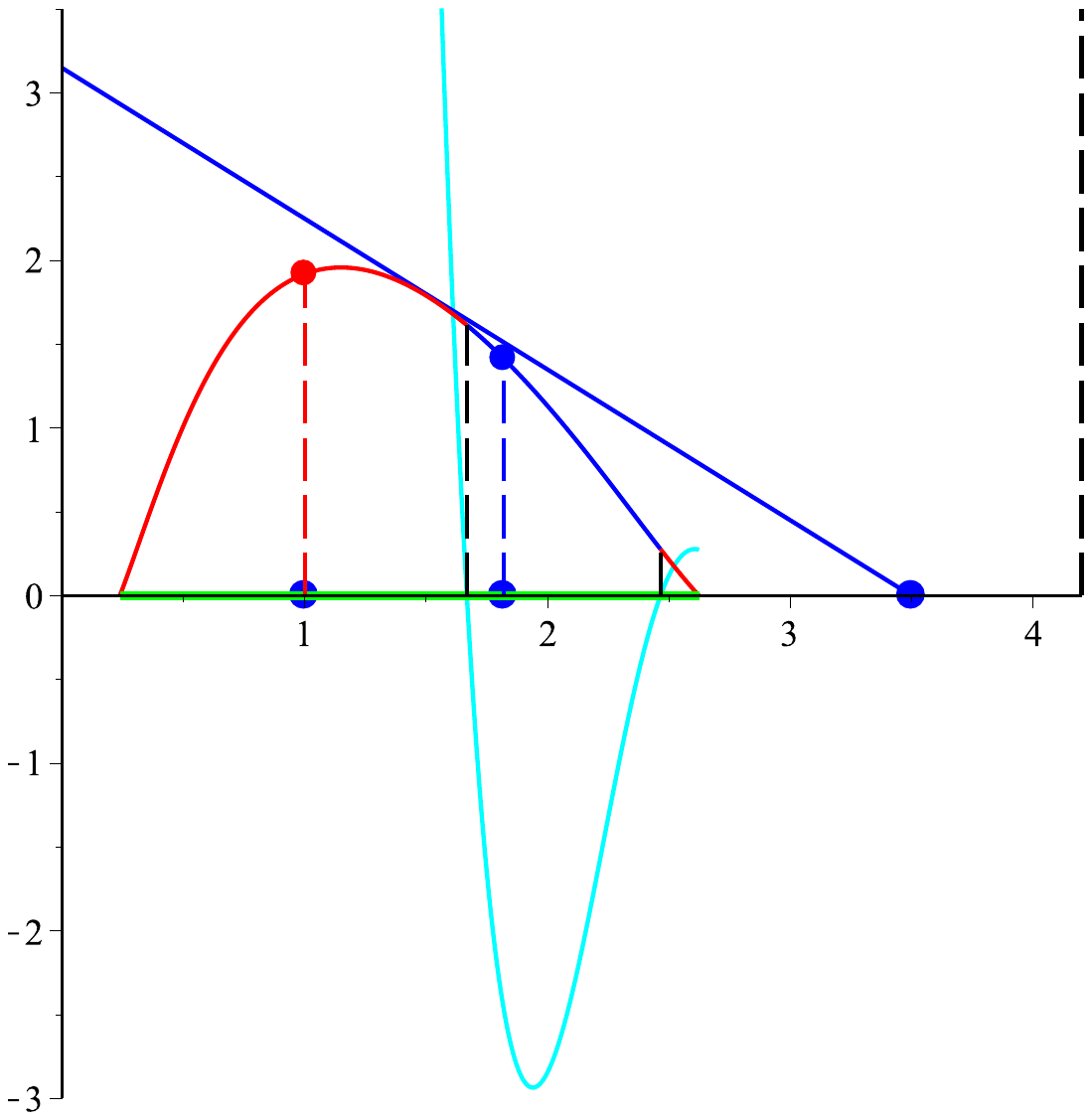}}
\put(-0.1,0){\includegraphics[width=5cm,height=5.5cm]{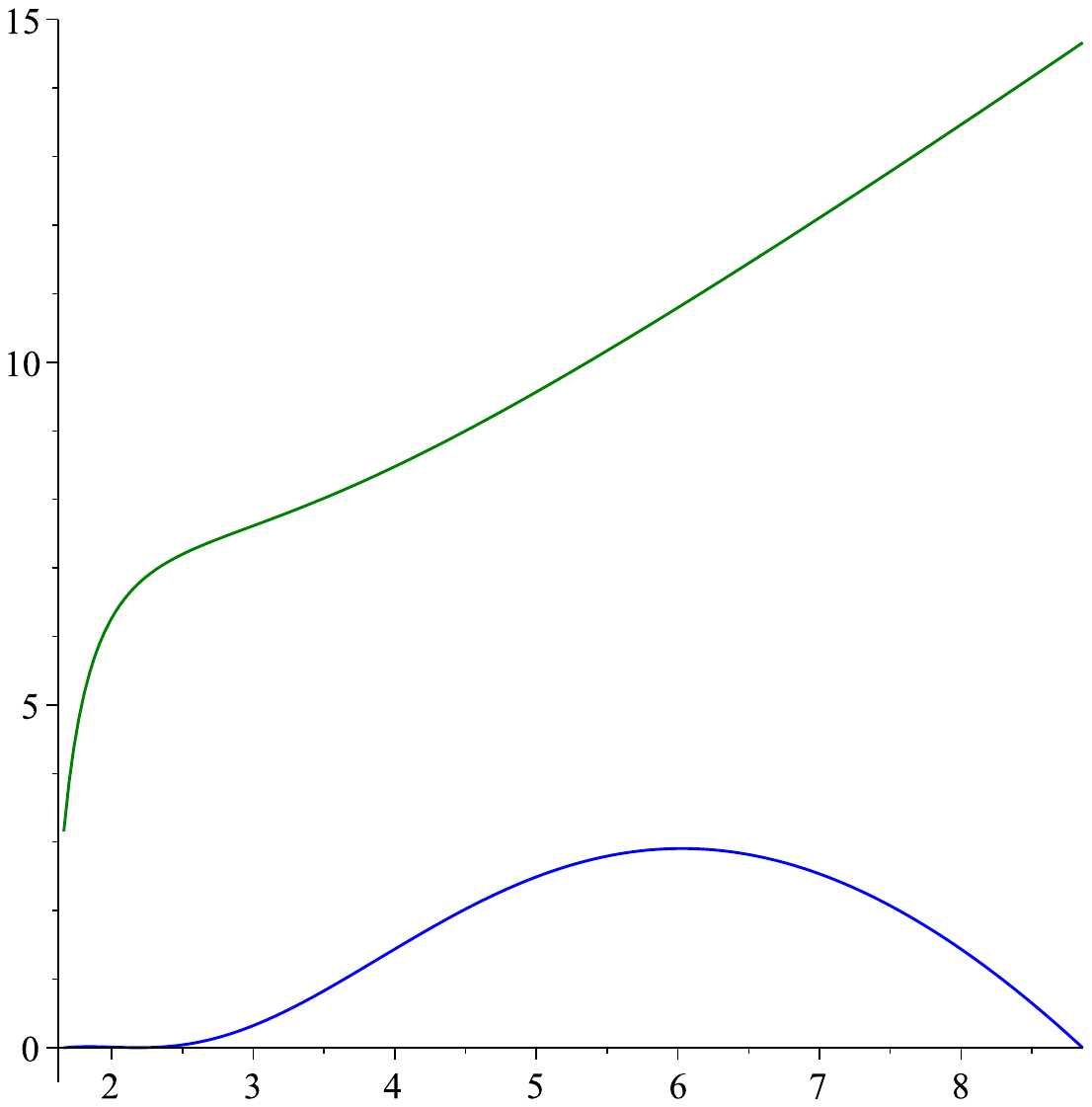}}
\put(5,0){\includegraphics[width=5cm,height=5.5cm]{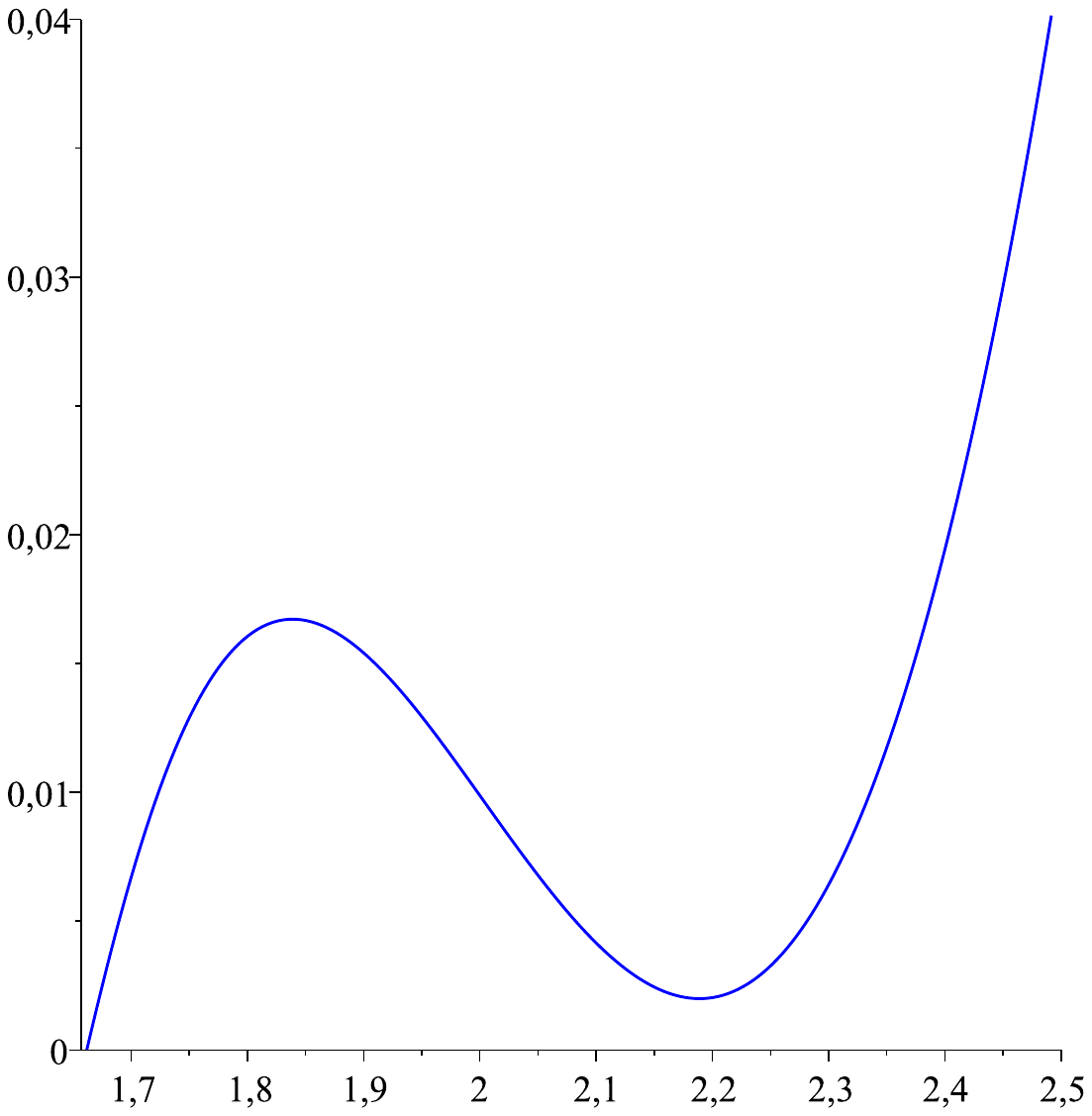}}
\put(-5.6,-4.6){\includegraphics[width=5cm,height=5.5cm]{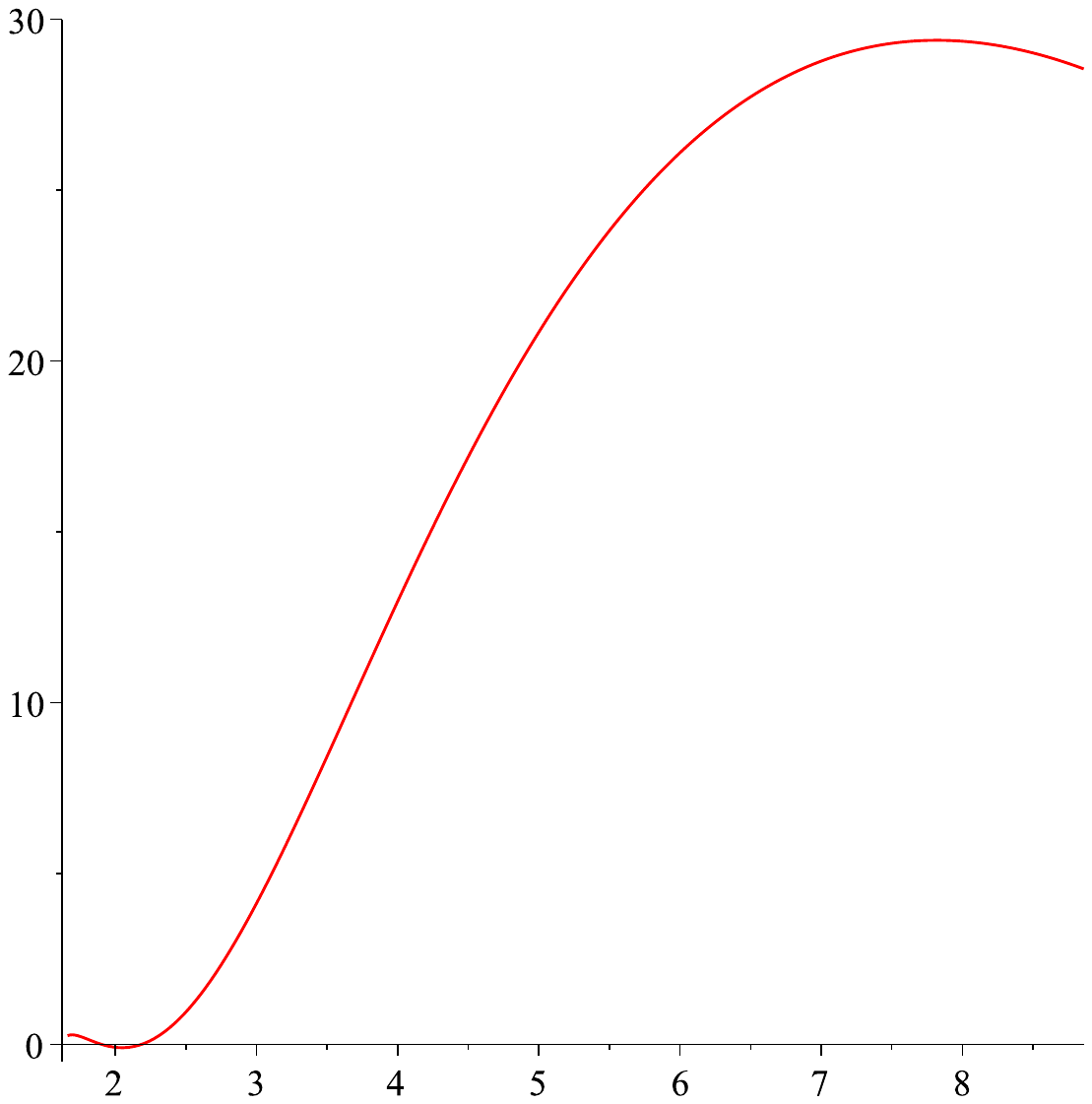}}
\put(-0.1,-4.6){\includegraphics[width=5cm,height=5.5cm]{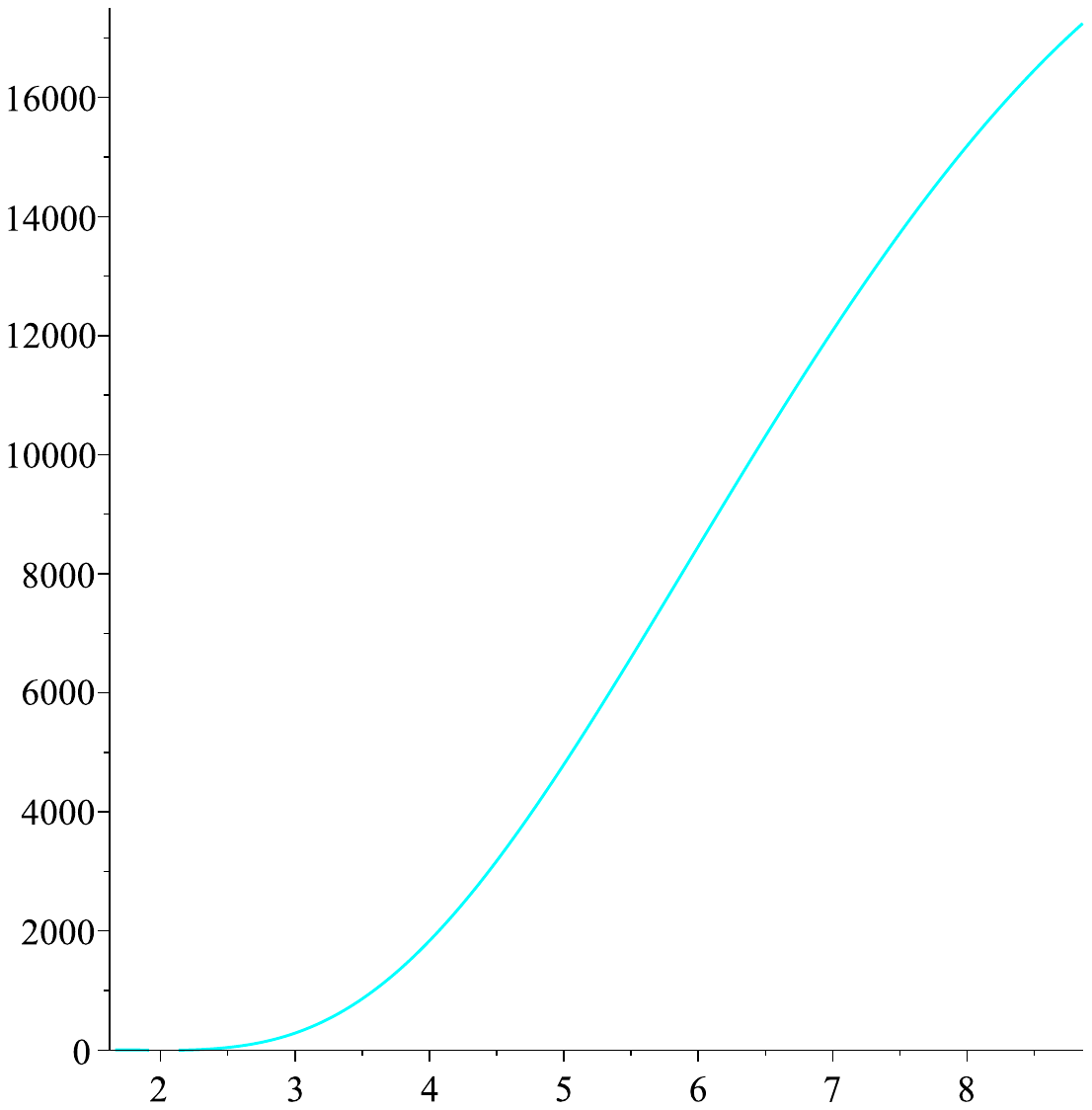}}
\put(5,-4.6){\includegraphics[width=5cm,height=5.5cm]{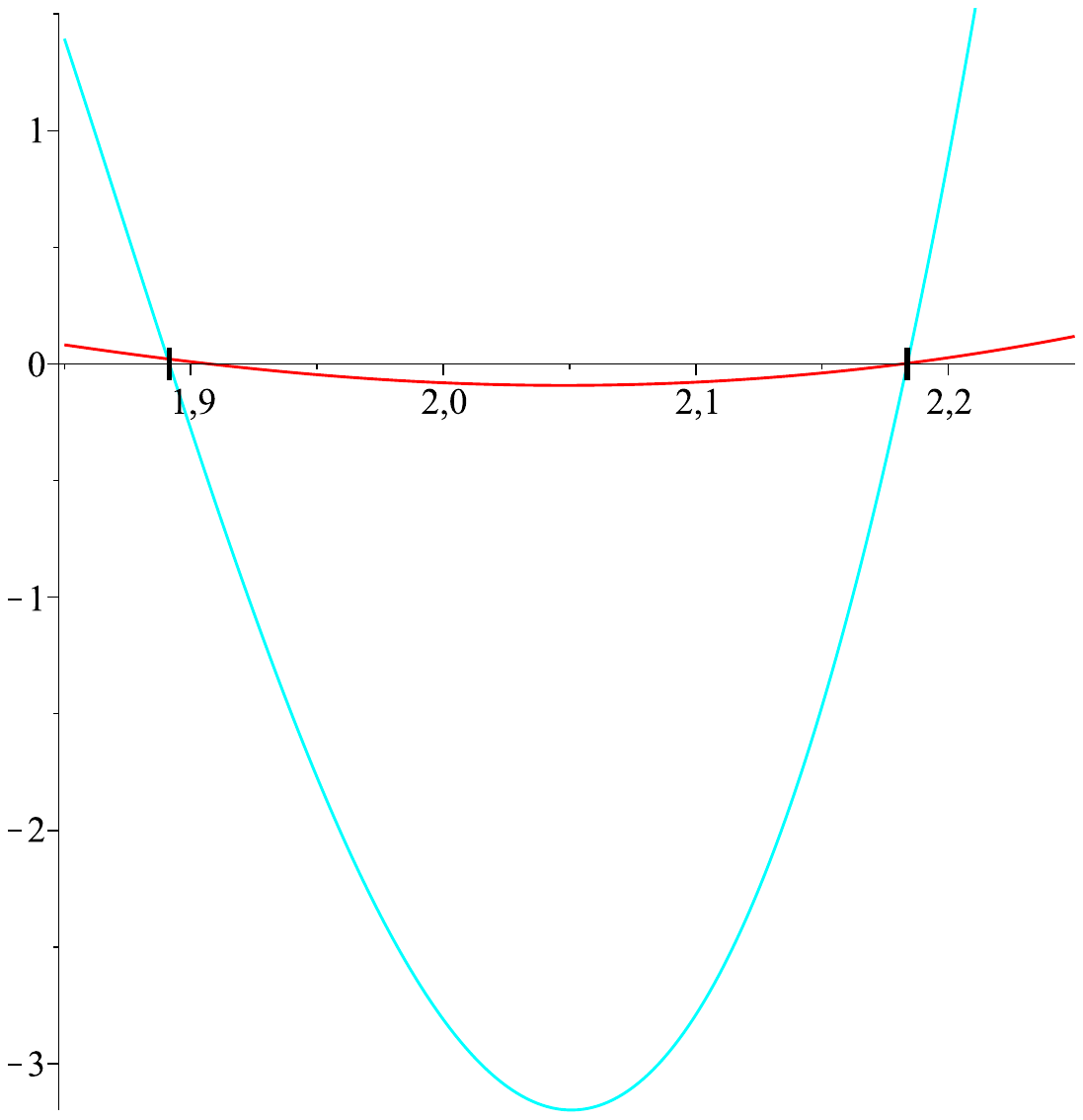}}
\put(-2.8,4.7){\sc(a)}

\put(-0.75,2.45){\sc $S$}
\put(-4.9,4.30){\sc $x_1$}
\put(-3.65,4.15){\sc ${\color{cyan!70!white}r_1}$}
\put(-4.65,3.05){\sc ${\color{red}H}$}
\put(-3.65,2.55){\sc ${\color{green}I}$}
\put(-1.6,2.60){\sc ${\color{blue}\mathcal{F}_0}$}
\put(-5,4.25){\makebox(0,0)[r]{\sc $D S_{in}$}}
\put(-1.65,2.20){\sc $S_{in}$}
\put(-4.88,2.25){\sc $\lambda_u$}
\put(-2.4,2.25){\sc $\mu_u$}
\put(-0.95,2.25){\sc $\lambda_v$}
\put(-2.7,2.15){\sc $\lambda_2^1$}
\put(-3.6,2.15){\sc $\lambda_2^2$}
\put(-3.1,2.60){\sc ${\color{blue}\mathcal{F}_2}$}
\put(-4.3,2.60){\sc ${\color{blue}\mathcal{F}_2}$}
\put(-3.2,3.35){\sc ${\color{blue}\mathcal{F}^*}$}
\put(-4.25,3.5){\sc ${\color{red}\mathcal{F}^*}$}
\put(2.5,4.7){\sc(b)}

\put(4.75,0.95){\sc $m_2$}
\put(3.6,3.9){\sc ${\color{green!60!black}c_1}$}
\put(3.6,1.65){\sc ${\color{blue}c_4}$}
\put(7.5,4.7){\sc(c)}

\put(9.85,0.95){\sc $m_2$}
\put(9.25,3.9){\sc ${\color{blue}c_4}$}
\put(-2.8,0){\sc(d)}

\put(-0.75,-3.65){\sc $m_2$}
\put(-3,-0.9){\sc ${\color{red}c_3}$}
\put(2.5,0){\sc(e)}

\put(4.75,-3.65){\sc $m_2$}
\put(3.7,-0.9){\sc ${\color{cyan}r_1}$}
\put(7.5,0){\sc(f)}

\put(9.85,-1.45){\sc $m_2$}
\put(6.08,-1.27){\sc$m_2^1$}
\put(8.8,-1.27){\sc$m_2^2$}
\put(9.45,-1.25){\color{red}\sc{$c_3$}}	
\put(9.05,-0.5){\sc ${\color{cyan}r_1}$}	
\end{picture}
\end{center}
\vspace{3.3cm}
\caption{(a) Stability changes for $\lambda_2\in I$. The positive equilibrium $\mathcal{F}^*$ is stable along the red branch and unstable along the blue branch. (b) The functions $c_1(m_2)$ and $c_4(m_2)$. (c) Magnification of $c_4(m_2)$. (d) The function $c_3(m_2)$. (e) The function $r_1(m_2)$. (f) Magnification of $c_3(m_2)$ and $r_1(m_2)$.} \label{Figc1c3c4r1StablFetoil}
\end{figure}

To assess the stability of $\mathcal{F}^*$, we plot the Routh--Hurwitz quantities $c_1$, $c_3$, $c_4$, and $r_1$ as functions of $m_2$. Figure \ref{Figc1c3c4r1StablFetoil}(a) presents the steady-state diagram for the parameter set in Table \ref{Tab_Allpar2esp}; panels (b)--(f) show the parameter intervals in which these quantities are positive. The reported critical values are approximately $m_2^1=1.892$ and $m_2^2=2.184$, where $r_1(m_2)=0$.

To investigate the reported Hopf bifurcations, we compute the eigenvalues of the Jacobian $\mathcal{I}^*$ at $\mathcal{F}^*$. Along the computed branch, two eigenvalues are real and negative, while the remaining pair is complex conjugate:
\begin{equation*}                                    \label{eqlambda14}
\lambda_{3,4}(m_2)=\alpha(m_2)\pm i\beta(m_2),
\end{equation*}
At the two reported critical values, $m_2=m_2^1$ and $m_2=m_2^2$, this pair is purely imaginary: $\alpha(m_2^j)=0$ and $\beta(m_2^j)\neq0$ for $j=1,2$. The corresponding transversality conditions are
\begin{equation*}
\alpha^\prime(m_2^1)>0,\qquad \alpha^\prime(m_2^2)<0.
\end{equation*}
\begin{figure}[!ht]
\setlength{\unitlength}{1.0cm}
\begin{center}
\begin{picture}(5.5,6.2)(-0.4,0)
\put(-4.8,0){{\includegraphics[width=6.5cm,height=8cm]{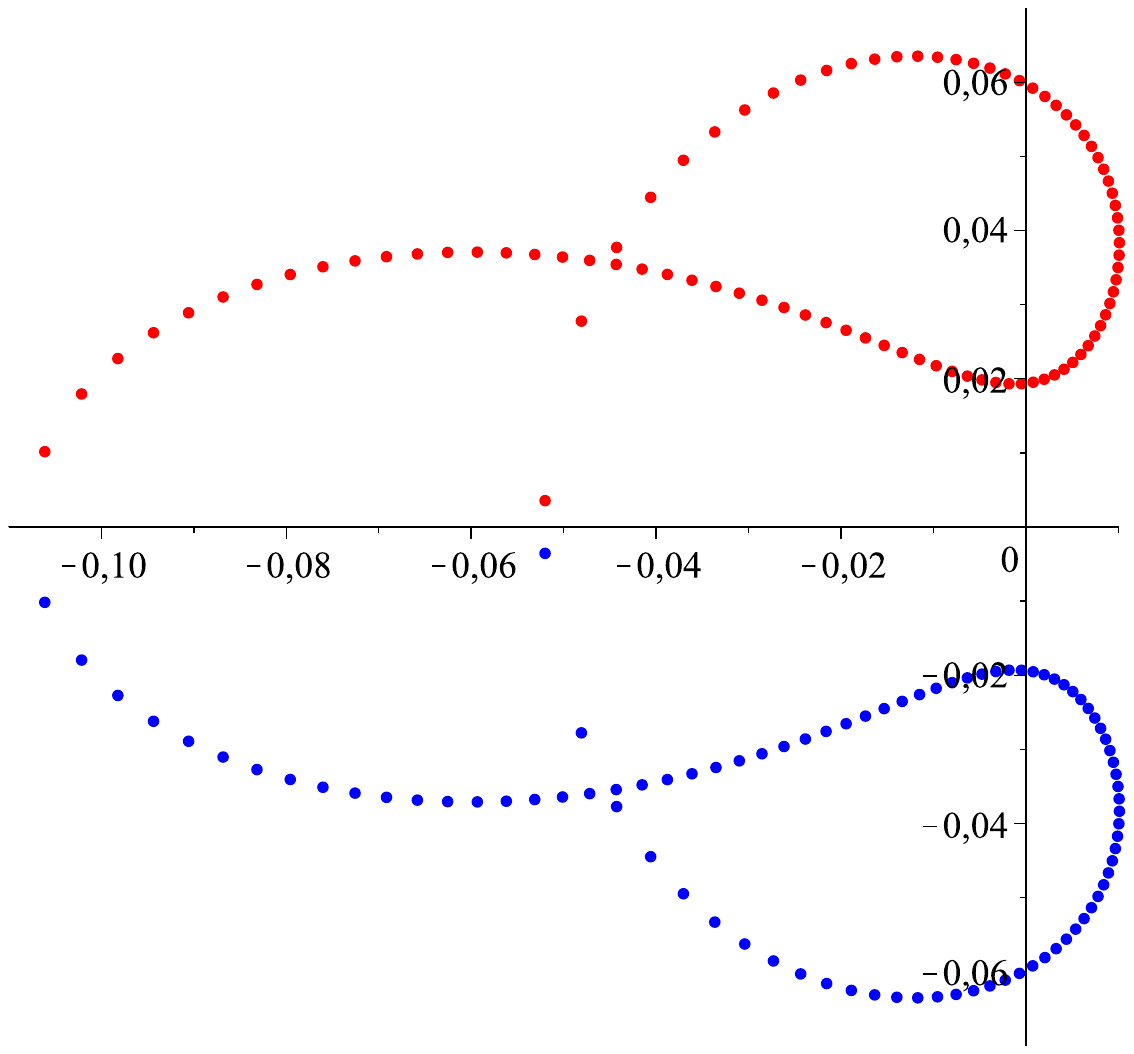}}}
\put(3,0){{\includegraphics[width=6.5cm,height=8cm]{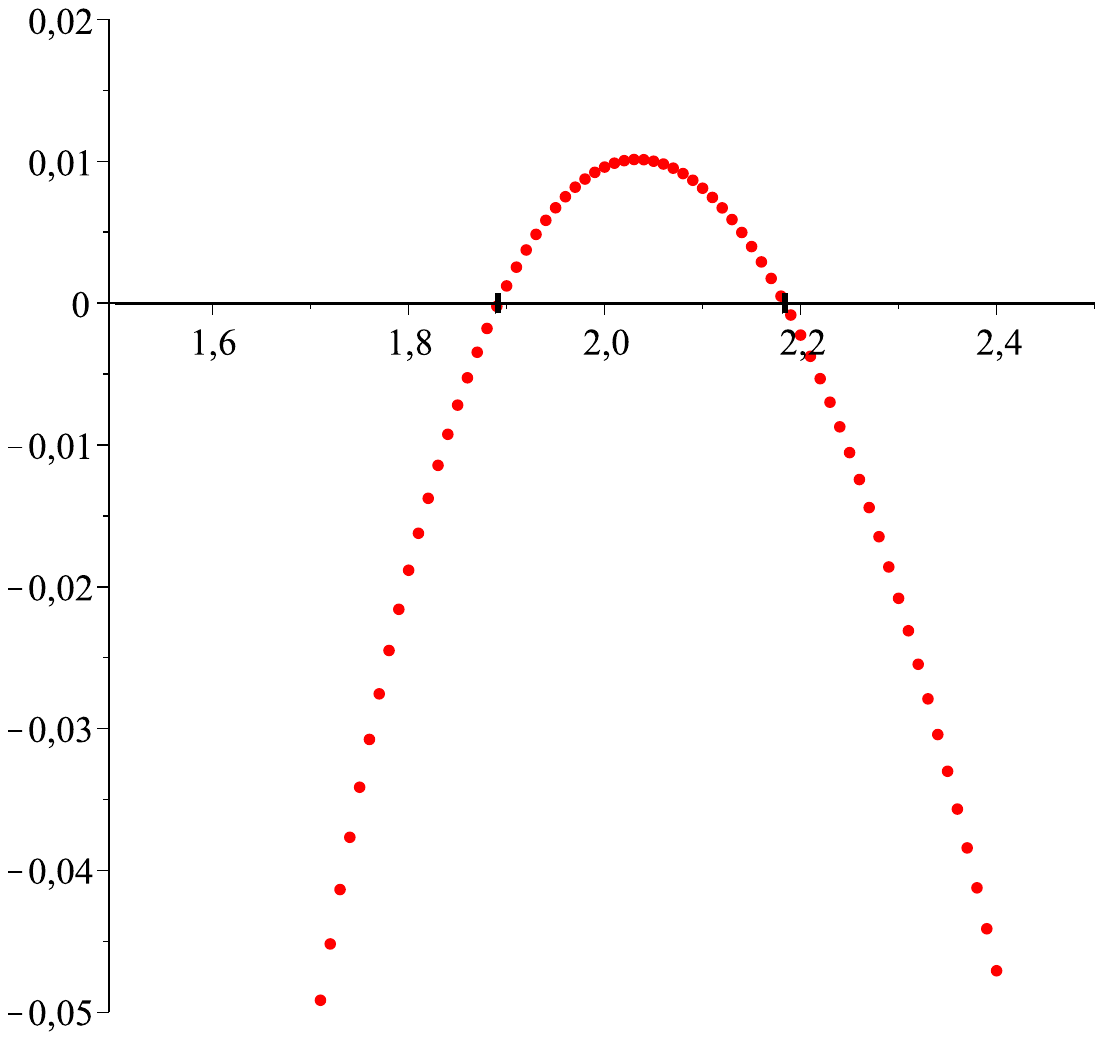}}}
\put(-2.,6.2){\sc (a)}

\put(1.45,3.5){\sc $\alpha(m_2)$}
\put(0.55,6){\sc $\beta(m_2)$}
\put(-4.5,4.1){\sc ${\color{red}\lambda_3}$}
\put(-1.9,4){\sc {\color{red}\vector(1,2){0.25}}}
\put(-4.5,2.9){\sc ${\color{blue}\lambda_4}$}
\put(-1.9,3.){\sc {\color{blue}\vector(1,-2){0.25}}}
\put(6,6.2){\sc (b)}

\put(9.3,4.5){\sc $m_2$}
\put(3.8,6){\sc $ \alpha(m_2)$}
\put(5.73,4.67){\sc $m_2^1$}
\put(7.6,4.67){\sc $m_2^2$}
\end{picture}
\end{center}
\vspace{-1.6cm}
\caption{(a) Variation of a pair of complex--conjugate eigenvalues. (b) The corresponding real part as $m_2$ increases.} \label{Fig_Eign_Valu_m2}															 			
\end{figure}

Figure \ref{Fig_Eign_Valu_m2} illustrates the eigenvalue crossings at the two critical values. The first Lyapunov coefficients establish the supercriticality and local stability near each Hopf point; the bifurcation diagram and simulations below indicate that the stable periodic-orbit branch connects the two points.
\begin{figure}[!ht]
\setlength{\unitlength}{1.0cm}
\begin{center}
\begin{picture}(5.5,5.8)(0.4,0)
\put(-5.2,0){\includegraphics[width=9cm,height=11.4cm]{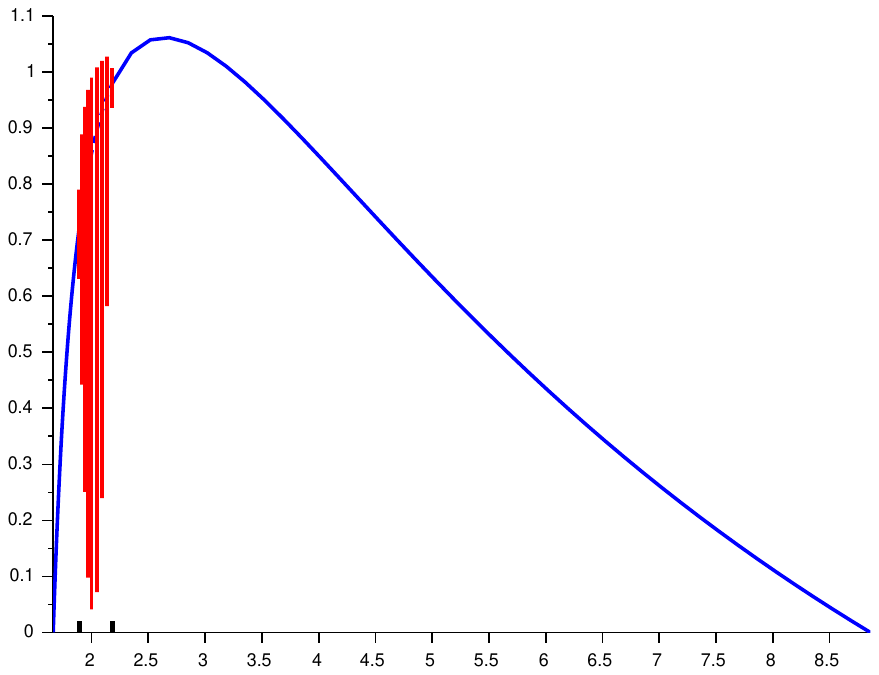}}
\put(2.5,0){{\includegraphics[width=9cm,height=11.4cm]{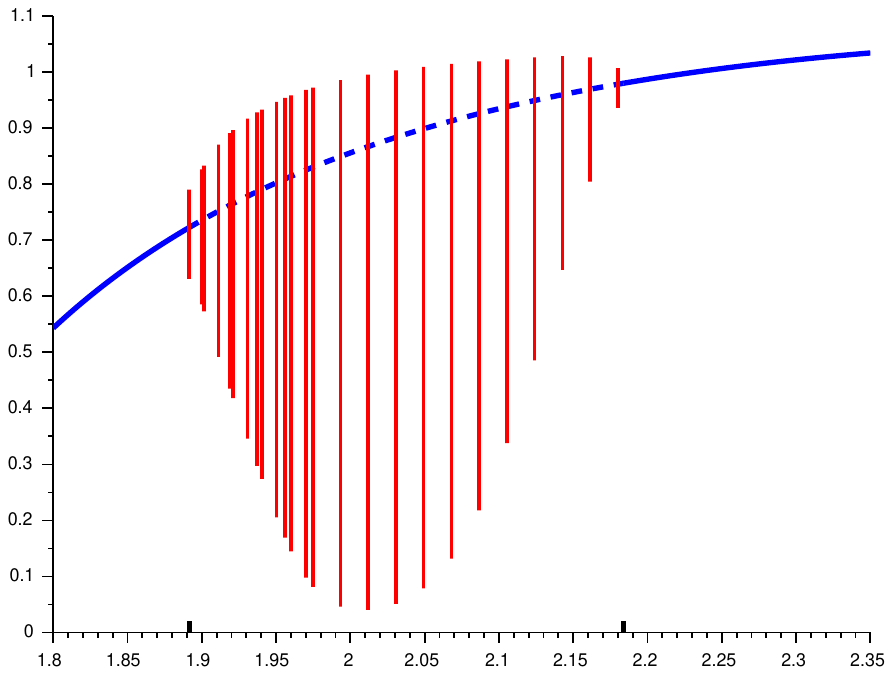}}}
\put(-2,5.5){\sc (a)}

\put(-3.7,5.25){\sc $u$}
\put(-3.7,0.7){\sc $m_2^1$}
\put(-3.3,0.7){\sc $m_2^2$}
\put(-0.3,3){\sc {$\color{blue}\mathcal{F}^*$}}

\put(2.35,1.1){\sc $m_2$}
\put(6.5,5.5){\sc (b)}

\put(4,5.25){\sc $u$}
\put(5,1.3){\sc $m_2^1$}
\put(8.1,1.3){\sc $m_2^2$}
\put(9.1,4.95){\sc {$\color{blue}\mathcal{F}^*$}}

\put(10.07,1.1){\sc $m_2$}
\end{picture}
\end{center}
\vspace{-1.33cm}
\caption{(a) Bifurcation diagram of $u$ as a function of $m_2\in[1.67,8.86]$ for system (\ref{ModFlocGen2Esp}). (b) Magnified view of the stable periodic-orbit branch between the two supercritical Hopf bifurcations.} \label{Fig_BD_U_m_2}
\end{figure}

\begin{figure}[!ht]
\setlength{\unitlength}{1.0cm}
\begin{center}
\begin{picture}(5.5,5.8)(0,0)
\put(-5.9,0){\includegraphics[width=9cm,height=11.5cm]{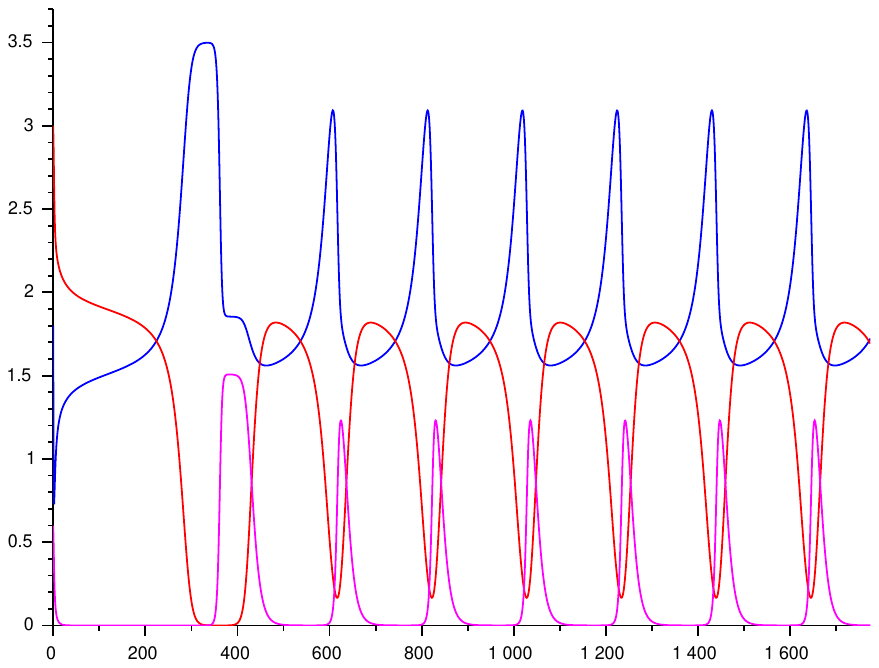}}
\put(1.7,0){{\includegraphics[width=8.7cm,height=11.5cm]{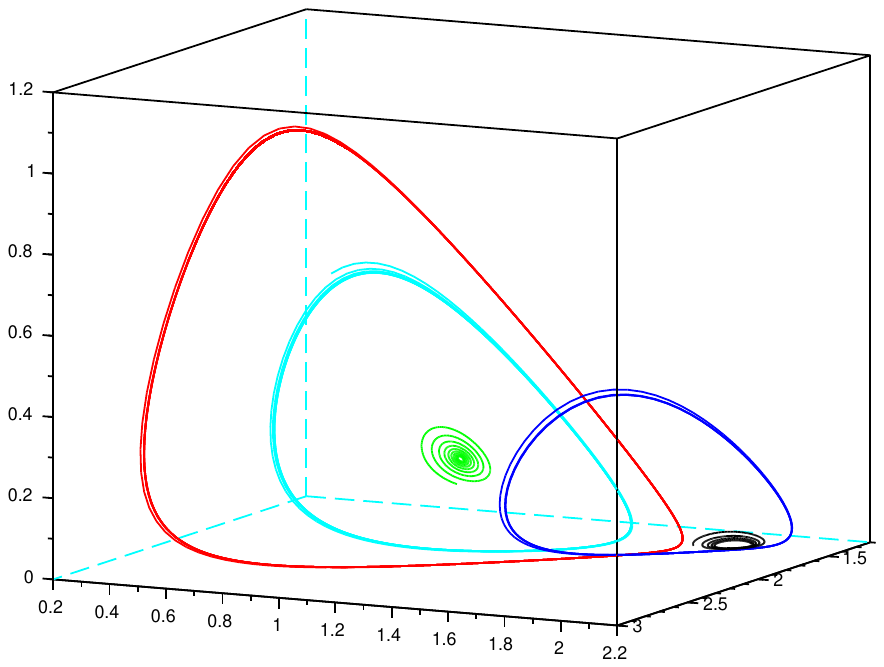}}}
\put(-2,5.5){\sc (a)}

\put(-1.8,0.7){\sc $Time$}
\put(1.25,4.1){\sc $m_2=1.96$}
\put(1.25,3.6){\sc ${\color{blue}S}$}
\put(1.3,2.5){\sc ${\color{red}x_1}$}
\put(1.35,1.4){\sc ${\color{magenta}x_2}$}
\put(6.5,5.5){\sc (b)}

\put(8,1.1){\sc $S$}
\put(4.8,0.9){\sc $x_1$}
\put(2.6,3){\sc $x_2$}
\put(9.2,4.){\sc ${\color{green}m_2=1.875}$}
\put(9.2,3.5){\sc ${\color{cyan}m_2=1.915}$}
\put(9.2,3){\sc ${\color{red}m_2=1.940}$}
\put(9.2,2.5){\sc ${\color{blue}m_2=2.155}$}
\put(9.2,2){\sc ${\color{black}m_2=2.185}$}
\end{picture}
\end{center}
\vspace{-1.3cm}
\caption{(a) Time series of $S$, $x_1$, and $x_2$ at $m_2=1.96$, illustrating sustained oscillatory coexistence. (b) Computed trajectories and periodic orbits in the projection $(S,x_1,x_2)$ for selected values of $m_2$.} \label{Fig_3D_Cycl_m2}
\end{figure}

To illustrate how the coexistence dynamics change with $m_2$, Figure \ref{Fig_BD_U_m_2} presents the one-parameter bifurcation diagram of $u$, with all other parameters fixed. It shows the loss of stability of the coexistence equilibrium at the first Hopf bifurcation and the emergence of a stable periodic-orbit branch, which extends to the second Hopf bifurcation, where the equilibrium regains stability. The magnified view in Figure \ref{Fig_BD_U_m_2}(b) makes this interval of oscillatory coexistence clearer. The numerical results are summarized as follows:
\begin{itemize}
\item \textbf{For $m_2<m_2^1$:} The coexistence equilibrium $\mathcal{F}^*$ is stable, and the tested trajectories converge to it; $\mathcal{F}_0$ and $\mathcal{F}_2$ are unstable.
\item \textbf{For $m_2^1<m_2<m_2^2$:} The coexistence equilibrium $\mathcal{F}^*$ is unstable. At selected values of $m_2$ in this interval, simulations show stable oscillations in which both species persist; see Figure \ref{Fig_3D_Cycl_m2}. The bifurcation diagram shows a stable cycle branch connecting the two Hopf points.
\item \textbf{For $m_2>m_2^2$:} The coexistence equilibrium regains stability, and the tested trajectories converge to $\mathcal{F}^*$.
\end{itemize}

The time series in Figure \ref{Fig_3D_Cycl_m2}(a) exhibits sustained oscillatory coexistence for $m_2=1.96$. In panel (b), trajectories converge to $\mathcal{F}^*$ for $m_2=1.875$ and $2.185$, whereas stable periodic orbits occur for $m_2=1.915$, $1.940$, and $2.155$. The cycle amplitude increases from $m_2=1.915$ to $1.940$ and is smaller at $m_2=2.155$.
\section{Conclusion}                                  \label{Sec_Conc}
We studied one-- and two--species chemostat models with flocculation, allowing the attachment efficiencies for planktonic--planktonic and planktonic--floc encounters to differ while also accounting for distinct removal rates and yield coefficients. This extends previous analyses that imposed equal attachment efficiencies, including studies allowing distinct removal rates and yields \cite{FekihAMM2016,FekihSIADS2019,FekihArima2020,FekihJBS2025}. Our contribution is to characterize how unequal attachment efficiencies affect steady-state existence and stability and the bifurcation structure, rather than to claim coexistence or oscillations themselves as new phenomena.

For the one--species model, we derived necessary and sufficient conditions for the existence and local stability of steady states for general increasing growth functions. Numerical bifurcation diagrams show that flocculation and mortality can generate bistability, saddle--node and transcritical bifurcations, and stable periodic-orbit branches bounded by supercritical Hopf and homoclinic bifurcations.

For the two--species model, we established existence and local-stability conditions for steady states under general growth assumptions, including a non--monotone response for the isolated bacteria. In the all--Monod example, the coexistence equilibrium loses stability at one Hopf bifurcation and regains it at a second, while simulations confirm stable oscillations between them. To our knowledge, this is the first numerical demonstration of stable oscillatory coexistence in a two--species flocculation model with increasing growth functions. This complements the equilibrium-coexistence result in \cite{HR08} and contrasts with the inhibition-based setting of \cite{FekihAMM2016}: it shows that growth inhibition is not required for oscillatory coexistence in this setting. For the Haldane-type response, we identify the biologically admissible coexistence branch and numerically find a stable periodic-orbit branch between two supercritical Hopf bifurcations.

Overall, the results show that flocculation can support coexistence at both stable equilibria and stable periodic orbits in this model. Potential directions for further study include continuing the periodic-orbit branch as other parameters vary and developing operating diagrams to assess biomass productivity and residual-substrate concentrations.
\appendix
\section{Proofs}                                  \label{Sec-AppedixA}
\begin{proof}[Proof of Proposition \ref{PropDefModel_1esp}]
Since the vector field associated with system (\ref{ModFloconeEsp}) is of class $\mathcal{C}^1$, the standard existence and uniqueness theorem provides a unique maximal solution for every initial condition in $\mathbb{R}_+^3$.

We first prove that every solution starting in $\mathbb{R}_+^3$ remains nonnegative. Assume that $S(0)\geqslant0$ and, by contradiction, that the solution leaves the half-space $S\geqslant0$. Then there exists a first time $t_0>0$ such that $S(t_0)=0$, with $S(t)>0$ for $0<t<t_0$, and necessarily $\dot S(t_0)\leqslant0$. However, Assumption \textbf{(H1)} gives $f_u(0)=f_v(0)=0$, and hence
\[
\dot S(t_0)=D S_{in}\geqslant0.
\]
If $S_{in}>0$, this immediately yields a contradiction. If $S_{in}=0$, the face $S=0$ is invariant, and uniqueness prevents the solution from crossing it. Therefore, $S(t)\geqslant0$ throughout the interval of existence.

We next consider the aggregated biomass. Suppose that $v(0)\geqslant0$ and that there exists a first time $t_0>0$ such that $v(t_0)=0$, while $v(t)>0$ for $0<t<t_0$. If the solution were to leave the half-space $v\geqslant0$ at $t_0$, then $\dot v(t_0)\leqslant0$. On the other hand, system (\ref{ModFloconeEsp}) gives
\[
\dot v(t_0)=a_u u(t_0)^2\geqslant0.
\]
If $u(t_0)>0$, then $\dot v(t_0)>0$, which is a contradiction. If $u(t_0)=0$, then both biomass components vanish at $t_0$; since the set $\{u=v=0\}$ is invariant, uniqueness again prevents $v$ from becoming negative. Consequently, $v(t)\geqslant0$ throughout the interval of existence.

Finally, suppose that $u(0)\geqslant0$ and that $u$ reaches zero for the first time at some $t_0>0$. At this point,
\[
\dot u(t_0)=b v(t_0)\geqslant0.
\]
If $v(t_0)>0$, the derivative is positive and $u$ cannot cross the boundary $u=0$. If $v(t_0)=0$, the invariance of $\{u=v=0\}$ and uniqueness lead to the same conclusion. Thus, $u(t)\geqslant0$ throughout the interval of existence. We conclude that every solution with a nonnegative initial condition remains in $\mathbb{R}_+^3$.

It remains to prove boundedness and global existence. Set
$$
Z(t)=S(t)+u(t)+v(t),\qquad
D_{\min}=\min\{D,D_u,D_v\},\qquad
B=\frac{D S_{in}}{D_{\min}}.
$$
Adding the three equations of system (\ref{ModFloconeEsp}) gives
\begin{align*}
\dot Z={}&D(S_{in}-S)-D_u u-D_v v+\left(1-\frac{1}{y_u}\right)f_u(S)u+\left(1-\frac{1}{y_v}\right)f_v(S)v.
\end{align*}
Since $0<y_u,y_v\leqslant1$, the last two terms are nonpositive, and hence
$$
\dot Z\leqslant D S_{in}-D_{\min}Z.
$$
Gronwall's inequality yields
$$
Z(t)\leqslant B+\bigl(Z(0)-B\bigr)e^{-D_{\min}t},\qquad t\geqslant0.
$$
In particular, $Z(t)\leqslant\max\{Z(0),B\}$, so no solution can blow up in finite time. The maximal solution is therefore defined for all $t\geqslant0$. Furthermore, the comparison estimate above shows that if $Z(0)\leqslant B$, then $Z(t)\leqslant B$ for all $t\geqslant0$. Thus, $\Omega$ is positively invariant. To prove global attractivity, it remains to consider initial conditions with $Z(0)>B$. Whenever $Z(t)>B$, the comparison estimate gives
\[
Z(t)-B\leqslant\bigl(Z(0)-B\bigr)e^{-D_{\min}t}.
\]
Set $X(t)=(S(t),u(t),v(t))$ and $\widehat{X}(t)=\frac{B}{Z(t)}X(t)\in\Omega$, and let $\operatorname{dist}_1$ denote the distance induced by the norm $\|\cdot\|_1$. Since $X(t)\in\mathbb{R}_+^3$, we have $\|X(t)\|_1=Z(t)$, and hence
\[
\operatorname{dist}_1(X(t),\Omega)\leqslant\|X(t)-\widehat{X}(t)\|_1=\left(1-\frac{B}{Z(t)}\right)\|X(t)\|_1=Z(t)-B\leqslant\bigl(Z(0)-B\bigr)e^{-D_{\min}t}.
\]
If $Z(t)\leqslant B$, then $X(t)\in\Omega$, and positive invariance ensures that it remains there. Therefore, $\operatorname{dist}_1(X(t),\Omega)\to0$, so $\Omega$ is globally attracting.

\end{proof}

\begin{proof}[Proof of Proposition \ref{PropDefModel}]
Since the vector field of system (\ref{ModFlocGen2Esp}) is of class $\mathcal{C}^1$, every initial condition in $\mathbb{R}_+^4$ determines a unique maximal solution.

We first establish nonnegativity. Under either set of hypotheses, $f_u(0)=f_v(0)=f_2(0)=0$, and the derivatives on the coordinate boundaries are
$$
\left.\dot S\right|_{S=0}=D S_{in}\geqslant0,\qquad
\left.\dot u\right|_{u=0}=bv\geqslant0,\qquad
\left.\dot v\right|_{v=0}=a_u u^2\geqslant0,\qquad
\left.\dot x_2\right|_{x_2=0}=0.
$$
As in the proof of Proposition \ref{PropDefModel_1esp}, these boundary derivative conditions imply that every solution starting in $\mathbb{R}_+^4$ remains there throughout its interval of existence.

It remains to prove boundedness and global existence. Set
$$
Z(t)=S(t)+u(t)+v(t)+x_2(t),\qquad
D_{\min}=\min\{D,D_u,D_v,D_2\},\qquad
B=\frac{D S_{in}}{D_{\min}}.
$$
Adding the four equations of system (\ref{ModFlocGen2Esp}) cancels the attachment terms and gives
\begin{align*}
\dot Z={}&D(S_{in}-S)-D_u u-D_v v-D_2x_2+\left(1-\frac{1}{y_u}\right)f_u(S)u+\left(1-\frac{1}{y_v}\right)f_v(S)v+\left(1-\frac{1}{y_2}\right)f_2(S)x_2.
\end{align*}
Since $0<y_u,y_v,y_2\leqslant1$, the last three terms are nonpositive, and therefore
$$
\dot Z\leqslant D S_{in}-D_{\min}Z.
$$
Gronwall's inequality yields
$$
Z(t)\leqslant B+\bigl(Z(0)-B\bigr)e^{-D_{\min}t},\qquad t\geqslant0.
$$
In particular, $Z(t)\leqslant\max\{Z(0),B\}$, so no solution can blow up in finite time. The maximal solution is therefore defined for all $t\geqslant0$. Furthermore, the comparison estimate above shows that if $Z(0)\leqslant B$, then $Z(t)\leqslant B$ for all $t\geqslant0$. Thus, $\Omega$ is positively invariant. To prove global attractivity, it remains to consider initial conditions with $Z(0)>B$. Whenever $Z(t)>B$, the comparison estimate gives
\[
Z(t)-B\leqslant\bigl(Z(0)-B\bigr)e^{-D_{\min}t}.
\]
Set $X(t)=(S(t),u(t),v(t),x_2(t))$ and $\widehat{X}(t)=\frac{B}{Z(t)}X(t)\in\Omega$. Write $\operatorname{dist}_1$ for the distance induced by the norm $\|\cdot\|_1$. Since $X(t)\in\mathbb{R}_+^4$, we have $\|X(t)\|_1=Z(t)$, and hence
\[
\operatorname{dist}_1(X(t),\Omega)\leqslant\|X(t)-\widehat{X}(t)\|_1=\left(1-\frac{B}{Z(t)}\right)\|X(t)\|_1=Z(t)-B\leqslant\bigl(Z(0)-B\bigr)e^{-D_{\min}t}.
\]
If $Z(t)\leqslant B$, then $X(t)\in\Omega$, and positive invariance ensures that it remains there. Therefore, $\operatorname{dist}_1(X(t),\Omega)\to0$, so $\Omega$ is globally attracting.
\end{proof}
\section{Parameter values used in numerical simulations} \label{Sec-AppedixB}
All parameter values used in the numerical simulations are listed in Tables \ref{Tab-Allpar}, \ref{Tab_Allpar2espMonod}, and \ref{Tab_Allpar2esp}.
\begin{table}[H]
{\footnotesize
\caption{Parameter values used for system (\ref{ModFloconeEsp}) when the growth rates $f_u$ and $f_v$ are given by (\ref{eqfu_fv}).} \label{Tab-Allpar}
\vspace{-0.2cm}
\begin{center}
\begin{tabular}{@{\hspace{1mm}}l@{\hspace{2mm}}	
@{\hspace{2mm}}l@{\hspace{2mm}} @{\hspace{2mm}}l@{\hspace{2mm}}
@{\hspace{2mm}}l@{\hspace{2mm}} @{\hspace{2mm}}l@{\hspace{2mm}}
@{\hspace{2mm}}l@{\hspace{2mm}} @{\hspace{2mm}}l@{\hspace{2mm}}
@{\hspace{2mm}}l@{\hspace{2mm}} @{\hspace{2mm}}l@{\hspace{2mm}} @{\hspace{2mm}}l@{\hspace{2mm}} @{\hspace{2mm}}l@{\hspace{2mm}}
@{\hspace{2mm}}l@{\hspace{2mm}} @{\hspace{2mm}}l@{\hspace{2mm}}
}
\hline
Parameter & $m_u$    &  $k_u$   &   $m_v$   &  $k_v$   &   $a_u$  &  $a_v$  &$Y_u$  &  $Y_v$ & $b$       & $D$ &  $D_u$ &   $D_v$   
\\
          &$(h^{-1})$& $(g/l)$  &$(h^{-1})$ &  $(g/l)$ & $(l/h/g)$& $(l/h/g)$& $(h^{-1})$&$(h^{-1})$&$(h^{-1})$& $(h^{-1})$&$(h^{-1})$& $(h^{-1})$
\\ \hline
Figures \ref{Fig_Exststbl} to \ref{Fig_3D_2_Cv_E0_Cycl} 
&   5    &   2   &     5    &   3    &    4.6    &    4   & 0.9 & 0.7 &    2       &    0.1    &  3.35& 1.1
\\ \hline
\end{tabular}
\end{center}
}\vspace{-0.2cm}
\end{table}
\begin{table}[H]
{\footnotesize
\caption{Parameter values used for the two-species system (\ref{ModFlocGen2Esp}). All listed parameters except $S_{in}$ are fixed; $S_{in}=7.5$ is used for Figure \ref{Fig_BD_X2_SinMonod}(b), whereas $S_{in}$ varies in the bifurcation and stability diagrams.} \label{Tab_Allpar2espMonod}
\vspace{-0.2cm}
\begin{center}		
\resizebox{\textwidth}{!}{%
\begin{tabular}{@{\hspace{0mm}}l@{\hspace{0mm}}
@{\hspace{2mm}}l@{\hspace{0mm}} @{\hspace{2mm}}l@{\hspace{1mm}}
@{\hspace{2mm}}l@{\hspace{0mm}} @{\hspace{2mm}}l@{\hspace{1mm}}
@{\hspace{2mm}}l@{\hspace{0mm}} @{\hspace{2mm}}l@{\hspace{1mm}}
@{\hspace{2mm}}l@{\hspace{0mm}} @{\hspace{2mm}}l@{\hspace{1mm}} @{\hspace{2mm}}l@{\hspace{0mm}} @{\hspace{2mm}}l@{\hspace{1mm}}
@{\hspace{2mm}}l@{\hspace{0mm}} @{\hspace{2mm}}l@{\hspace{1mm}}	
@{\hspace{2mm}}l@{\hspace{0mm}} @{\hspace{2mm}}l@{\hspace{1mm}}	
@{\hspace{2mm}}l@{\hspace{0mm}} @{\hspace{2mm}}l@{\hspace{1mm}}		@{\hspace{2mm}}l@{\hspace{1mm}}				
}
\hline

Parameter & $m_u$    &  $k_u$   &   $m_v$   &  $k_v$  &   $m_2$ &  $k_2$   &   $a_u$  &  $a_v$  &$Y_u$  &$Y_v$  &  $Y_2$ & $b$  & $D$ &  $D_u$ &   $D_v$   &  $D_2$    
\\
&$(h^{-1})$& $(g/l)$ &$(h^{-1})$ &  $(g/l)$&$(h^{-1})$  & $(g/l)$& $(l/h/g)$&$(l/h/g)$&$(h^{-1})$& $(h^{-1})$&$(h^{-1})$& $(h^{-1})$&$(h^{-1})$&$(h^{-1})$&$(h^{-1})$&$(h^{-1})$
\\ 
\hline

Fig. \ref{Figc1c3c4r1StablFetoilMonod}(a)--\ref{Fig_BD_X2_SinMonod}(a)
&   2.36    &   0.47  &  8.61 &   2.7   & 9.1&  0.18   & 0.1   & 2.22 & 0.4 &  0.97  &    0.6  &  0.06&0.75& 1.16&  4.25  & 8
\\
\hline
\end{tabular}
}
\end{center}
}\vspace{-0.4cm}										
\end{table}
\begin{table}[H]
{\footnotesize
\caption{{Parameter values used for the Haldane-type numerical example of system (\ref{ModFlocGen2Esp}). The listed value of $m_2$ is a reference value; all other parameters are fixed while $m_2$ varies, and $S_{in}=3.5$.} } \label{Tab_Allpar2esp}
\begin{center}		
\begin{tabular}{@{\hspace{0mm}}l@{\hspace{0mm}}	
@{\hspace{2mm}}l@{\hspace{0mm}} @{\hspace{2mm}}l@{\hspace{1mm}}
@{\hspace{2mm}}l@{\hspace{0mm}} @{\hspace{2mm}}l@{\hspace{1mm}}
@{\hspace{2mm}}l@{\hspace{0mm}} @{\hspace{2mm}}l@{\hspace{1mm}}
@{\hspace{2mm}}l@{\hspace{0mm}} @{\hspace{2mm}}l@{\hspace{1mm}} @{\hspace{2mm}}l@{\hspace{0mm}} @{\hspace{2mm}}l@{\hspace{1mm}}
@{\hspace{2mm}}l@{\hspace{0mm}} @{\hspace{2mm}}l@{\hspace{1mm}}	
@{\hspace{2mm}}l@{\hspace{0mm}} @{\hspace{2mm}}l@{\hspace{1mm}}	
@{\hspace{2mm}}l@{\hspace{0mm}} @{\hspace{2mm}}l@{\hspace{1mm}}		@{\hspace{2mm}}l@{\hspace{1mm}}@{\hspace{2mm}}l@{\hspace{1mm}}				
}
\hline

Parameter & $m_u$    &  $k_u$&  $k_i$   &   $m_v$   &  $k_v$   &  $k_2$   &   $a_u$  &  $a_v$  &$Y_u$  &$Y_v$  &  $Y_2$ & $b$  & $S_{in}$& $D$ &  $D_u$ &   $D_v$   &  $D_2$    
\\
&$(h^{-1})$& $(g/l)$& $(g/l)$  &$(h^{-1})$ &  $(g/l)$ & $(g/l)$& $(l/h/g)$&$(l/h/g)$&$(h^{-1})$& $(h^{-1})$&$(h^{-1})$& $(h^{-1})$&  $(g/l)$&$(h^{-1})$&$(h^{-1})$&$(h^{-1})$&$(h^{-1})$
\\ 
\hline
				
{\shortstack[l]{Figs. \ref{Figc1c3c4r1StablFetoil}, \ref{Fig_Eign_Valu_m2},\\ \ref{Fig_BD_U_m_2}, and \ref{Fig_3D_Cycl_m2}}}
&   3    &   0.5  &  1.25 &   1.25    &  1.5    &    2   & 2 & 0.15 &  0.98       &    0.95    &  0.96& 2&3.5& 0.9&  0.912  &  0.921  & 0.943
\\
\hline 
\end{tabular}
\end{center}
}\vspace{-0.4cm}					
\end{table}





\section*{Acknowledgments}
The authors thank the Euro-Mediterranean research network \href{https://treasure.hub.inrae.fr/}{Treasure} and the Tunisian Ministry of Higher Education and Scientific Research for their support (Young Researchers' Encouragement Program: 06P1D2024-PEJC).
\setlength{\bibsep}{-0.5pt}

\end{document}